\documentclass[11pt]{article}
\usepackage[letterpaper,left=1.05in,right=1.05in,top=1in,bottom=.98in,headheight=15pt]{geometry}
\usepackage{fontspec,amsmath,amssymb,amsthm,booktabs,array,tabularx,longtable,fancyhdr,xcolor,graphicx,xurl,hyperref}
\definecolor{ink}{RGB}{23,58,85}
\hypersetup{colorlinks=true,linkcolor=ink,citecolor=ink,urlcolor=ink,pdfauthor={Toni Mladenovski and Mihail Mladenski}}
\newtheorem{theorem}{Theorem}
\newtheorem{lemma}[theorem]{Lemma}
\newtheorem{proposition}[theorem]{Proposition}
\newtheorem{corollary}[theorem]{Corollary}
\theoremstyle{definition}

\newcommand{\Q}{\mathbb Q}
\newcommand{\R}{\mathbb R}
\newcommand{\Z}{\mathbb Z}

\newcommand{\heading}[1]{%
\thispagestyle{plain}
\begingroup
\renewcommand{\thefootnote}{\fnsymbol{footnote}}
\begin{center}
{\LARGE\bfseries #1\par}
\vspace{7pt}
\begin{minipage}[t]{.48\linewidth}\centering
{\large Toni Mladenovski\footnotemark[1]}\par
{\small\href{https://orcid.org/0009-0009-8343-662X}{ORCID iD\enspace 0009-0009-8343-662X}}\par
{\small\href{mailto:info@eitnetworks.org}{\nolinkurl{info@eitnetworks.org}}}
\end{minipage}\hfill
\begin{minipage}[t]{.49\linewidth}\centering
{\large Mihail Mladenski\strut}\par
{\small\href{mailto:mmladenski077@gmail.com}{\nolinkurl{mmladenski077@gmail.com}}}
\end{minipage}\par
\vspace{5pt}
{\normalsize Independent Researchers, New Jersey, USA / NOVA Q $\cdot$ EIT Research Series\par}
{\small\color{ink}Paper \paperno\enspace$\cdot$\enspace R07\par}
{\small\sffamily\bfseries\color{ink}27 DECEMBER 2026 / CC BY-NC-ND 4.0\par}
{\small DOI\enspace\href{https://doi.org/10.5281/zenodo.25703591}{\texttt{10.5281/zenodo.25703591}}\quad$\cdot$\quad Extends \sourcever\enspace\href{https://doi.org/\doiold}{\texttt{\doiold}}\par}
\end{center}
\footnotetext[1]{Corresponding author\enspace Toni Mladenovski, \href{mailto:info@eitnetworks.org}{\nolinkurl{info@eitnetworks.org}}.}
\endgroup}
\newcommand{\bibfont}{\small\raggedright\setlength{\itemsep}{3pt}\setlength{\parskip}{0pt}}
\newcommand{\authorinfo}{\paragraph{Authors and affiliation.}
Toni Mladenovski (\href{https://orcid.org/0009-0009-8343-662X}{\mbox{ORCID iD 0009-0009-8343-662X}}) and\\\mbox{Mihail Mladenski} are independent researchers in New Jersey, USA, affiliated with the NOVA Q $\cdot$ EIT Research Series.
Toni Mladenovski can be reached at \mbox{\href{mailto:info@eitnetworks.org}{\nolinkurl{info@eitnetworks.org}}} and Mihail\\Mladenski at \mbox{\href{mailto:mmladenski077@gmail.com}{\nolinkurl{mmladenski077@gmail.com}}}.}
\newcommand{\authorrights}{\paragraph{Rights and earlier grants.} \copyright\ 2026 Toni Mladenovski and Mihail Mladenski. The original manuscript, exposition and figures in this revision retain \href{https://creativecommons.org/licenses/by-nc-nd/4.0/}{CC BY-NC-ND 4.0}. New verification software follows \href{https://polyformproject.org/licenses/noncommercial/1.0.0/}{PolyForm Noncommercial 1.0.0}, as in the expanded companion papers. The earlier code and data retain their own notices, including the original grants and the Artistic License 2.0 for the supplied Cremona data. The authors request prior written permission for AI training and redistribution of modified material. This request leaves the standard licenses and lawful exceptions unchanged.}
\def\paperno{III}\def\shorttitle{Isogeny quotients and marked lattices}\def\sourcever{RC4}\def\doiold{10.5281/zenodo.25303977}
\hypersetup{pdftitle={Paper III R07 | Selected rank-two elliptic curves of conductor at most 250 billion},pdfsubject={Rank-two elliptic curves, isogeny quotients and marked Mordell--Weil lattices}}
\begin{document}
\heading{Exact Isogeny-Quotient Rigidity and a\\[1pt] Marked Mordell--Weil Atlas for Selected\\[1pt] Rank-Two Elliptic Curves\\[3pt] \large $N\leq 250\,000\,000\,000$}
\begin{abstract}
We compare isogeny Selmer groups and marked Mordell--Weil lattices on 2,612 rank-two elliptic curves in 1,255 selected rational isogeny classes. In 42 historical classes the raw Selmer product equals four on 29 of 144 marked paths. The torsion and regulator correction gives four on all 144 and one on 213 comparisons between the other vertices. We construct two families of semistable two-isogenies with explicit points and prove rank two by descent. The first gives 426 pairs with equal total real periods. The second gives 787 pairs with period ratio $1/2$. The two families have the same raw ratio $1/4$ and corrected quotient one. Their independent exponent vectors force the component and period weights to agree, while the absolute scale and torsion weight require further information. Two enumerations agree on the full second construction in the stated window. The largest observed conductor is $249\,982\,522\,571$. The samples give no census of rank-two curves and leave the common odd-primary Tate--Shafarevich group undetermined.
\end{abstract}
\noindent\textbf{Keywords.} Rational isogenies, Mordell--Weil lattices, Selmer groups, Tamagawa numbers, real periods.
\clearpage
\tableofcontents
\clearpage
\newcommand{\selIII}{\operatorname{Sel}}
\newcommand{\shIII}{\operatorname{Sha}}
\newcommand{\ordIII}{\operatorname{ord}}
\newcommand{\imIII}{\operatorname{im}}
\newcommand{\rkIII}{\operatorname{rank}}
\newcommand{\QstarIII}{\Q^\times/\Q^{\times 2}}
\newcommand{\ffIII}{\mathbb F_2}
\newcommand{\tdIII}{\mathrm{tors}}

\section{What is fixed by an isogeny comparison?}\label{iii:intro}

Consider two elliptic curves over $\Q$ with the same $L$-function, the same rational torsion order and isometric Mordell--Weil lattices. Suppose even their Tamagawa products coincide. Can the dimensions of their full $2$-Selmer groups differ by two? The arithmetic data for \texttt{485826t4} and \texttt{485826t1} give an affirmative answer. Their respective dimensions are five and three. The difference comes into view when one compares the full real periods. Their ratio is four, although the regulator ratio is one. A calculation with rational squareclasses establishes the isometry without computing either canonical height to high precision.

The reverse diagnostic also deserves scrutiny. A difference between the vectors of local component orders could conceivably explain the change of Selmer dimension in this example. The pair \texttt{499290e1} and \texttt{499290e3} tests that idea. Its vectors differ, the lattices are again isometric and both Selmer dimensions are three. A third comparison, in the class \texttt{226920a}, separates the order of rational torsion from the dimension of its subgroup killed by two. These examples distinguish the roles of an archimedean factor, the labels on local factors and a group structure invisible in a single integer.

\subsection{A relative quantity with an absolute ambiguity}

Write $T_E=\#E(\Q)_{\tdIII}$, $t_E=\dim_{\ffIII}E(\Q)[2]$ and
\[
 \Lambda_E= E(\Q)/E(\Q)_{\tdIII},\qquad
 C_E=\prod_{p<\infty}c_p(E),\qquad
 \Omega_E=\int_{E(\R)}|\omega_E|.
\]
Here $\omega_E$ is a minimal invariant differential and $c_p(E)$ is the order of the group of rational components at $p$. The integral covers both real components when there are two. The height pairing on $\Lambda_E$ is the polarization of the canonical height, with one convention used throughout each comparison. Write $R_E$ for its Gram determinant on a basis of the full free group. For isogenous $E,F$ of rank two, set
\begin{equation}\label{iii:relative}
 D(E)=\frac{\Omega_E C_E R_E}{T_E^2},
 \qquad \mathcal B(E,F)=\frac{D(F)}{D(E)}.
\end{equation}
Both expressions are positive. If the common second Taylor coefficient $L''(E,1)/2$ is nonzero, the number $\mathcal B(E,F)$ equals $Q_2(E)/Q_2(F)$ for $Q_2(E)=L''(E,1)/(2D(E))$. In particular the letter $E$ occurs first in this quotient of $Q_2$ values and last in the quotient of $D$ values. Sticking to \eqref{iii:relative} avoids a division by zero in applications where the analytic order is unresolved.

The leading-term conjecture of Birch and Swinnerton-Dyer supplies the motivation \cite{bsd,cassels}. The calculation below uses an isogeny formula and finite Kummer sequences. It needs neither the leading-term conjecture nor an evaluation of the common complex coefficient. A relative quotient of four is compatible with arbitrarily many choices for a positive common scale. A precise arithmetic source of such an ambiguity is the common odd-primary subgroup, discussed in Section~\ref{iii:two}. The restriction to rank two simplifies a determinant in the argument. We give its general-rank version so that a change of rank cannot be hidden in an exponent.

\subsection{The samples and the meaning of a mark}

Sections 2--18 and Appendices A and B describe the original 42 classes and their internal comparisons. Section~\ref{iii:window} constructs two further samples with 426 and 787 pairs respectively. The symbol $N$ denotes the conductor of the curve throughout. The ceiling applies to the union. The first selection retains its historical strict cutoff. Appendix~\ref{iii:leanappendix} gives the formal statements and their scope.

The RC4 data specify 42 distinguished models and 144 other models of conductor below $500\,000$ in the same 42 rational isogeny classes. We call the distinguished model the \emph{root} of its component and the other models its \emph{peers}. This terminology records a choice made before the comparisons. It confers no arithmetic optimality. The original numerical screen selected quotients near four. In particular, the procedure did not sample rank-two isogeny classes uniformly. Counts of marked paths, paths between peers and individual curves have different denominators.

An entry of the atlas consists of a lattice together with the arithmetic data needed to compare it with other entries. For example, the indices of the images of maps from its neighbours are marks. So are the assignments $p\mapsto c_p(E)$, the real period, and the rational torsion group. Forgetting these marks retains a positive definite lattice. Two isometric lattices need not be isomorphic objects once the other data are retained. In the worked example we explicitly recover two sublattices of a common group and decide their equality. Such a test is stronger than comparing two floating-point determinants. Many positive definite binary forms with the same determinant are inequivalent under $\mathrm{GL}_2(\Z)$.

For the first sample, the equations and points come from the RC4 extraction of Cremona's tables \cite{seEc,seCrem}. The labels of those comparisons are Cremona labels. An isogeny-class letter and a curve number from a different enumeration require a separate identification by equation. Database conventions and their verification are discussed in \cite{seProj,seReli}. The support of a numerical observation also depends on the ordering used in the original search. Studies ordered by height, conductor or twisting parameter ask distinct statistical questions \cite{seBal,seXiao,xTamagawa,xTwists}. None of the proportions here estimates a density in those families.

\subsection{The comparison statement}

For a rational isogeny $\phi:E\to F$ of degree two and its dual $\psi:F\to E$, let
\[
 V_\phi=\#(F(\Q)/\phi E(\Q)),\qquad
 P_\phi=\frac{\#\selIII^\phi(E)}{\#\selIII^\psi(F)}.
\]
The Selmer group labelled by $\phi$ has coefficients in $E[\phi]$. This convention fixes the source and explains why the rational quotient in $V_\phi$ consists of points on the target. For a path $\gamma$ multiply the $P_\phi$ along its ordered arrows to obtain $P_\gamma$.

\begin{theorem}[Relative comparison]\label{iii:main}
For any chain of rational degree-two isogenies between elliptic curves of rank two with endpoints $E,F$,
\begin{align}
 P_\gamma&=\frac{\Omega_F C_F}{\Omega_E C_E},\label{iii:raw}\\
 \mathcal B(E,F)
 &=P_\gamma\left(\frac{T_E}{T_F}\right)^2\frac{R_F}{R_E}
 =\prod_{\phi\in\gamma} P_\phi\frac{V_{\widehat\phi}}{V_\phi}.
 \label{iii:corr}
\end{align}
In the first sample, on the supplied rank, local and rational-point data the 144 root-to-peer paths have $\mathcal B(E,F)=4$. Exactly 29 have $P_\gamma=4$. All 213 distinct unordered within-component pairs of peers have $\mathcal B(E,F)=1$ in either orientation. Only 44 have $P_\gamma=1$.
\end{theorem}

The first two formulas follow from the local product and free-index arguments in Sections~\ref{iii:places} and \ref{iii:points}. Sections~\ref{iii:forest} and \ref{iii:diagnostics} give the finite verification, including the additional peer comparisons. The statement about 213 pairs follows from cancellation of root comparisons. Those pairs supply internal controls with substantial variation in the individual factors. Counting them as 213 independent replications would inflate the apparent amount of evidence.

A further assertion that $\mathcal B(E,F)$ measures the ratio of the full $2$-primary orders requires additional information. We give two routes through this step. The first uses only the rational and local descent data on 39 of the 42 original components. The second uses the reported rank and pairing calculations on all 186 models. They have common inputs but different points of failure.

\section{Reconstructing the curves and arrows}\label{iii:models}

\subsection{An integral cubic with a distinguished root}

Begin with a minimal integral equation
\[
 y^2+a_1xy+a_3y=x^3+a_2x^2+a_4x+a_6.
\]
Introduce $X=4x$, $Y=4(2y+a_1x+a_3)$. Direct expansion gives
\begin{align*}
 Y^2&=f(X)=X^3+a_0X^2+b_0X+c_0,\\
 a_0&=a_1^2+4a_2,\qquad
 b_0=8(a_1a_3+2a_4),\qquad c_0=16(a_3^2+4a_6).
\end{align*}
The differential becomes $dX/Y=dx/(2y+a_1x+a_3)$. This convention matters at two. Using $dX/(2Y)$ in one model and $dX/Y$ in another introduces a spurious factor. The cubic is a convenient rational model and need not be minimal at two. We return to minimal equations for the component groups.

A rational point of order two gives a rational root $w$ of $f$. Such a root is integral since $f$ is monic. If one root is known, division and the discriminant of the remaining quadratic decide whether there are two more. Translating by $w$ gives coordinates $x_0=X-w$ with
\begin{equation}\label{iii:short}
 Y^2=x_0(x_0^2+Ax_0+B),\qquad
 A=3w+a_0,\quad B=3w^2+2a_0w+b_0 .
\end{equation}
Smoothness requires $B(A^2-4B)\ne0$. We use the quotient by $(0,0)$ in these coordinates. Its equation and map on the affine open $x_0\ne0$ are
\begin{align}
 Y'^2&=X'(X'^2+aX'+b),\qquad a=-2A,\quad b=A^2-4B,\label{iii:target}\\
 X'&=x_0+A+B/x_0,\qquad Y'=Y(1-B/x_0^2).\label{iii:map}
\end{align}
Indeed $X'=Y^2/x_0^2$ and $X'^2-2AX'+A^2-4B=(x_0-B/x_0)^2$. These identities prove substitution in the quotient equation. The two poles of $X'$ on the source lie at the origin of the group and the chosen point of order two. The resulting morphism sends both to infinity and has degree two. As a morphism of elliptic curves preserving the origin it is a homomorphism \cite{silverman}. Its pullback of $dX'/Y'$ is $dX/Y$.

\subsection{Recovering the target in the supplied list}

Let the target in the table have cubic coefficients $a_F,b_F,c_F$ obtained by the same integral transformation. The comparison with \eqref{iii:target} uses
\[
 X'=u^2 X_F+k,\qquad Y'=u^3Y_F,\qquad u>0.
\]
The sign choice for the ordinate can be reversed without changing the positive multiplier. Equality of the two cubics amounts to
\begin{equation}\label{iii:change}
 \begin{aligned}
  3k+a&=u^2a_F,\\
  3k^2+2ak+b&=u^4b_F,\\
  k^3+ak^2+bk&=u^6c_F .
 \end{aligned}
\end{equation}
In particular $a^2-3b=u^4(a_F^2-3b_F)$. When the denominator is nonzero, this determines the positive $u$ by an exact fourth-root test in $\Q$. The first equation then determines $k$. Testing all three equations guards against accepting a target based on one invariant. A model with $a_F^2-3b_F=0$ needs another method for determining the scale. The finite check requires a unique successful target for every root examined.

Since $dX'/Y'=u^{-1}dX_F/Y_F$, the actual map between the listed models has absolute differential multiplier $u$. The kernel of its dual is the point with $X_F=-k/u^2$. One way to see this is to consider the two other geometric points of order two on the source. Their abscissas solve $x_0^2+Ax_0+B=0$, so both map to $X'=0$. The dual kills their image. Reconstructing the reverse arrow from this root gives a useful check on both the coordinate change and the source label.

\subsection{What the reconstructed graph covers}

For each rational subgroup of order two on each of the 186 supplied models, the comparison follows the quotient back to an equation in the same supplied class. The proof of coverage has two parts. First, the factorization of the cubic accounts for all nonzero rational two-torsion points. Second, exact substitution determines the partner for each root. The arithmetic data exhibit no parallel edges or self-loops. Verifying that the edge from $F$ returns to $E$ using the specified dual root is stronger than verifying that both model labels occur somewhere in opposite order.

The resulting graph contains the rational degree-two arrows on this list. We use no assertion that a general rational isogeny class is a tree after edges of other degrees are included. The results of Mazur and Kenku and the classification of isogeny-torsion graphs put independent restrictions on the possible configurations \cite{seMaz,seKen,seChi}. For the calculations here a direct check of connectivity, the number of vertices and the number of undirected edges determines the required tree property. This also separates the exact graph assertion from any claim that all rank-two curves in a conductor range have been screened.

\section{From local measures to the global Selmer ratio}\label{iii:places}

\subsection{Normalizations at a finite place}

For a place $v$ of $\Q$, write
\[
 d_v(\phi)=\frac{\#(F(\Q_v)/\phi E(\Q_v))}{\#E(\Q_v)[\phi]} .
\]
The denominator is two at every place in this problem. The dual has the same kernel order. Global duality gives
\begin{equation}\label{iii:cassels}
 P_\phi=\prod_v d_v(\phi)
\end{equation}
in this normalization \cite{cassels,xKLO,xBKLOS}. In the general formula the global kernel orders must also be compared. Their equality here eliminates that correction. The comparison involves two isogeny Selmer groups even when the full two-torsion of one curve is rational. Replacing either group by the full $2$-Selmer group changes the assertion.

\begin{proposition}[Local factors]\label{iii:local}
Let $\phi^*\omega_F=\alpha\omega_E$, $u=|\alpha|_\infty$, and $h=[E(\R):\psi F(\R)]$. Then $u\in\{1,2\}$ and
\[
 d_p(\phi)=\frac{c_p(F)}{c_p(E)}p^{v_p(u)},\qquad
 d_\infty(\phi)=\frac1h,\qquad
 \frac{\Omega_F}{\Omega_E}=\frac{u}{h}.
\]
\end{proposition}

\begin{proof}
Minimal differentials generate the modules of invariant differentials at every finite prime. Extension of an isogeny to the Néron models shows that the two pullback multipliers are integral. Their product is two because $\psi\phi=[2]$. Their positive absolute values are therefore $u$ and $2/u$.

For the finite formula, the measures on the compact groups of local points are induced by the minimal differentials. The measure of the image of $\phi$ is $|\alpha|_p$ times the source measure divided by two. Thus the cokernel-to-kernel ratio is the quotient of total target and source measures multiplied by $|\alpha|_p^{-1}$. At a finite place the local index formula identifies the measure quotient with $c_p(F)/c_p(E)$ \cite[Prop.~2.4]{xBKLOS}. In terms of the reduction filtrations the formal neighbourhood of the identity contributes the same volume on both curves. The nonsingular residue groups have the same order under isogeny, leaving the rational component orders. This also explains why a change of nonminimal model without changing the measure would spoil the calculation \cite{dd,tate,ogg}.

Over $\R$ the same change of variables gives
\[
 d_\infty(\phi)=\frac{\Omega_F}{u\Omega_E},\qquad
 \frac h2=\frac{\Omega_E}{(2/u)\Omega_F}.
\]
Solving the second equation gives $\Omega_F/\Omega_E=u/h$. Substitution proves the real formula.
\end{proof}

The finite differential multipliers contribute $\prod_p p^{v_p(u)}=u$. Consequently \eqref{iii:cassels} gives
\[
 P_\phi=\frac{C_F}{C_E}\frac{u}{h}
       =\frac{\Omega_F C_F}{\Omega_E C_E}.
\]
At odd primes of good reduction the local ratio is one. A good prime at two still requires the differential check. Multiplication along a path cancels the intermediate factors and proves \eqref{iii:raw}. In particular a closed walk must have product one, including walks which immediately retrace an edge.

\subsection{Duality is local with a correction}

The preceding equations give a local test of orientation.
\begin{equation}\label{iii:duallocal}
 d_v(\phi)d_v(\psi)=
 \begin{cases}
  2&v=2,\\
  1&v \text{ odd and finite},\\
  1/2&v=\infty .
 \end{cases}
\end{equation}
At a finite place the component factors cancel and the multipliers multiply to two. At the real place the periods cancel and the two multipliers occur in the denominator. Thus the global ratios are reciprocals. At two, the reciprocal of a factor four would be $1/4$, an impossible local ratio with a kernel of order two. The correct reverse factor is $1/2$.

Let $m_v(\phi)$ denote the dimension of the local quotient over $\ffIII$. This quotient is killed by two by the identity $\phi\psi=[2]$. Taking exponents in \eqref{iii:duallocal} shows that the two local dimensions sum to three at two, two at an odd prime and one at the real place. They are dimensions of subspaces of the corresponding local squareclass groups. Hence exhibiting a full set of independent classes on one side of an edge forces the image on the other side to be trivial. We will use this to give a short local certificate for the principal example.

\subsection{A real-place test needing no period integral}

In \eqref{iii:short} the dual Kummer image on the source is detected by the sign of $x_0$ away from the exceptional points. A negative abscissa occurs precisely when $B<0$, or when $A>0$ and $A^2-4B>0$ with $B>0$. Indeed the quadratic $x_0^2+Ax_0+B$ must be nonpositive at some negative $x_0$. Smoothness excludes the double-root boundary. If $B<0$ there is a whole interval to the left of zero with this property. If $B>0$ the two roots must be real and negative. The identity contributes the positive class, and the value at the origin of the affine model is the class of $B$. It follows that $h$ is two when the image contains a negative class and one otherwise.

This provides a route to the rational number $\Omega_F/\Omega_E$ using only the kernel translation, the rational model change and signs. It also provides a useful comparison with integration. A period computed from the largest real root may measure only the identity component. If the component counts differ, that convention changes the ratio. The signs above refer to all real points and so identify which integral the independent numerical method must enclose.

\section{A second construction from quartic coverings}\label{iii:quartic}

\subsection{Global support and the exceptional points}

The Kummer map for the incoming isogeny to \eqref{iii:target} has values in $\QstarIII$. It sends infinity to $1$, $(0,0)$ to $b$ and a point with nonzero abscissa to the class of $X'$ \cite[Chap.~X, \S4]{silverman}. For the latter points put $X'=d(U/V)^2$. Substitution gives the homogeneous equation
\begin{equation}\label{iii:quarticform}
 Z^2=dU^4+aU^2V^2+(b/d)V^4.
\end{equation}
For example $Y'=dUZ/V^3$ when $V\ne0$. The two cases $V=0$ and $U=0$ recover the exceptional squareclasses. Omitting either chart can remove genuine Kummer images. The group law on the target makes the image a subgroup. This is the step that licenses the use of a basis of local squareclasses instead of an independent search for every product.

Take $a,b$ integral. If $v_p(X')<0$, the cubic term has strictly least valuation in the equation for $Y'^2$, so $3v_p(X')$ is even. If $v_p(X')>0$ and $p\nmid b$, then $X'^2+aX'+b$ is a unit and $v_p(X')$ is even. This reasoning includes $p=2$ whenever $b$ is odd. A rational candidate may therefore be represented by a signed squarefree divisor of $b$. In particular a prime at which an equation has bad reduction need not occur in a global candidate. Such a prime can still impose a restriction on a unit class.

For an odd $p\nmid 2b(a^2-4b)$ both curves in this quotient presentation have good reduction. The local image is contained in the unit squareclasses by the valuation argument. Its order is two by Proposition~\ref{iii:local}. The unit squareclasses also have order two, so every unit class is admitted. This proves the sufficiency of the finite test set consisting of infinity and the primes dividing $2b(a^2-4b)$. The RC4 calculation checks support on the actual transformed models. In an arbitrary nonminimal presentation one cannot simply discard primes appearing in the change of variables.

\subsection{A finite obstruction on a residue ball}

For a local class $d$ with a possible denominator in \eqref{iii:quarticform}, multiplication by $d^2$ gives the integral form
\begin{equation}\label{iii:clear}
 G_d(U,V)=d^3U^4+ad^2 U^2 V^2+bdV^4 .
\end{equation}
Here the chosen $d$ is an integer representative, as in the finite tables. Multiplication by a nonzero square preserves local solubility. After dividing a pair of projective coordinates by a common power of $p$, at least one is a unit. The two charts $(t,1)$ with $t\in\Z_p$ and $(1,t)$ with $t\in p\Z_p$ cover all such pairs up to unit scaling. The quartic degree ensures that the scaling does not affect the square test.

In either chart write $g(t)=Lt^4+Mt^2+H$. At a centre $t_0$ the coefficients of $z,z^2,z^3,z^4$ in $g(t_0+p^nz)-g(t_0)$ are
\[
 (4Lt_0^3+2Mt_0)p^n,\quad
 (6Lt_0^2+M)p^{2n},\quad
 4Lt_0p^{3n},\quad Lp^{4n}.
\]
Suppose $g(t_0)\ne0$ has valuation $e$ and let $\delta_p=0$ for odd $p$, $\delta_2=2$. If the four coefficients have valuation greater than $e+\delta_p$, the entire ball has fixed valuation and fixed unit part modulo $p$ for odd $p$, or modulo eight for $p=2$. The square criterion for a nonzero element is even valuation and a square unit residue at an odd prime, or even valuation and unit residue one modulo eight at two. A nonsquare centre under this coefficient test excludes the whole ball.

A square centre, including a zero, immediately witnesses solubility. If neither test decides a ball, subdivision into its $p$ children preserves coverage. An obstruction certificate consists of a finite set of rejected balls covering both charts. A computational depth bound is a reason to stop and leave a case unresolved if necessary. Exhausting it provides no mathematical obstruction. General algorithms for local solubility and minimization of covering models provide useful comparisons for this particular diagonal quartic calculation \cite{xSills,xMin,xQuartic}.

\subsection{Reconstructing a group from local spaces}

One can enumerate all global divisors $d$ and solve the local problem separately for each. Alternatively let $S$ be the set of prime divisors of $b$ and represent a squareclass by the exponents of $-1$ and the primes in $S$, modulo two. For each tested place form the linear map
\[
 \rho_v:\ffIII^{\,1+\#S}\longrightarrow
          \Q_v^\times/\Q_v^{\times2}.
\]
For an odd prime the last space is specified by valuation parity and the quadratic character of the unit. At two one can use the generators $3,5,2$, and at infinity the sign character. If $L_v$ is the independently determined local image, the admissible vectors form
\begin{equation}\label{iii:intersect}
 \ker\left(\ffIII^{\,1+\#S}
   \longrightarrow\bigoplus_v
     (\Q_v^\times/\Q_v^{\times2})/L_v\right).
\end{equation}
The map is the direct sum of the $\rho_v$ followed by the quotient maps. This expression gives a small linear proof of the Selmer dimension when the $L_v$ are known. In particular, a full local image contributes no equation. A trivial image can contribute several equations. Multiplying the local image sizes alone discards their positions inside the squareclass spaces and cannot replace \eqref{iii:intersect}.

There is a second reason to compute both descriptions. Testing only rational candidates can miss some classes in a local group. A signed candidate supported on $b$ is a unit at every odd prime away from $b$. Such candidates cannot certify the presence of a nonunit local class at one of those primes. The 1,902 local records therefore concern entire images, whereas the global descent looks at their common inverse image. The two tasks use overlapping quartic arithmetic. Their agreement checks a different level of the construction than a computation of the component groups on minimal models.

\section{Rational points and the regulator correction}\label{iii:points}

\subsection{An index calculation in arbitrary rank}

Let $r$ be the common rank. On the free groups set
\[
 i=[\Lambda_F:\phi\Lambda_E],\qquad
 j=[\Lambda_E:\psi\Lambda_F].
\]
The induced map $\phi:\Lambda_E\to\Lambda_F$ is injective. If a point maps to torsion then its double is torsion by the dual relation, hence so is the original point. The composition is multiplication by two and gives
\begin{equation}\label{iii:ij}
 ij=2^r.
\end{equation}
In particular the quotient of free groups on either side is killed by two. An index of four in rank two here corresponds to a quotient of type $(2,2)$, ruling out a cyclic quotient of order four.

The canonical height satisfies $\widehat h_F(\phi P)=2\widehat h_E(P)$. Polarization gives the same scaling on the pairing \cite{silverman}. Choose bases and let $M$ be the matrix of $\phi$ on the free parts, with columns expressed in the target basis. If $G_E,G_F$ are the two Gram matrices then
\[
 M^{\mathsf T}G_FM=2G_E,\qquad
 i^2R_F=2^r R_E,\qquad
 \frac{R_F}{R_E}=\frac ji.
\]
A common factor in the definition of canonical height cancels. Changing the subgroup on just one side has a different effect. If the two sets of points span subgroups of indices $m_E,m_F$, their Gram determinants are $m_E^2R_E,m_F^2R_F$. Inserting the subgroup determinants into \eqref{iii:relative} would introduce the error factor $(m_F/m_E)^2$. This is why a verified free index can be preferable to a very precise subgroup determinant. Height computation, height-difference bounds and saturation address distinct aspects of the issue \cite{comp,silverman90,height,stoll,siksek,saturation}.

\begin{lemma}[Rational quotients]\label{iii:mw}
For a rational degree-two isogeny in rank $r$,
\[
 V_\phi=2i\frac{T_F}{T_E},\qquad
 V_\psi=2j\frac{T_E}{T_F},\qquad
 V_\phi V_\psi=2^{r+2}.
\]
\end{lemma}
\begin{proof}
The intersection of the image of rational points with target torsion is the image of rational torsion by the injectivity argument above. Its order is $T_E/2$. The torsion contribution to the target quotient consequently has order $2T_F/T_E$. The quotient after removing that contribution has order $i$. Apply the same proof to the dual and then use \eqref{iii:ij}.
\end{proof}

For rank two, $i$ is one of $1,2,4$ and $R_F/R_E$ is respectively $4,1,1/4$. The middle case identifies index-two subgroups on both sides. It does not imply that the full lattices are isometric. To obtain an isometry between two source lattices it will be enough to show equality of their images in a third lattice under homomorphisms with the same degree.

\subsection{Why the listed points can suffice}

Write $m,n$ for the dimensions of the squareclass spans of listed points on $F,E$, respectively, for the incoming maps. Each is a lower bound on the dimension of the appropriate rational quotient. If $f,g$ denote the two isogeny Selmer dimensions, the Kummer maps give
\begin{equation}\label{iii:rankbound}
 m+n-2\ \le\ r\ \le\ f+g-2 .
\end{equation}
The left inequality follows from Lemma~\ref{iii:mw} and the right one from the injections into the two Selmer groups. If $m+n=4$ and some other argument proves rank two, neither lower bound can be strict. In that situation $V_\phi=2^m$, $V_\psi=2^n$ and
\[
 i=\frac{2^m T_E}{2T_F},\qquad j=\frac{2^n T_F}{2T_E}.
\]
The argument determines the exact rational quotients for these two maps. It does not establish that the points generate the entire Mordell--Weil group. For example, replacing a point by three times itself has no effect in a group of exponent two. The resulting free subgroup can have changed by an odd index.

In the other direction, one edge with $m+n=f+g=4$ proves rank two on its entire connected component. The transfer of rank uses only the isogenies. Every other edge of that component with $m+n=4$ then has sharp rational lower bounds, even if its Selmer upper bound for rank is four. The distinction is useful in interpreting the 42 edges meeting a root. The upper bound on such an individual edge is weaker than the bound available elsewhere in most of its component.

\subsection{Passing from Selmer groups to kernels}

Write $\shIII(E)$ for the kernel of localization in $H^1(\Q,E)$ and
\[
 X_\phi=\ker\bigl(\phi:\shIII(E)\longrightarrow\shIII(F)\bigr).
\]
The long exact sequence in cohomology for $\phi$ and the compatible local sequences give
\begin{equation}\label{iii:kummer}
 0\longrightarrow F(\Q)/\phi E(\Q)
 \longrightarrow \selIII^\phi(E)
 \longrightarrow X_\phi \longrightarrow 0.
\end{equation}
For surjectivity, a class in $X_\phi$ lifts to $H^1(\Q,E[\phi])$ by exactness. Its localizations map to zero in $H^1(\Q_v,E)$, placing the lift in every local Kummer image. Conversely a Selmer class maps to a locally trivial class killed by $\phi$. This also supplies a direct explanation of why the direction of the map in the label of $X_\phi$ matters. For further treatments of descent and local conditions see \cite{schaefer,simon,xFinite}.

Using \eqref{iii:kummer} and its dual gives
\begin{align}
 \frac{\#X_\phi}{\#X_\psi}
 &=P_\phi\frac{V_\psi}{V_\phi}
 =P_\phi\left(\frac{T_E}{T_F}\right)^2\frac ji
 =\mathcal B(E,F).\label{iii:kernel}
\end{align}
This proves the edge version of \eqref{iii:corr}. On a path the right side telescopes. The product of the kernel ratios is thus a ratio of quantities attached to the endpoints. The proof makes no identification of a product of individual group orders with the order of a Selmer group for the composite isogeny. In particular the easily computed factor $P_\phi$ by itself still includes a contribution from rational points.

\subsection{An exponent identity for longer paths}

For a path of length $\ell$ let $M_+$ and $M_-$ be the sums of the rational quotient dimensions in the forward and dual directions. Set $k=\log_2 P_\gamma$ and $b_\gamma=\log_2\mathcal B(E,F)$. These logarithms are integers since the groups in \eqref{iii:kummer} are elementary abelian two-groups. In rank two Lemma~\ref{iii:mw} and \eqref{iii:kernel} give
\[
 M_+ + M_- = 4\ell,\qquad
 b_\gamma=k+M_- -M_+ .
\]
Eliminating the two unknowns yields
\begin{equation}\label{iii:exponents}
 M_+=2\ell+\tfrac12(k-b_\gamma),\qquad
 M_-=2\ell-\tfrac12(k-b_\gamma).
\end{equation}
Thus $k\equiv b_\gamma\bmod 2$ and $|k-b_\gamma|\le4\ell$. On a root-to-peer path where the corrected factor is four, $P_\gamma$ must be a power of four, possibly with a negative exponent in a different dataset. On a path of length one the possible exponents of four are $-1,0,1,2,3$. The data realize only two of them. The parity is forced by the algebra. The narrower observed range reflects the particular sample.

A second expression uses the index $I=\prod i_\phi$ of the composite on free groups. Index multiplication and degree scaling give $R_F/R_E=4^\ell/I^2$. Therefore
\[
 \mathcal B(E,F)=P_\gamma
      \left(\frac{2^\ell T_E}{I T_F}\right)^2.
\]
On a marked comparison this determines $\sqrt{P_\gamma}$ from $I$ and the ratio of torsion orders. The positive choice of square root is forced by the positive real measures. This formula is a check on both the square on torsion and the placement of the regulator.

\section{Counting the marked forest}\label{iii:forest}

\subsection{From the degrees to the full list of comparisons}

The 288 directed arrows pair into 144 undirected edges. There are 186 vertices and 42 connected components. In a connected component with $n$ vertices at least $n-1$ edges are needed. Since $186-42=144$, each component attains this minimum and is a tree. The number of outgoing degree-two maps at a vertex is $2^{t_E}-1$ in the verified graph, because each nonzero two-torsion point determines one subgroup and all the targets are present and distinct. Thus every degree is one or three. If $u_1,u_3$ count these two types, then
\[
 u_1+u_3=186,\qquad u_1+3u_3=288.
\]
It follows that $u_1=135$ and $u_3=51$. This deduction can be made before any Selmer groups are computed.

There are 42 paths of length one starting at the 42 roots. Each root has degree at least one, so every root is a leaf. Every nonroot has exactly one parent. A degree-three nonroot has two children. These facts recover the two degree counts at every depth from the depth totals in Table~\ref{iii:depth}. For instance the 78 vertices at depth two require 39 branching vertices at depth one, leaving three degree-one vertices there.

\begin{table}[htbp]
\centering
\caption{Vertices by distance from the marked member of the component. The first row consists of the roots and contributes no nonempty comparison.}
\label{iii:depth}
\begin{tabular}{rrrrr}
\toprule
Depth & Degree one & Degree three & Vertices & Children\\
\midrule
0&42&0&42&42\\
1&3&39&42&78\\
2&69&9&78&18\\
3&15&3&18&6\\
4&6&0&6&0\\
\midrule
Total&135&51&186&144\\
\bottomrule
\end{tabular}
\end{table}

Grouping the model labels by the explicit class field and checking connectivity gives three components of size two, thirty of size four, six of size six and three of size eight. This determines the denominator for pairwise comparisons. For one component of size $n$ there are $n-1$ root comparisons and $\binom{n-1}{2}$ further unordered peer comparisons. Consequently
\[
 3\binom12+30\binom32+6\binom52+3\binom72
 =0+90+60+63=213.
\]
Together with the marked comparisons there are 357 unordered distinct within-component pairs. Cross-component pairs have no path in this graph and are excluded. The three components of size two are important precisely because they furnish no second edge on which to improve the rank bound.

\subsection{The 1,902 local tests}

A local record is indexed by source, target and place. Its primary data are the admitted classes and their dimension. A component product at a vertex lacks this information. Table~\ref{iii:locfreq} lists the ratios obtained as the number of admitted classes divided by two. It uses each directed arrow at two and infinity and both directions at each odd bad prime. The two orientations are dependent under \eqref{iii:duallocal}.

\begin{table}[htbp]
\centering
\caption{Local ratios on the 288 oriented arrows. Each row is stable under the place-specific duality involution.}
\label{iii:locfreq}
\begin{tabular}{lrrrrr}
\toprule
Places & $1/2$ & $1$ & $2$ & $4$ & Total\\
\midrule
Two &97&47&47&97&288\\
Odd bad &501&324&501&0&1,326\\
Real &144&144&0&0&288\\
\midrule
Total&742&515&548&97&1,902\\
\bottomrule
\end{tabular}
\end{table}

At odd places the $501$ instances of order four in the local quotient pair with as many trivial quotients. The $324$ remaining records have order two. At two the same symmetry would be incorrect. There are $97$ pairs with dimensions zero and three, and $47$ with dimensions one and two. At infinity there are $144$ decisions with dimensions zero and one. As an aggregate check, multiplying all directed factors at two gives $2^{144}$ and the product at infinity is $2^{-144}$. The odd factors contribute one. This test would miss a transposition of two prime labels having the same local ratio, which is why the local table must also be joined on the place field.

\subsection{From the dimensions on each edge to the root result}

Table~\ref{iii:edgefreq} groups the exact rows by the four dimensions from \eqref{iii:rankbound}. To keep a single orientation per undirected edge, choose the larger rational quotient first. In the tied row either orientation has the same four entries. The last column gives the two kernel dimensions conditional on sharp rational spans. The computation in Section~\ref{iii:two} identifies where that sharpness follows from the graph alone together with the supplied Kummer data.

\begin{table}[htbp]
\centering
\caption{One representative per edge, ordered by decreasing rational quotient dimension within each edge. The final two rows point from a root to its unique neighbour.}
\label{iii:edgefreq}
\begin{tabular}{ccrrc}
\toprule
$(m,n)$ & $(f,g)$ & Edges & $P_\phi$ & $(f-m,g-n)$\\
\midrule
$(4,0)$&$(4,0)$&39&16&$(0,0)$\\
$(3,1)$&$(3,1)$&40&4&$(0,0)$\\
$(2,2)$&$(2,2)$&23&1&$(0,0)$\\
$(4,0)$&$(6,0)$&32&64&$(2,0)$\\
$(3,1)$&$(5,1)$&10&16&$(2,0)$\\
\midrule
&&144&&\\
\bottomrule
\end{tabular}
\end{table}

The identification of the last two rows with the root edges is an incidence check on the labels. It does not follow from knowing that their counts add to 42. With that identification, there is a short proof of the finite part of Theorem~\ref{iii:main}. Each path out of a root starts with one edge of kernel ratio $2^2/2^0=4$. No other root lies in the component. Every later edge lies among the first three rows and has kernel ratio one in either direction. Formula~\eqref{iii:kernel} gives four along the whole path. For two peers, take the quotient of their two root comparisons. Both results are exact once the input dimensions and the rank hypothesis are accepted.

This proof explains a form of rigidity in the selected graph. The distance to the root can vary, as can the uncorrected local product. The only contribution to the corrected exponent comes at the first step. If a component had two marked leaves or a nontrivial kernel ratio on an interior edge, this particular argument would no longer apply. Neither the graph being a tree nor the presence of a rational two-isogeny would imply the value four on its own.

\section{Testing which factors can be omitted}\label{iii:diagnostics}

\subsection{The product depends on the path length and the indices}

Table~\ref{iii:paths} gives the complete joint distribution of distance and $P_\gamma$ on the root comparisons. The entries come from multiplying the directed Selmer ratios on the unique paths. One can recreate the same columns by summing $f-g$ along a path and dividing by two to obtain the exponent of four.

\begin{table}[htbp]
\centering
\caption{Raw global products for the 144 root-to-peer paths. In every occupied cell the corrected quotient is four.}
\label{iii:paths}
\begin{tabular}{rrrrrrrr}
\toprule
Length & 1&4&16&64&256&1,024&Total\\
\midrule
1&0&0&10&32&0&0&42\\
2&5&26&19&15&11&2&78\\
3&1&2&7&3&1&4&18\\
4&0&1&1&3&1&0&6\\
\midrule
Total&6&29&37&53&13&6&144\\
\bottomrule
\end{tabular}
\end{table}

The 29 direct agreements with the corrected answer correspond to $M_+=M_-$ in \eqref{iii:exponents}. None occurs at distance one. In the six cases with raw product one, the rational quotient correction is four. In the six cases with raw product $1\,024$, it is $1/256$. Those two extremes occur with the same multiplicity but at different distances. A rule based on selecting the shortest available path would fail already on all 42 immediate neighbours.

There are $42+2\cdot78+3\cdot18+4\cdot6=276$ edge occurrences in the 144 paths. The sum of the column exponents of four, counted with multiplicity, is
\[
 29+2\cdot37+3\cdot53+4\cdot13+5\cdot6=344.
\]
Summing \eqref{iii:exponents} with $b_\gamma=2$ yields
\[
 \sum_\gamma M_+=2\cdot276+344-144=752,\qquad
 \sum_\gamma M_-=2\cdot276-344+144=352 .
\]
Their difference of $400$ cancels exactly the difference between $2\cdot344$ and $2\cdot144$. These are useful cross-checks because a global interchange of the rational columns preserves their sum and reverses their difference. They concern repeated edge occurrences. Summing over the 144 distinct unoriented edges would give a different quantity.

\subsection{A long comparison and a cancellation}

For a concrete length-three comparison take the path
\[
 \texttt{194040co6}\longrightarrow\texttt{194040co4}
 \longrightarrow\texttt{194040co2}\longrightarrow\texttt{194040co1}.
\]
The four inputs in the order $C_F/C_E,\Omega_F/\Omega_E,R_F/R_E,T_E/T_F$ are $128,8,1/64,1/2$. The local product is $128\cdot8=1\,024$ and
\[
 1\,024\cdot (1/2)^2\cdot(1/64)=4.
\]
Since $R_F/R_E=4^3/I^2$, the composite free index is $64$. Each of the three individual indices is at most four and their product attains $4^3$. Thus all three equal four. This also follows directly from their directed edge rows. A mistake in the orientation of the determinant would replace $1/64$ by $64$.

For a different outcome on a shorter path take
\[
 \texttt{341202w5}\longrightarrow\texttt{341202w4}
 \longrightarrow\texttt{341202w6}.
\]
The same ordered inputs are $1,1,4,1$. Here the whole correction comes from the regulator. The composite index is $2$ and the local product is one. This is a comparison with identical Tamagawa products and periods, yet unequal determinants. In Section~\ref{iii:example} the identical Tamagawa products occur with equal determinants and the period alone gives the factor four. The same scalar answer can therefore be due to different terms in \eqref{iii:relative}.

\subsection{The effect of suppressing the real period}

Define $B_0(E,F)=\mathcal B(E,F)\Omega_E/\Omega_F$. This is the result of treating the periods as equal while retaining the other three inputs. Among the root comparisons the exact frequencies are
\[
\begin{array}{c|rrrrrr}
 B_0 &1/4&1/2&1&2&4&8\\ \hline
 \#\text{ paths}&2&6&27&70&34&5 .
\end{array}
\]
Thus the omission changes 110 results. Among those 110, the result falls below four on 105 paths and exceeds it on five. The difference is specific to the chosen direction from a marked root. It carries no information about a preferred orientation in an unmarked class. Reversing all endpoints reciprocates both $B_0$ and $\mathcal B$.

The five comparisons with $C_E=C_F$ give a more focused diagnostic. They occur in the classes \texttt{341202w}, \texttt{394485g} twice, \texttt{485826t} and \texttt{495482q}. Their raw products in this order, taking peers 1 and 3 in the second class, are $1,16,4,4,1$. The equality of the component products leaves room for period ratios as large as sixteen in this subset. A prime-labelled vector can still distinguish how a cancellation of component factors came about.

\subsection{The 213 controls between peers}

To make the frequency table independent of an arbitrary ordering of the peers, define $a(A,B)=|\log_4 P_{A\to B}|$. The path from the root to each peer gives exponents whose difference, up to sign, equals this number. The common initial segments cancel by duality. Counting each unordered pair once gives
\[
 \begin{array}{c|rrrrr}
 a(A,B)&0&1&2&3&4\\ \hline
 \#\text{ pairs}&44&75&75&13&6 .
 \end{array}
\]
For example, a raw factor $256$ or its reciprocal can occur even though the corrected factor is one. The first column supplies the 44 agreements in Theorem~\ref{iii:main}. Combining this count with the root-to-peer table finishes the verification of all finite counts in that theorem.

There are 26 peer pairs with equal $C$, 75 with equal $T$ and 54 with equal periods. These conditions overlap. Nine satisfy all three. Since the corrected value is one, their regulators must also agree. Four of those nine have different $t_E$ values as read from the degree of the vertex. Thus even a joint comparison of $C,T,\Omega,R$ misses a structural distinction in four of these nine pairs. Equality of the regulator alone still leaves the question of lattice isometry open. The index-one maps in the class \texttt{226920a} will settle it for one of the four.

\section{When the kernels determine the full two-primary groups}\label{iii:two}

\subsection{An edge criterion requiring no finiteness hypothesis}

Set $A_E=\shIII(E)[2^\infty]$ and similarly for $F$. The maps on these groups satisfy the two composition identities for multiplication by two. In particular $X_\phi\subseteq A_E[2]$. If $A_F[2]=0$ then $A_F=0$, since a nonzero element of order $2^n$ would yield an element of order two by multiplication by $2^{n-1}$. It then follows that $A_E=X_\phi$. One proves this last equality by mapping each element of $A_E$ to $A_F$ and using the inclusion in the opposite direction. This proves that all of $A_E$ is killed by two in this situation.

\begin{proposition}[Two sharp spans]\label{iii:tight}
If a single edge has $m+n=f+g=4$, the rank throughout the component is two and both endpoints of that edge have trivial two-primary group. If a second edge from $G$ to one of these endpoints has rational spans summing to four and forward excess $f-m=2$, then $A_G\simeq(\Z/2\Z)^2$.
\end{proposition}
\begin{proof}
The two inequalities \eqref{iii:rankbound} force rank two, and each Kummer span fills its Selmer group since $m\le f$, $n\le g$ and the sums are equal. Thus $X_\phi=X_\psi=0$. On $\shIII(E)[2]$ the image under $\phi$ lies in $X_\psi$. This forces every such element into $X_\phi$, proving $\shIII(E)[2]=0$. Interchanging $E,F$ gives the other vanishing. On the second edge the rank is already known. The rational spans are exact, so the kernel from $G$ has dimension two. Its target has trivial two-primary group. The preceding argument identifies the whole two-primary group of $G$ with this kernel.
\end{proof}

There are $39+40+23=102$ sharp edges in Table~\ref{iii:edgefreq}. They are precisely the edges between peers. Removing a marked leaf from a component of size at least four leaves a connected tree on at least three vertices, so every peer in it meets at least one sharp edge. Across the 39 larger components this accounts for
\[
 30\cdot3+6\cdot5+3\cdot7=141
\]
distinct vertices with trivial two-primary group. Attaching the 39 roots using the proposition accounts for 180 of the 186 vertices. This part of the conclusion is a consequence of the stated rational spans, local descents and incidence data. It does not require a Cassels pairing calculation to sharpen the rank upper bound.

\subsection{Why three components need another argument}

The remaining root labels are \texttt{392190k2}, \texttt{392190n2} and \texttt{428298m2}. Each lies in a two-vertex component. The dimensions in the direction from the root are $(m,n)=(3,1)$ and $(f,g)=(5,1)$. Thus the single edge originally gives $2\le r\le4$. Even if rank two is supplied independently, the kernel dimensions $(2,0)$ alone do not force the two-primary group at the peer to vanish.

A small group calculation exhibits the gap. Use $A=(\Z/4\Z)^2$ and $B=(\Z/2\Z)^2$, let $\phi_0:A\to B$ be reduction and let $\psi_0:B\to A$ send a class to twice any lift. Both composites are multiplication by two on their respective source groups. The kernels have dimensions two and zero, yet $B$ is nontrivial and $A$ contains points of order four. The alternative $A'=(\Z/2\Z)^2$, $B'=0$ with the zero maps has the same kernel dimensions. These are abstract systems of groups and homomorphisms. No claim that they arise from the named curves is needed for the logical distinction.

Additional information can be sought through higher descents and the images detected by the Cassels--Tate pairing \cite{xFisher,xYoga,xExplicit}. Here the extra input is the recorded rank and pairing calculation. The three components are especially useful when comparing verifiers. A program which returns the claimed absolute two-primary groups on these six vertices solely from the two dimensions of the kernels has missed a hypothesis.

\subsection{Reading the rank calculation correctly}

Write $d_E=\dim_{\ffIII}\selIII^{(2)}(E)$ and $a_E=\dim_{\ffIII}\shIII(E)[2]$. The full Kummer sequence gives
\begin{equation}\label{iii:full}
 d_E=r+t_E+a_E .
\end{equation}
For a finite abelian torsion group $T$, the groups $T/2T$ and $T[2]$ have equal order by the kernel and image formula. This explains the occurrence of $t_E$ in \eqref{iii:full}. Using $v_2(T_E)$ could overcount the contribution from cyclic factors of order four or more.

In the notation of the PARI/GP \texttt{ellrank} documentation \cite{mePARI}, write $r_1,r_2$ for the lower and upper rank bounds and put
\[
 s_E=\dim_{\ffIII}\bigl(\shIII(E)[2]/2\shIII(E)[4]\bigr),\qquad
 r_2=d_E-t_E-s_E .
\]
A reported value of $s_E$ is therefore a quotient dimension. With \eqref{iii:full} we obtain the more informative identity
\begin{equation}\label{iii:gap}
 r_2-r=a_E-s_E=\dim_{\ffIII}2\shIII(E)[4].
\end{equation}
If $r_1=r_2$, then $r=r_2$ and $2\shIII(E)[4]=0$. An element of order at least four in $A_E$ would give an element of exact order four, contradicting this conclusion. Thus $A_E=\shIII(E)[2]$ and $a_E=s_E$. With unequal bounds, a zero value of $s_E$ still permits a nontrivial subgroup $2\shIII(E)[4]$.

The RC4 records have $r_1=r_2=2$ for all 186 vertices, with $s_E=2$ at the 42 roots and $s_E=0$ at the 144 peers. Given these inputs, \eqref{iii:gap} resolves the six outstanding vertices and agrees with Proposition~\ref{iii:tight} on the other 180. The 42 roots and the 93 peers of degree one have $t_E=1$, and the 51 peers of degree three have $t_E=2$. Hence the full $2$-Selmer dimensions are five on 42 vertices, three on 93 and four on 51. This count uses no numerical estimate of $\#\shIII(E)$.

\subsection{A dimension identity and its domain}

Every edge in the supplied graph now has an endpoint with trivial two-primary group. The kernel comparison \eqref{iii:kernel} consequently yields
\[
 \mathcal B(E,F)=\frac{\#A_E}{\#A_F}
\]
along every path here. Since all these groups have exponent dividing two, \eqref{iii:full} gives
\begin{align}
 d_E-d_F
 &=t_E-t_F+v_2\!\left(\frac{\Omega_F}{\Omega_E}\right)
       +v_2\!\left(\frac{C_F}{C_E}\right)\nonumber\\
 &\hspace{1.7em}+2v_2\!\left(\frac{T_E}{T_F}\right)
       +v_2\!\left(\frac{R_F}{R_E}\right).
 \label{iii:dimformula}
\end{align}
The period and regulator ratios are rational by the isogeny formulas. The valuations apply to these ratios. No valuation on an individual transcendental period is being proposed. In the special case of equal $C,T,R$ the only terms left on the right are $t_E-t_F$ and the valuation of the period ratio.

The hypotheses in this deduction matter separately. If the exponent can exceed two then the order of $A_E$ no longer determines $a_E$. If only the kernels on an edge are known, the preceding group example shows that one cannot automatically identify them with the full two-primary groups. And when absolute rank has not been established, interpreting a gap in the isogeny descent as a nontrivial Tate--Shafarevich group may confuse missing rational points with a genuine obstruction.

Finally let $p$ be odd. Multiplication by two is an automorphism on any $p$-primary torsion group. Injectivity follows from coprimality and surjectivity follows by inverting two modulo the order of each element. The two isogenies between adjacent vertices therefore induce isomorphisms on their $p$-primary groups, with inverse obtained by composing the dual with this inverse of multiplication by two. This is true without assuming that the groups are finite. It explains why an odd-primary contribution can be invisible throughout a component. Other methods are needed to study it \cite{iwasawa}. Results for particular analytic ranks or families \cite{xMiller,xJSW,xMajority} cannot by themselves determine that common group on this selected list.

\section{An explicit calculation in the class 485826t}\label{iii:example}

Write $E_i$ for the curve numbered $i$ in this class. The central vertex $E_2$ has three neighbours $E_1,E_3,E_4$. The path of primary interest is $E_4\to E_2\to E_1$. There is no direct degree-two map between these leaves. We give sufficient arithmetic to check the local comparison and the key isometry by hand. The first stage proves local dimensions from square witnesses and duality. The second stage identifies the actual global subspaces. The third uses rational points to identify two sublattices.

\subsection{Equations and translations}

All four minimal models have $(a_1,a_2,a_3)=(1,1,1)$. The two remaining coefficients and the roots giving the outgoing maps to $E_2$ are as follows.
\[
\begin{array}{c|rr|r|rr}
 i&a_4&a_6&w&A&B\\ \hline
 1&-5082&137319&164&497&1024\\
 2&-5402&118631&\text{multiple}&\multicolumn{2}{c}{\text{central model}}\\
 3&11918&742151&-205&-610&314721\\
 4&-27842&-1694521&-461&-1378&187489
\end{array}
\]
For instance the source $E_4$ has $a_0=5$ and $b_0=8(1-55684)=-445464$. Using $w=-461$ gives $A=5-1383=-1378$ and
\[
 B=3\cdot461^2-10\cdot461-445464=187489=433^2.
\]
Its quotient has $a=2756$ and $b=1148928=2^{11}\cdot3\cdot11\cdot17$. The change to $E_2$ has $u=2,k=-912$. On $E_1$ the corresponding quotient has $a=-994$, $b=242913=3\cdot11\cdot17\cdot433$, with $u=1,k=333$. The central cubic has roots $-333,100,228$. In particular the two dual roots $-k/u^2$ are $228$ and $-333$, which are distinct. The remaining root $100$ is the dual kernel of the map from $E_3$.

The conductor factors as $2\cdot3\cdot11\cdot17\cdot433$. Denote the arrow $E_i\to E_2$ by $i+$ and its reverse by $i-$. For $i+$ the test uses the quotient coefficients $(a,b)$ and for $i-$ it uses the translated source $(A,B)$. Changing the orientation without changing the coefficients would test the wrong subgroup.

\subsection{Twenty-two witnesses in place of a full search}

Table~\ref{iii:witness} gives independent generators for the full local image on one of the two orientations for each finite prime and each of the two pairs of curves. An entry $(d,t)$ means evaluate the cleared form $G_d(t,1)$ of \eqref{iii:clear}. The last column records the valuations in the same order. For two the resulting odd parts are all one modulo eight. For the odd places Table~\ref{iii:witness} also gives the unit residues. All the valuations are even and the displayed residues are squares in the corresponding unit group.

\begin{table}[htbp]
\centering
\caption{Short certificates of full local images. The three classes $3,5,2$ generate the squareclasses at two. At each odd prime the two classes are a nonsquare unit and the prime.}
\label{iii:witness}
\small
\begin{tabular}{crlrr}
\toprule
Arrow & $p$ & $(d,t)$ & Unit residues & Valuations\\
\midrule
$4+$ &2 &$(3,8),(5,8),(2,0)$&$1,1,1$&$8,8,12$\\
$1-$ &2 &$(3,416),(5,64),(2,8)$&$1,1,1$&$12,10,8$\\
$4+$ &3 &$(2,1),(3,1)$&$1,1$&$0,2$\\
$1+$ &3 &$(2,1),(3,0)$&$1,1$&$0,2$\\
$4+$ &11&$(2,2),(11,0)$&$4,3$&$0,2$\\
$1+$ &11&$(2,1),(11,2)$&$3,1$&$0,2$\\
$4+$ &17&$(3,4),(17,0)$&$9,9$&$0,2$\\
$1+$ &17&$(3,2),(17,0)$&$8,9$&$0,2$\\
$4-$ &433&$(5,1299),(433,1)$&$416,354$&$2,2$\\
$1+$ &433&$(5,1),(433,0)$&$389,128$&$0,2$\\
\bottomrule
\end{tabular}
\end{table}

For example, take $4+$, $p=2$, $d=3$ and $t=8$. Dividing the value of $G_3(8,1)$ by $2^8$ gives
\[
 27\cdot16+689\cdot9+3\cdot4488
 =20097\equiv1\pmod8 .
\]
Thus this class is present without a search through residue balls. For $4-$ at $433$, the choice $d=433,t=1$ gives $433^2(433-1378+433)=-512\cdot433^2$. Its unit residue is $354$, a square modulo $433$. Each of the other lines involves the same test. The generator lists have lengths $3,3,2,2,2,2,2,2,2,2$, hence 22 evaluations in all.

The real images are decided by the sign test. For $4+$ the coefficient $a$ is positive and the two quadratic roots are real and negative. For $1+$ that coefficient is negative and both roots are positive. The forward real image therefore has dimension one for $4+$ and zero for $1+$. The finite tests and \eqref{iii:duallocal} now determine every forward ratio in the following array.
\[
\begin{array}{c|rrrrrr|r}
  &2&3&11&17&433&\infty&\text{Product}\\ \hline
  4+&4&2&2&2&1/2&1&16\\
  1+&1/2&2&2&2&2&1/2&4
\end{array}
\]
This argument for the smaller images uses local duality in the elementary form \eqref{iii:duallocal}. It supplies a short alternative to the obstruction trees. It does not constitute a separate proof of the local index formula used to obtain duality.

\subsection{A global calculation with all four squareclass spaces}

On $4+$ the signed global generators are $-1,2,3,11,17$. Every place in the support supplies the full image. At $433$ the image is trivial, but all five generators are squares there. This can be checked by raising each to the power $216$ modulo $433$. Hence all $2^5$ candidates pass. On $4-$ the global generators are $-1,433$. The sign excludes $-1$, while $433$ is one modulo eight and one, four and eight modulo $3,11,17$, respectively. These are square residues. The image at $433$ is full. Thus the surviving group is generated by $433$.

For $1+$ the sign restricts to positive candidates, leaving $3,11,17,433$. The additional condition at two requires the product to be one modulo eight. The residues of these generators are $3,3,1,1$, so the exponents of $3$ and $11$ must agree. The other finite images on this orientation are full. The surviving generators may be taken as $33,17,433$. For $1-$ start with $-1,2$. The condition at three leaves $1,-2$, and $-2$ is a square at $11,17,433$. The local images at two and infinity are full. Consequently the dimensions $(f,g)$ for $4+$ and $1+$ are $(5,1)$ and $(3,1)$, respectively.

In particular the product ratio on the path $E_4\to E_2\to E_1$ is $2^{5-1}/2^{3-1}=4$. The dimensions in the two numerator groups have been determined individually from squareclasses. A calculation which started only from the ratios $16$ and $4$ would also permit dimension pairs $(4,0)$ and $(2,0)$ until further constraints were imposed. This example illustrates exactly what the individual descent calculation adds to the product comparison.

\subsection{The marked character calculation}

On $E_2$ the two listed nontorsion points in the original coordinates are
\[
 P=(7455/125,10499/125),\qquad
 Q=(-3549/343,-141287/343).
\]
The displayed rational two-torsion generators have $X$-coordinates $-333$ and $100$. Denote them by $U$ and $V$. For the incoming map from $E_i$ take the squareclass of $u^2X+k$, replacing a zero by $b$ as in the Kummer rule. Table~\ref{iii:chars} gives representatives after removing square factors. The last column records the two bits remaining for $P,Q$ after quotienting by the span of the torsion classes.

\begin{table}[htbp]
\centering
\caption{Squareclasses on the common target. An entry one in the final bit pair means a nontrivial class modulo the image of torsion.}
\label{iii:chars}
\small
\begin{tabular}{crrrrrrc}
\toprule
$i$&$u$&$k$&$P$&$Q$&$U$&$V$&Bits\\
\midrule
1&1&333&14289&14289&242913&433&$(1,1)$\\
3&2&$-400$&866&$-433$&$-433$&$-866$&$(1,0)$\\
4&2&$-912$&66&$-33$&$-561$&$-2$&$(1,1)$\\
\bottomrule
\end{tabular}
\end{table}

For example $4X(P)-912=1056/25$ and $4X(Q)-912=-52800/49$, representing $66$ and $-33$. Their product is $-2\cdot33^2$. Thus the two classes agree after dividing out by the torsion image, which contains $-2$. Neither lies in the torsion span $\{1,-561,-2,1122\}$. For $i=1$ the two values before removing squares are $14289/25$ and $14289/49$. Their common class $33\cdot433$ is outside the torsion span generated by $3\cdot11\cdot17\cdot433$ and $433$. For $i=3$, the second value has the class $-433$ already supplied by $U$, whereas the first has the class $866$. These checks give the last column without relying on a comparison of real quantities.

For each of the three rows the torsion columns have independent classes. With the remaining nontorsion class, the rational span has dimension three. The dual rational dimension one on each of the three edges gives $V_\phi=8,V_\psi=2$ at rank two. In particular the free index is $8\cdot2/(2\cdot4)=2$ on each arrow to $E_2$. The rank-two input can already be obtained on $1+$ by the sharp spans in the table of edge types. More explicitly, the dual torsion point on the translated $E_1$ has class $1024=1$ modulo squares, but the point with original abscissa $9$ has translated abscissa $36-164=-128$, of class $-2$. This supplies the needed dual dimension for that edge.

The quotient $\Lambda_{E_2}/\phi_i\Lambda_{E_i}$ now has order two. Its quotient map defines a character $\chi_i$ on $\Lambda_{E_2}/2\Lambda_{E_2}$. On the pair $P,Q$ the first and second rows of Table~\ref{iii:chars} form an invertible matrix over $\ffIII$. Therefore these two points span the two-dimensional space modulo two. This argument avoids assuming that $P,Q$ are a basis over $\Z$. The equality of the first and last rows implies $\chi_1=\chi_4$ on the whole space. Taking inverse images of their kernels yields
\[
 \phi_1\Lambda_{E_1}=\phi_4\Lambda_{E_4}\subset\Lambda_{E_2}.
\]
Both maps are injective on the free parts and scale the pairing by two. Applying the inverse of $\phi_1$ on this common image after $\phi_4$ gives an integral isometry $\Lambda_{E_4}\simeq\Lambda_{E_1}$. This inverse is an inverse on a lattice image. This argument concerns lattices and gives no isomorphism of the two elliptic curves.

\subsection{A complete reconciliation of the jump}

The recorded component vectors in the order $(2,3,11,17,433)$ and the relevant dimensions are
\[
\begin{array}{c|c|rrrrr}
 & (c_2,c_3,c_{11},c_{17},c_{433}) & C&T&t&s&d\\ \hline
 E_4&(3,1,1,1,4)&12&2&1&2&5\\
 E_2&(6,2,2,2,2)&96&4&2&0&4\\
 E_1&(12,1,1,1,1)&12&2&1&0&3 .
\end{array}
\]
The central model is a peer, as is $E_1$. On $4+$ the component ratio $8$ combines with $u/h=2$ to give $16$. On $1+$ the same component ratio combines with $u/h=1/2$ to give four. The torsion orders and lattice determinants cancel on the two-edge path. The finite product ratio is $12/12=1$ even though the local vectors change at two and $433$. This leaves $\Omega_{E_1}/\Omega_{E_4}=4$ as the entire contribution to \eqref{iii:relative}. Since $t_{E_1}=t_{E_4}$, equation \eqref{iii:dimformula} gives the observed difference $5-3=2$.

\section{Nine comparisons with equal scalar inputs}\label{iii:controls}

The nine peer pairs of Section~\ref{iii:diagnostics} offer a way to test the distinction between the regulator and the entire lattice. The pairs match in $C,T,\Omega$ and, as a consequence of the path identity, in $R$. Here we give all their paths and the free indices along them. Where the available maps settle the isometry question, we indicate how. The broader problem of constructing curves with common BSD invariants has other formulations \cite{xSame}. In the present comparison the order of rational torsion is one scalar. Equality of torsion groups is a strictly stronger requirement.

\begin{table}[htbp]
\centering
\caption{The nine unordered peer pairs with the same $C,T,\Omega$. Each path lists curve numbers within one Cremona class. The indices follow the displayed orientation. The last column concerns equality of lattices by the particular maps studied here.}
\label{iii:nine}
\small
\begin{tabular}{lcccl}
\toprule
Class & Path & Free indices & $(t_E,t_F)$ & Isometry test\\
\midrule
\texttt{226920a}&$3,2,4$&$4,1$&$(1,2)$&Common source\\
\texttt{256410q}&$2,3$&$2$&$(2,2)$&Open\\
\texttt{256410q}&$4,2,3,6$&$4,2,1$&$(1,1)$&Open\\
\texttt{341202w}&$3,2,4$&$2,2$&$(1,2)$&Equal images\\
\texttt{389298cf}&$1,2$&$2$&$(1,2)$&Open\\
\texttt{451248f}&$2,3$&$2$&$(2,1)$&Open\\
\texttt{453390bu}&$1,2,3$&$2,2$&$(1,1)$&Distinct images\\
\texttt{457470j}&$1,2,3$&$2,2$&$(1,1)$&Distinct images\\
\texttt{499290e}&$1,2,3$&$4,1$&$(1,1)$&Common source\\
\bottomrule
\end{tabular}
\end{table}

Each index list in Table~\ref{iii:nine} has product $2^\ell$, as follows from equality of the determinants. A path with indices $(4,1)$ can be reoriented from its middle vertex so that both outgoing free indices are one. Since both outgoing maps multiply the form by two, the two target lattices are isometric. A path with indices $(2,2)$ instead permits a comparison of the two incoming images in the middle lattice. Distinct images leave the abstract isometry question open, since an isometry need not arise from the given embeddings.

\subsection{Two common-source comparisons}

Let $A=\texttt{499290e1}$, $B=\texttt{499290e3}$ and $H=\texttt{499290e2}$. The component vectors at $(2,3,5,11,17,89)$ are
\[
 c(A)=(2,1,1,2,1,1),\quad
 c(H)=(2,2,2,2,2,2),\quad
 c(B)=(1,1,2,1,2,1).
\]
Both outer curves have $C=4$ and $T=2$. The middle one has $C=64$ and $T=4$. The two arrows from $H$ have $i=1$ and hence $R_A/R_H=R_B/R_H=4$. In this case both period ratios to the middle curve are one. The two pairs of isogeny Selmer dimensions from $H$ are $(0,4)$, in agreement with the raw ratio $1/16$ on each outgoing arrow. Returning along the first and going out along the second gives $16\cdot(1/16)=1$.

Both outer curves have $t=1$ and $s=0$, so both full Selmer dimensions are three. Their lattice isometry follows from the index-one maps and their common source. This gives the promised example in which different vectors at labelled primes are insufficient to force a change in dimension. The prime labels remain important for verifying each local calculation. For instance the component ratio on the two outgoing edges already differs at two, even though the two total products agree.

Now let $A=\texttt{226920a3}$, $B=\texttt{226920a4}$ and $H=\texttt{226920a2}$. At $(2,3,5,31,61)$ the vectors are
\[
 c(A)=(2,2,2,8,1),\quad
 c(H)=(4,4,4,4,2),\quad
 c(B)=(2,2,2,2,4).
\]
The outer products are both $64$. The maps from $H$ both have $i=1$, so the same lattice argument applies. On both maps $u=1$ and $h=2$, giving $\Omega_A=\Omega_B=\Omega_H/2$. This time the outer torsion orders are four. Exactly one nonzero point of order two is rational on $A$, whereas all three are rational on $B$. Thus the rational torsion groups have types $\Z/4\Z$ and $(\Z/2\Z)^2$ respectively. The common rank and the vanishing at both peers give dimensions three and four in \eqref{iii:full}. The term $t_E-t_F$ in \eqref{iii:dimformula} is indispensable even when the lattices agree and all four scalar inputs match.

\subsection{A second equality of index-two images}

In the class \texttt{341202w} consider the incoming maps to model 2 from models 1, 3 and 4. The common target has equation $[1,0,0,-203954,34636164]$. In the projective notation of the input table, with $(x,y)=(x_0/z_0,y_0/z_0)$, the four listed points are
\[
 [148220:-4850938:125],\quad [-780:172226:27],\quad
 [520:8062:1],\quad [228:-114:1].
\]
The final two generate the recorded torsion, of type $\Z/2\Z\oplus\Z/4\Z$. The first two give the two columns of character evaluations after the torsion image is removed. As in the earlier example, write $U,V$ for the last two points and $P,Q$ for the first two.
\[
\begin{array}{c|rr|rrrr|c}
 i&u&k&P&Q&U&V&(\chi_i(P),\chi_i(Q))\\ \hline
 1&1&2081&170601&1&4161&2993&(1,0)\\
 3&2&-3648&5986&-2&73&-2993&(1,1)\\
 4&2&-4672&114&-2&57&-1&(1,1)
\end{array}
\]
The entries under the point labels are squareclass representatives. For the second row the product of the first two classes is $-4\cdot2993$, in the torsion span. For the third it is $-4\cdot57$, again in the torsion span. Neither individual input is in that span on either row. The first row gives a second independent character, so $P,Q$ form a basis modulo two. The incoming images from 3 and 4 are therefore equal. In particular their free lattices are exactly isometric.

The two outer curves in this comparison have $C=256,T=4$ and equal periods. Their different degrees, one and three, give $t=1$ and $2$. Both have trivial two-primary group from Proposition~\ref{iii:tight}. This yields another change of full Selmer dimension from three to four, now certified using index-two embeddings. In the class \texttt{226920a} the free-group comparison used surjective maps. An inference attributing the change of dimension merely to one choice of lattice embedding would have to account for both patterns.

\subsection{What a failed image comparison says}

The two remaining paths of index type $(2,2)$ provide controls for the preceding argument. The same squareclass calculation on model 2 gives the following pairs of characters for arrows from models 1 and 3.
\[
\begin{array}{c|cc|cc}
 &\chi_1(P)&\chi_1(Q)&\chi_3(P)&\chi_3(Q)\\ \hline
 \texttt{453390bu}&1&1&1&0\\
 \texttt{457470j}&1&0&1&1
\end{array}
\]
In the first class the disagreement is on $Q$. Its value is $-119$ modulo squares for the first map with torsion generators represented by $17,-127$. For the third map it is $1$. In the second class the same point column gives $1$ for the first map and $13$ for the third, whose torsion generators have classes $78,26$. These are exact witnesses that the two images differ.

It would be an error to infer nonisometry from this observation. Even in the standard square lattice the index-two subgroups defined by even first coordinate and even second coordinate are different, yet a coordinate interchange is an isometry. To settle an outstanding pair by Gram matrices one would need to test integral basis changes with rigorous control of the height values. If $G_A,G_B$ are positive definite and $U^{\mathsf T}G_BU=G_A$ with $U\in\mathrm{GL}_2(\Z)$, its columns $v_j$ satisfy
\[
 \|v_j\|_2^2\le \frac{(G_A)_{jj}}{\lambda_{\min}(G_B)} .
\]
An upper bound on the two diagonal entries and a strictly positive lower bound on the smallest eigenvalue give a finite search region. Rational interval endpoints can exclude candidates by disjointness. Overlapping intervals alone would leave exact equality open. This is a case where an algebraic identification of images, when available, supplies a more decisive proof than repeated increases in precision \cite{rump,moore}.

\section{A separate boundary on analytic order}\label{iii:analytic}

The curve \texttt{234446a1}, with coefficients $[1,-1,0,-79,289]$, is a control outside the marked rank-two sample. Its appearance in the earlier record has a specific purpose. The relative calculation deliberately avoided dividing by a Taylor coefficient whose nonvanishing might be undecided. This control shows how a very narrow interval can leave exactly that question open.

\subsection{An implication from four Taylor coefficients}

Let $h=s-1$ and let $G(h)=A(h)L(E,1+h)$ denote a nonzero constant multiple of the completed series. For example, the usual completion has factor $N^{(1+h)/2}(2\pi)^{-1-h}\Gamma(1+h)$, which is analytic and nonzero at zero. The coefficient convention absorbs the chosen nonzero scaling into $A$. Modularity gives the functional equation used here \cite{meBCDT,meDiamond}. With sign $+1$ the function $G$ is even. Write $g_j=[h^j]G(h)$.

\begin{lemma}\label{iii:order}
Suppose $G$ is even, $L(E,1)=0$, $A(0)\ne0$ and $g_4\ne0$. The order at the centre is either two or four. It is four precisely when $L''(E,1)=0$.
\end{lemma}
\begin{proof}
The constant term vanishes, and the terms of degrees one and three vanish by evenness. The nonzero coefficient of degree four bounds the order above by four. The only earlier possible nonzero term has degree two. Since $A$ is a unit in the ring of convergent power series at zero, multiplication by it preserves order. In particular $L'(E,1)=0$ and $g_2=A(0)L''(E,1)/2$. The assertion follows.
\end{proof}

The exact central value and sign are taken from the archived arithmetic record. The enclosure record uses 768 bits, a cutoff of $12\,610$ and a series length of 645. Its rational endpoints imply the weaker, easily inspected inequalities
\[
 -10^{-73}<\inf I_2<0<\sup I_2<10^{-73},
 \qquad 8<\inf I_4\le\sup I_4<10 ,
\]
where $I_j$ contains the reported scaled coefficient $g_j$. The latter inequality supplies the nonvanishing hypothesis. The former is compatible with either possibility in Lemma~\ref{iii:order}. The records and the logical implication can be checked separately from the construction of the enclosures. A replay that only tests the endpoints does not independently rederive the modular value, the functional equation or the truncation bound.

\subsection{Why the interval cannot establish exact equality}

Choose any nonzero rational number $\varepsilon$ strictly inside $I_2$ and any $c\in I_4$. The formal series $ch^4$ and $\varepsilon h^2+ch^4$ agree with all the vanishing and enclosure conditions just used. They have distinct orders. These series are tests of the finite information, with no assertion that either is a completed $L$-function. Extra structure can decide equality only if it supplies an additional theorem or a nonvanishing certificate. In particular there is no assumed positive spacing between distinct possible values of $g_2$.

The cutoff and working precision are relevant to reproducing a numerical enclosure \cite{meDok,meRub,meArb}. Neither parameter creates the missing spacing result. A root number and an algebraic rank likewise have different meanings in the absence of a theorem identifying analytic order. The rank-two quotient identities remain valid with the analytic order of the control unresolved.

\section{How to audit the additional comparisons}\label{iii:reading}

The finite aggregation reads the recorded vertices, edge indices, Selmer dimensions and local classes. It also reads the original models for the character tests. The principal inputs to the aggregation are shared with RC4. Identical results on those rows cannot establish that the rows arose from the correct input curves.

\subsection{Reconstructing the tables in a different order}

Begin with the vertex key in \path{data/within_classes.csv} and the ordered edge keys in \path{atlas/edges.csv} and \path{data/selmer_edges.csv}. The graph calculation uses the class field and the historical mark only. It never compares rounded values of the period, regulator, leading term or the earlier geometric score. Reject duplicate keys and require equal sets of directed edges. For each edge, multiply the class-count ratios in \texttt{data/places.csv}, check the paired local dimensions under reversal, and compare the result with $2^{f-g}$. The lower dimensions must sum to four and each must be bounded by the corresponding upper dimension.

Next start at the marked member of each class and traverse the tree. Accumulate path length, raw exponent, both sums of rational dimensions and the signed period exponent. In the edge file the stored period is $\Omega_E/\Omega_F$. Negating its binary exponent gives the target-over-source orientation of \eqref{iii:raw}. These accumulations suffice for the path histogram and for the count after suppressing the period. The grouping check that compares a kernel excess with the historical mark is a test of agreement. The mark itself is never a proof of the excess.

For the peer controls use differences of accumulated quantities. This eliminates repeated portions of the two paths from the root. Reconstruct each of the nine matching paths between its own endpoints and check the product of its indices against $2^\ell$. This extra comparison can detect a reversal of an individual index even if a determinant comparison based on rounded decimals would be inconclusive.

\subsection{Checking the short certificates}

For Table~\ref{iii:witness} use $p,d,t$, the valuation and the unit residue for every generator with its orientation. Evaluation uses the integral polynomial \eqref{iii:clear} directly. For the character tables the proposed representatives are checked by multiplying each by the actual transformed abscissa and testing whether the positive numerator and denominator are perfect squares. The zero-abscissa case uses $b$. Each tested translation satisfies all three equations in \eqref{iii:change}. Enumerate the four elements generated by the two torsion columns modulo squares and verify their pairwise distinction. The resulting two-bit rows determine the kernel comparisons.

The checks depend on arithmetic inputs at several distinct points. Correctness of a transformed point does not by itself establish a complete torsion list. Exact rational spans give the full quotient dimensions only under a matching upper bound. Agreement of two descriptions of a period ratio presupposes identification of the same two minimal differentials. Finally a theorem about integer products, even if checked formally, applies to an elliptic curve only through the mathematical interpretation of its integer inputs. This separation of a checked statement from its intended interpretation also guides the earlier papers in the series \cite{seriesI,seriesII}. It gives a way to locate a disagreement without discarding evidence for the other parts of the comparison.

\section{Reconstructing the 288 groups from local subspaces}\label{iii:binary}

The intersection in \eqref{iii:intersect} permits a second computation of every global isogeny Selmer dimension. It also answers a question about the evidence in a local test. Given a fixed list of candidate squareclasses, what would change if the condition at one place were lost? This question concerns the dimension of a global space. A local factor in the product \eqref{iii:cassels} can be numerically important even when the corresponding condition adds no new linear constraint to that space.

\subsection{Two calculations on identical local input}

For each arrow, take the source model and kernel root, recover $A,B$ from \eqref{iii:short} and use the target coefficients $a=-2A$, $b=A^2-4B$. Check that the prime divisors of $2Bb$ occur in the supplied finite places. Order the candidate generators $g_i$ as $-1$ followed by the distinct prime factors of $|b|$ in increasing order. Their rational squareclasses are independent by the sign and valuations. A binary column $x$ represents the signed squarefree integer $d(x)=\prod_i g_i^{x_i}$.

The first method explicitly tests every $d(x)$. For each place $v$ let $\mathcal R_v$ denote the recorded representatives of the local Kummer image. The integer $d(x)$ passes at $v$ if and only if some $r\in\mathcal R_v$ makes $d(x)r$ a square in $\Q_v$. At an odd prime the test removes square powers of the prime, rejects odd valuation and applies the quadratic character to the unit. At two it checks the odd part modulo eight. At infinity it checks positivity. This method retains the signed global representatives themselves.

The second method encodes the local groups as vector spaces. For odd $p$, the two coordinates are the nonsquare bit of the unit part and the valuation modulo two. For $p=2$ the odd residues $1,3,5,7$ correspond respectively to the pairs $(0,0),(1,0),(0,1),(1,1)$, with valuation parity as a third bit. The real coordinate is one for a negative number. The code checks that the local representatives are distinct in this encoding, include the identity and form a subspace $L_v$ of the recorded dimension.

Let $M_v$ be the binary matrix whose $i$th column is the encoding of $g_i$ at $v$. Obtain a basis of the annihilator of $L_v$ under the ordinary coordinate dot product and put its rows in $H_v$. This dot product is a device for describing linear equations. No identification with a local Tate pairing is required. Stacking the rows of $H_v M_v$ for all tested $v$ gives a matrix $K$.
\begin{proposition}\label{iii:matrixprop}
The classes found by the direct square test are exactly $\{d(x):Kx=0\}$. For $n$ generators the dimension is $n-\rkIII K$.
\end{proposition}
\begin{proof}
The encoding is additive on products of squareclasses, so $d(x)$ has local image $M_vx$. Membership in $L_v$ is equivalent to annihilation by $H_v$ because the double annihilator of a subspace in a finite-dimensional vector space is that subspace. This condition at every place is $Kx=0$. Injectivity of the generator description and the rank-nullity formula give the dimension.
\end{proof}

The implementation uses reduced row echelon form and constructs a nullspace basis by setting one free coordinate at a time. It then expands the basis and compares the entire resulting set with the direct method. Only after all the intersections have been reconstructed does it compare the dimensions with the archived forward and dual columns. The two computations agree as sets for all 288 arrows, and the dimensions agree with both orientations of the original records. The common local images remain inputs. The two algorithms could agree on an erroneous image if it still formed a subspace and escaped the separate local tests.

\begin{table}[htbp]
\centering
\caption{Frequencies from the intersections. Each row counts 288 arrows. The dimension in the last row is the difference of the first two quantities on each individual arrow.}
\label{iii:ranks}
\small
\begin{tabular}{lrrrrrrrr}
\toprule
Value&0&1&2&3&4&5&6&7\\
\midrule
Candidate generators $n$&0&4&33&55&86&56&49&5\\
Independent equations $\rkIII K$&41&73&86&70&17&1&0&0\\
Isogeny Selmer dimension&71&50&46&40&39&10&32&0\\
\bottomrule
\end{tabular}
\end{table}

Summing $2^n$ over the arrows gives $7\,524$ candidates. Summing $2^{n-\rkIII K}$ gives $3\,667$ admitted classes, counting the identity on each arrow. These are counts of ordered pairs of an arrow and a class on that arrow. The same rational integer can occur on many different arrows.

\subsection{Removing one condition}

Write $K_{-v}$ for the matrix after removing the entire block at $v$, keeping the global candidates fixed. The dimension gain is
\[
 \delta_v=\rkIII K-\rkIII K_{-v}.
\]
If it is positive, a vector of a basis of $\ker K_{-v}$ must lie outside $\ker K$. The program retains such a representative and checks it at every place. Among 1,902 deletions, 63 enlarge the global space and every positive gain is one. The 63 consist of six real places, 26 places at two and 31 odd places. There are 237 arrows with no individually indispensable place, 39 with one and 12 with two. The equality $39+2\cdot12=63$ counts the same events by arrow.

For the arrow $\texttt{226005g1}\to\texttt{226005g2}$ the generators in order are $-1,3,5,13,19,61$. Write the corresponding coordinates as $s,x_3,x_5,x_{13},x_{19},x_{61}$. The two effective equations are
\[
 s=0 \quad(\infty),\qquad s+x_3+x_{19}=0 \quad(2).
\]
Thus a basis of admissible classes is $5,13,57,61$. Dropping the real condition admits $-3$. Dropping the condition at two admits $3$. Each class violates only the deleted condition. These explicit witnesses distinguish a genuinely active condition from one which merely occurs in the computation.

For $\texttt{485826t1}\to\texttt{485826t2}$ the sign appears twice, once at infinity and again among the equations at two. In the ordered coordinates for $-1,3,11,17,433$ the dyadic equations are $s=0$ and $x_3+x_{11}=0$. The surviving basis $33,17,433$ reproduces the hand calculation. Removing the real block leaves the same space. Removing the dyadic block alone admits the class $3$. The real local ratio is $1/2$ in this example, despite the redundancy of its sign equation in the global intersection.

\subsection{How many places suffice simultaneously?}

A different test chooses the smallest number of places whose stacked rows span the row space of $K$. The program removes blocks with zero row space and enumerates subsets of the remaining places in increasing cardinality. For each candidate it compares reduced row echelon forms. It retains every successful subset at the first cardinality that succeeds. This proves minimality for that arrow on the supplied candidate space. A common set of places for several arrows would be a different optimization problem.
\[
\begin{array}{c|rrrrr}
 \text{Minimum number of places}&0&1&2&3&4\\ \hline
 \text{Arrows}&41&112&97&34&4
\end{array}
\]
Here a minimum of zero means all signed candidates pass the recorded local subspaces. Establishing the permitted global support and the local facts still requires arithmetic input. A minimum of four occurs on four arrows. Each of those arrows has no individually indispensable place, illustrating that deleting conditions one by one from the full list and deleting several at once have different effects.

The arrow $\texttt{194040co2}\to\texttt{194040co3}$ gives a small example of the same distinction. It has five generators $-1,2,3,7,11$ and no nontrivial class survives. Its five coordinates in order are $s,x_2,x_3,x_7,x_{11}$. Three of the blocks give the following equations.
\[
\begin{array}{c|l}
 \infty &s=0\\
 2 & s+x_3+x_7+x_{11}=0,\quad x_2=0\\
 3 & s+x_2+x_{11}=0,\quad x_3=0
\end{array}
\]
They force $x_{11}=0$ and then $x_7=0$, so these three places suffice. Each of the six recorded blocks supplies at most two independent equations. No pair can supply five. Exhaustive comparison gives seven distinct triples that work, and dropping any one place from the full set leaves the same trivial group. This example explains why a local verification strategy based only on the effect of single omissions would discard necessary collective information.

\subsection{First obstruction and unique obstruction}

A final comparison reruns the RC4 quartic solver on the transformed coefficients from the new calculation. The comparison checks the digest of the original descent module before loading it, then compares each sorted list of signed representatives with the direct list from the intersection. All 288 lists agree exactly. The quartic search accepts $3\,667$ and rejects $3\,857$ of the $7\,524$ arrow--class pairs. This comparison reuses the RC4 local solver. It tests the link from the global search to the intersections, with a shared dependence on the quartic model and local arithmetic.

The original search stops at the first obstruction. In its order of tests, $1\,175$ candidates fail first at infinity, $1\,488$ at two and $1\,194$ at odd primes. These counts differ from the number of candidates failing at only one place. To obtain the latter quantity, fix an arrow with Selmer dimension $d$ and a place $v$. The candidates failing only at $v$ are precisely the vectors in $\ker K_{-v}$ outside $\ker K$. Their count is
\[
 2^{d+\delta_v}-2^d=2^d(2^{\delta_v}-1).
\]
Summing over the arrows and the places gives the comparison below.
\[
\begin{array}{l|rrr|r}
 &\text{Real}&\text{Two}&\text{Odd}&\text{Total}\\ \hline
 \text{First obstruction in RC4 order}&1\,175&1\,488&1\,194&3\,857\\
 \text{Unique obstruction}&192&468&480&1\,140
\end{array}
\]
Consequently $2\,717$ of the rejected arrow--class pairs encounter at least two obstructions. Changing the order of the tests can change the first row. The second row and the number with multiple obstructions depend only on the specified local images and candidate spaces. This distinction is useful in deciding what a log of early exits actually proves.

\section{How the choice of comparison changes the evidence}\label{iii:literature}

\subsection{An exact sensitivity calculation for the 42 classes}

The two numbers 29 and 144 answer a question about the choice of an endpoint. Suppose instead that a reader first chooses a class uniformly from the 42 classes, then chooses a peer uniformly within that class. Does this give the same chance that the uncorrected quotient happens to give the right answer? This change of experiment requires no extra hypothesis about the distribution of elliptic curves.

Let $m_i$ be the number of peers in class $i$ and let $h_i$ count the peers for which $P_\gamma=4$ on the path from the root. Grouping the paths by their first label gives the following small table. A column headed by $h$ counts classes with exactly $h$ agreements.
\begin{center}
\begin{tabular}{rrrrrr}
\toprule
Peers $m$ & $h=0$ & $h=1$ & $h=2$ & Classes & Paths\\
\midrule
1 & 3 & 0 & 0 & 3 & 3\\
3 & 12 & 17 & 1 & 30 & 90\\
5 & 2 & 2 & 2 & 6 & 30\\
7 & 0 & 2 & 1 & 3 & 21\\
\bottomrule
\end{tabular}
\end{center}
For instance, the three paths from \texttt{485826t4} contribute two agreements. The five paths from \texttt{341202w5} contribute none. Under uniform sampling of paths, the second root receives five thirds the weight of the first. With equal weights on classes the two roots have the same weight. The two answers are
\[
 \frac{\sum_i h_i}{\sum_i m_i}=\frac{29}{144},
 \qquad
 \frac{1}{42}\sum_i\frac{h_i}{m_i}
 =\frac{1}{42}\left(\frac{19}{3}+\frac{6}{5}+\frac{4}{7}\right)
 =\frac{851}{4410}.
\]
Their difference is $33/3920$. A third statistic, the fraction of classes admitting \emph{some} peer with agreement, is $25/42$. It describes what one could achieve by searching the peers after inspecting the answer. It would be inappropriate to use that fraction as the probability of success on a previously chosen path.

The same table permits a diagnostic for concentration. Delete one entire class and recompute the pooled fraction. The smallest possible result is $(29-2)/(144-3)=9/47$, attained upon deleting the class of \texttt{485826t4}. The largest is $29/(144-5)=29/139$, attained for example upon deleting the class of \texttt{341202w5}. This is a deterministic range under 42 specified deletions. No sampling model or confidence level enters its construction. It shows that no single class accounts for the low frequency of direct agreement.

The distinction between choosing a model and choosing a class is already present in the conductor tables of Brumer--McGuinness and Stein--Watkins \cite{seBM,seSW}. The data and algorithmic conventions in \cite{seCrem,seEc} make the distinction operational. One can group the labels first, or retain a row for each equation. In a database assembled from several sources, a valid grouping also requires a consistent identification of the curves and a record of which rank assertions are certified \cite{seProj,seReli}. Here the common initial label of each ordered path supplies the grouping key. Replacing that key by the integer conductor would merge distinct classes, including the two classes of conductor $392190$.

\subsection{Which population could supply a benchmark?}

A benchmark for the observed ratio would have to specify the available arrows, the choice of a root and the distribution of rational images. The classification of isogeny--torsion graphs \cite{seChi} provides a natural first stratification. It retains information lost when one records only the prime degrees permitted by rational isogeny theory \cite{mazur,seMaz} or the bound on the number of curves per class \cite{seKen}. Even a full graph with torsion labels leaves the relative positions of the free images to be determined. In the class \texttt{485826t}, two distinct maps into the centre can have the same image on the free lattice. An adjacency matrix with vertex orders alone does not record this coincidence.

Height-ordered data \cite{seBal} allow several torsion types to coexist at a given height cutoff. The binary quartic and ternary cubic counts of Bhargava and Shankar \cite{seBS2,seBS3} use parametrizations suited to the corresponding full Selmer groups. Our binary quartic tests have a more restricted input. An arrow is already specified, and its rational kernel determines which covering classes enter. Thus even an accurate average for the order of the full $2$-Selmer group would leave undetermined the quotient of two isogeny Selmer orders on a specified arrow. Xiao's conductor-ordered work \cite{seXiao} is closer to the choice of rational torsion here, although its counting hypotheses and the further selection on rank and quotient are separate issues.

One can see the missing information directly from the distribution literature. Klagsbrun and Lemke Oliver study the Tamagawa ratio across curves with two-torsion \cite{xTamagawa}. Their twist calculation \cite{xKLO} fixes an initial curve and varies a squareclass. Klagsbrun \cite{xTwists} shows how the existence of a cyclic four-isogeny over the two-division field enters questions about attainable ranks. Chan and Verzobio \cite{xIsogeny} obtain distribution results for the ratio in specified isogeny families, while Melistas \cite{xSmall} considers restrictions on the component products themselves. In the present experiment the curves at the ends of a path have a common $L$-function. A change by a quadratic twist generally changes that function. To adapt a family calculation one would have to specify a path in each member of the family and transport the rational-point correction together with the local quotient.

Local parity formulas for twists \cite{xParity} also illustrate how much information is discarded by retaining a parity alone. In the main isometric example a jump of two is invisible to any such diagnostic. The Markov model of \cite{xMarkov} assumes an $S_3$ action on the nonzero two-torsion points. A rational point of order two rules this out. The models of isotropic intersections and random exact sequences \cite{sePR,xBKLPR} address joint algebraic structure, and the study of higher Selmer groups in twist families \cite{xSelmer} brings further arithmetic hypotheses. None prescribes the empirical weights of the four rows in the table above. Likewise, comparisons of rank data with heuristics \cite{seBek,seWat,sePPVW} and the height-ordered rank result of \cite{xMajority} need variation in rank. Our sample has already fixed it.

\subsection{Comparing the inputs of two descent procedures}

For a given class, a useful independent calculation would start from the Weierstrass equation and withhold the list of Selmer representatives. One can compute the local component orders from reduction and the minimal discriminant using the theory of Ogg and Tate \cite{ogg,tate}. Isogeny formulas \cite{dd,xBKLOS} then predict the local quotient, including the Jacobian of the map at a finite prime. At infinity the odd-degree clause of \cite[Proposition~2.4]{xBKLOS} is inapplicable here. The integral over the image of the real curve supplies the required degree-two calculation. This is why the place labels and the two real components matter even when only a single final product is wanted.

An alternative starting point is the description of descent by cocycles and covering curves \cite{silverman,schaefer,xExplicit}. Minimising a covering model \cite{xMin} may change its appearance substantially. Its local solubility must survive that change, giving a test with different coefficients for the procedures of \cite{xSills}. A rational point on the covering does more than furnish a local witness. It represents the global squareclass by a point on the target. Criteria for division by two \cite{descent} and local-to-global results on division of a \emph{given} rational point \cite{dz} address a different input from the existence of such a point on a locally soluble covering.

This distinction affects how one would audit a missing generator. Descent bounds for rank \cite{simon}, index reduction by infinite descent \cite{siksek} and saturation at a specified prime \cite{saturation} attack successive uncertainties about the subgroup generated by a list of points. The Mordell--Weil sieve \cite{sieve} tests compatibility of rational images with reduction constraints. In our calculation the opposite arrows give two lower bounds on finite quotient orders. The product identity forces equality when both lower bounds already multiply to sixteen. A complete basis would answer further questions, including absolute regulator questions, that this argument leaves open.

The next question is whether a locally soluble class lifts through another isogeny. Fisher's pairing formula for binary quartics \cite{xQuartic} and the identification of pairings in \cite{xYoga} suggest testing individual classes against a second generating system. The adjointness and image criterion of \cite[Theorem~3.1]{xFisher} explain what a nonzero value would exclude. Morgan and Smith \cite{xFinite} make the dependence on the chosen local conditions explicit. The distinction between alternating and merely antisymmetric pairings matters especially here. In a group killed by two the identity $\langle x,x\rangle=-\langle x,x\rangle$ places no restriction on an element of $\tfrac12\mathbb Z/\mathbb Z$. Alternation forces that value to vanish. The theory of polarizations in \cite{poonen} explains why one must justify this extra condition. An elliptic curve has the rational divisor of the origin inducing its standard principal polarization. Once the relevant pairing is alternating and nondegenerate on a finite quotient, the quotient has square order. Its order alone still says little about which classes pair nontrivially.

Even the splitting of the multiplication-by-$n$ Selmer sequence \cite[Remark~1.3(4)]{xGG} gives an abstract complement without specifying these evaluations. In particular, a list of abstract groups cannot reconstruct the two coincident free images at the centre of \texttt{485826t}.

\subsection{Extending the comparison beyond a common factor}

Shiga's construction of pairs with matching BSD invariants \cite{xSame} poses a useful question about the strength of an equivalence test. A common Gram determinant, a common Tamagawa product and matching torsion orders leave the real period untested. Adding that period still leaves the torsion structure and the maps between lattices to be compared. The isogeny calculations of Cassels \cite{cassels} explain why a relative identity can survive these losses. The absolute leading-term question of \cite{bsd} requires the scale that cancels in a ratio.

One way to seek the scale at three would be an independent pairing calculation on a $3$-Selmer group \cite{xNewton}. At larger primes the isogeny descent of Miller and Stoll \cite{xIsoDesc} requires an appropriate rational isogeny of its own. The two-isogeny graph alone grants no such input. The rank-zero and rank-one verifications in \cite{xMiller} and the analytic-rank-one formula of \cite{xJSW} show the arithmetic value of separate rank information. In particular, applying a derivative formula for Heegner points \cite{grosszagier} requires attention to which derivative and which auxiliary field enter the formula. The paired models here share the same analytic uncertainty.

A different experiment would replace the comparison of periods by a normalized modular-symbol calculation. Numerical recovery of symbols \cite{xWuthrich} requires control of their denominators. Results on the Manin constant for semistable optimal quotients \cite{xSemistable} and its relation to modular degree \cite{xManin} identify the model dependence of the differential. The fourfold period ratio in \texttt{485826t} gives a direct test of normalization. If one divides the same nonzero integral by the two full real periods, the resulting values must be in the inverse ratio. At an odd prime this power of two is a unit, so a test confined to valuations could overlook the error entirely.

For good ordinary primes the overconvergent-symbol method \cite{xPS} offers a second route to the analytic series used in \cite{iwasawa}. Comparing that series with an algebraic one requires explicit hypotheses such as those studied in \cite{xBCS}. A cyclotomic regulator calculation would involve the height algorithms of \cite{xMST,xHarvey} and a choice of logarithmic normalization. At non-ordinary or additive primes the behavior of finite-level elements has separate treatments \cite{xPW,xMazurTate}. These alternatives identify which new data could distinguish an unknown odd factor. Repeating the degree-two comparison on additional paths in the same component would still cancel it.

\section{Measuring the real factor by two formulas}\label{iii:measure}
For each of the 186 integral equations we computed the total real period in two ways. The question for a given edge is whether the component count and the direction of the differential have been handled correctly. The numerical calculation is particularly useful here because using an inverse ratio may preserve the global count of successes after a simultaneous reversal of the arrows.

\subsection{A direct integral over a bounded interval}
Complete the square, writing $Y=2y+a_1x+a_3$, so
\[
 Y^2=4x^3+bx^2+cx+d,\quad b=a_1^2+4a_2,\quad
 c=2(a_1a_3+2a_4),\quad d=a_3^2+4a_6.
\]
The differential is $dx/Y$. Write $r$ for the largest real root and let $k$ be the number of real components. Translation by a real point identifies the two components when both are present. The identity component runs over both sheets above $[r,\infty)$, up to the branch point and the point at infinity. Put
\[
 D=3r+b/4,\qquad H=3r^2+br/2+c/4,\qquad L=\sqrt H .
\]
The leading factor four in the cubic cancels the doubling from the sheets. Substitution of $x=r+v$ gives
\[
 \Omega=k\int_0^\infty\frac{dv}{\sqrt{v(v^2+Dv+H)}}.
\]
Since $r$ is the largest simple real root, the derivative there is positive, so $H>0$. Set $v=L(t/(1-t))^2$. We obtain the finite integral
\begin{equation}\label{iii:integral}
 \Omega=\frac{2k}{\sqrt L}\int_0^1
 \frac{dt}{\sqrt{t^4+(D/L)t^2(1-t)^2+(1-t)^4}} .
\end{equation}
The expression inside the square root takes value one at both endpoints. Positivity in the open interval follows from the translated cubic. It also follows by writing the polynomial as $(t^2-(1-t)^2)^2+(2+D/L)t^2(1-t)^2$ and observing that the quadratic in $v$ cannot vanish at $v=L$.

The substitution balances the constant and highest powers before integration. A change of scale $x=u^2 x'+x_0$ multiplies $D$ by $u^2$ and $H$ by $u^4$ when going from primed to unprimed variables. Consequently $D/L$ is unchanged and $1/\sqrt L$ contributes $1/|u|$. This gives a direct normalization check with no reference to the table of isogenies.

\subsection{A second expression using the arithmetic--geometric mean}
If $r>s>t$ are real roots, the classical complete integral gives
\[
 \Omega=\frac{2\pi}{\operatorname{AGM}(\sqrt{r-s},\sqrt{r-t})}.
\]
Here $k=2$. If $z,\bar z$ are nonreal, put $A=|r-z|$, $B=r-\Re z$. In this case $H=A^2$, $D=2B$ and $k=1$. Substituting $v=A\tan^2\theta$ produces
\[
 \frac{2}{\sqrt A}\int_0^{\pi/2}
 \left(1-\frac{A-B}{2A}\sin^2(2\theta)\right)^{-1/2}d\theta.
\]
Reflection about $\pi/2$ after doubling the angle reduces this to the complete integral with parameter $(A-B)/(2A)$. Hence $\Omega=\pi/\operatorname{AGM}(\sqrt A,\sqrt{(A+B)/2})$. The distinction between a parameter and its square root matters when using a library of elliptic integrals \cite{agm,carlson}. This evaluation is also the basis of the period check in the original companion study \cite{origIV}.

For both methods we isolate the roots of the integral cubic. The AGM implementation checks the exact discriminant sign and the number of isolated real roots. Direct integration uses fresh root enclosures at a different precision. Its complex square root is evaluated with the analyticity flag passed by the integrator. A quadrature rule that extrapolates through a complex ball meeting a branch cut cannot justify a bound merely from positivity on the real line. The algorithm may subdivide intervals for which such a test is inconclusive \cite{mePetras,meQuad,acbManual}. The design differs from truncating a double-exponential sum or a trapezoidal expansion \cite{meDouble,meTrap}. Those schemes require explicit tail and discretization bounds to give the same kind of certificate.

\begin{figure}[htbp]\centering
\includegraphics[width=.99\linewidth]{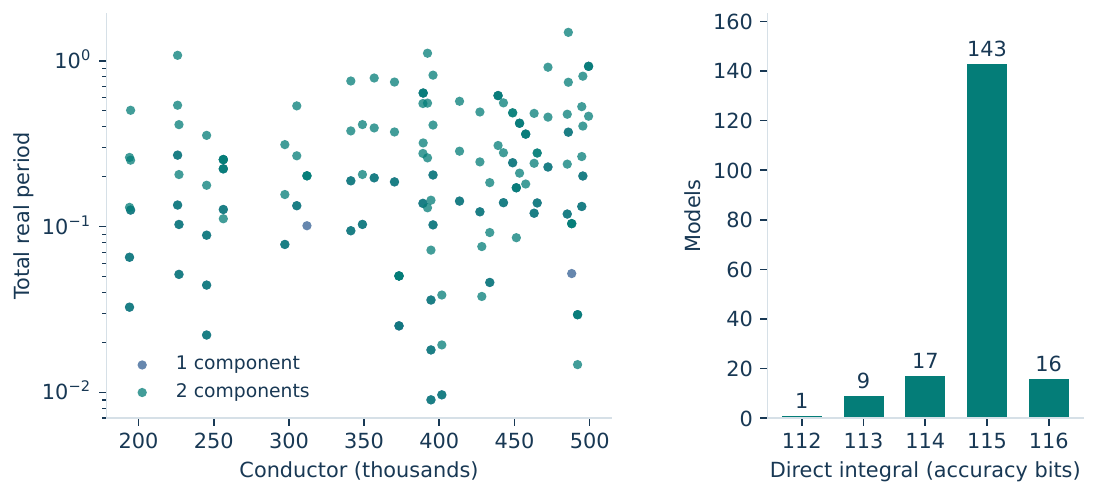}
\caption{The 186 equations evaluated in both period calculations. The ordinate in the left panel uses a logarithmic scale. Coincident periods at the same conductor can hide points. The right panel counts each model separately.}\label{fig:iii-periods}
\end{figure}

\subsection{An interval decision for each quotient}
We used 384 working bits for the AGM and 224 for integration, with a requested integration tolerance of $2^{-112}$ in relative and absolute terms. All 186 pairs of enclosures overlap. In the reconstruction the reported relative accuracies of the direct calculation range from 112 to 116 bits. There are 51 models with connected real locus and 135 with two components. The exact signs of the cubic discriminants fix those counts. We checked that the imaginary part of the complex integral contains zero and its real part is bounded away from zero.

The two arithmetic expressions share the equation, the interpretation of $\Omega$ and the ball library \cite{meArb}. Their overlap is a compatibility result. For a stricter comparison take the predicted rational number $a/b$ with $a,b>0$ and test $0\in bI_F-aI_E$ on period intervals. Equivalently, test that $a/b$ belongs to $I_F/I_E$ when $I_E$ is positive. Ratios here are dyadic and so can be passed exactly at the working precision. Every one of the 288 directed and 144 end-to-end tests passed. A statement of exact equality still needs the differential and component calculation.

For an explicit check the first root has $\Omega_E\simeq0.03266385010$ and its first tabulated peer has $\Omega_F\simeq0.2613108008$. Their ratio in the direction $F/E$ is consistent with eight. The reciprocal is incompatible even at the precision printed in this paragraph. In the directed edge table, by contrast, the field named \texttt{period} uses $E/F$. This is why the comparison should specify its input file and orientation alongside the value.

\section{Sensitivity to incorrect factors}\label{iii:mutation}
\subsection{Which errors are detectable?}
Write $c=C_F/C_E$, $o=\Omega_F/\Omega_E$, $t=T_E/T_F$ and $\rho=R_F/R_E$. The test starts with $co\,t^2\rho=4$. Replacing one factor by one gives a wrong result precisely when the original factor differed from one. Reversing a positive factor instead gives a multiplier equal to its inverse square, which has the same detection set. Consequently the number of failures alone cannot identify which of these two programming errors occurred. The per-path values distinguish them unless the factor equals one. Mutation testing benefits here from recording the wrong output along with the verdict \cite{demillo,jia}.

\begin{figure}[htbp]\centering
\includegraphics[width=\linewidth]{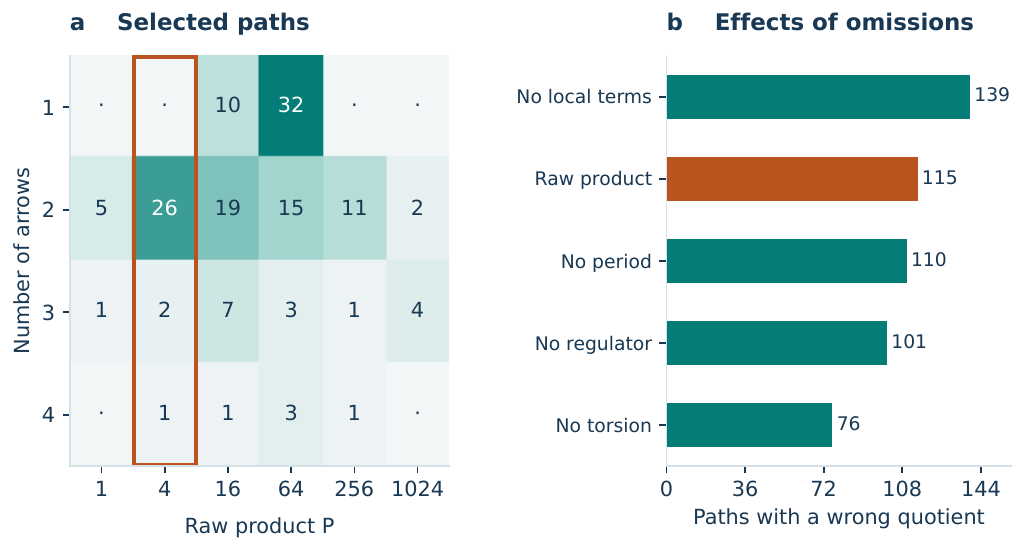}
\caption{Raw products by path length and the number of incorrect results after removing individual factors. The outlined column marks the value four. The raw product omits both the regulator and the torsion correction.}\label{fig:iii-paths}
\end{figure}
\begin{figure}[htbp]\centering
\includegraphics[width=\linewidth]{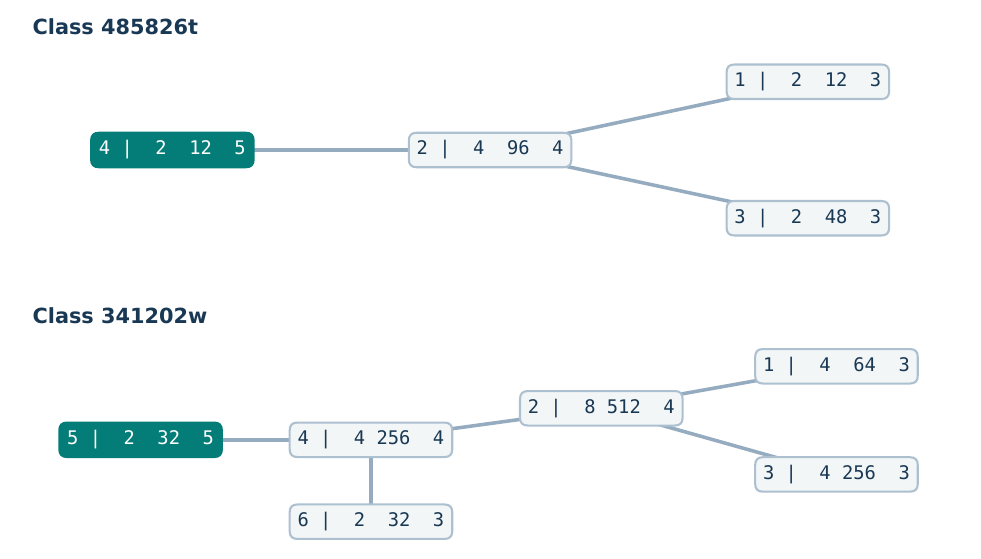}
\caption{Two of the 42 trees. Each box gives the model number, followed by torsion order, Tamagawa product and full 2-Selmer dimension. The filled box marks the selected model. A line represents both directions of the degree-two comparison.}\label{fig:iii-graphs}
\end{figure}

Omitting $c$ changed 139 paths, omitting $o$ changed 110, omitting $\rho$ changed 101 and omitting $t^2$ changed 76. These sets overlap. One can recover another check on their intersections from the relation $P=4$. In this sample the only observed combination with $t^2\rho=1$ was $(t,\rho)=(1,1)$, with 29 rows. There are 68 rows with $t=1$ and 43 with $\rho=1$. It follows that 39 have only the regulator correction active, 14 have only the torsion correction active and 62 have both active. Their sum is 115. In another sample, $t=2,\rho=1/4$ would create a cancellation and invalidate this partition of the 115 failures.

A separate test for using a linear torsion term gives the same 76 detections. To distinguish all three mistakes on one row take $t=1/2$ and keep the other terms fixed. The omission gives 16, the reversed square gives 64 and the linear term gives 8. This supplies a short regression test for a proposed implementation, without using an approximate real period. Inverting a whole path also supplies a metamorphic check \cite{metamorphic}. Interchanging endpoints must give the reciprocal of each individual ratio, as well as the reciprocal of the final quotient.

\subsection{What is implied by a printed number?}
Each stored decimal $x$ defines a rational number exactly. If its last digit has place $10^e$, a hypothetical round-to-nearest model replaces it by $I(x)=[x-10^e/2,x+10^e/2]$. This is a diagnostic assumption about serialization. It confers no certified accuracy on the original calculation. In particular, a computed approximation can have systematic error before a correctly rounded conversion to decimal. The distinctions among directed rounding, a correctly rounded elementary function and a complete interval enclosure are material here \cite{moore,anMPFR,anMPFI}.

For positive intervals, the endpoints of the quotient can be obtained by taking numerator lower bounds and denominator upper bounds for the lower endpoint and conversely for the upper endpoint. On 43 stored leading-term examples, including the extra control, we compared the ratio formed from the printed lead, period, regulator, Tamagawa product and torsion order with its integer target. We also compared 144 printed determinant ratios with the regulator ratios predicted by the free indices. The latter comparison uses the source regulator and the peer determinant in different tables. The comparisons are sensitive to rounding even when the order of magnitude of this difference is negligible for exploratory purposes.
\begin{center}
\begin{tabular}{lrrr}
\toprule
Printed inputs & Exact matches & Compatible & Max.\ relative difference\\
\midrule
Leading quotient & 0/43 & 43/43 & $6.20\times10^{-70}$\\
Regulator ratio & 0/144 & 144/144 & $4.44\times10^{-55}$\\
\bottomrule
\end{tabular}
\end{center}
The final column rounds the measured maxima to three significant digits. None of the decimal equalities is exact as a rational equality. Every target lies in the interval produced by the rounding model. The real period can be tested directly as above. A rigorous determinant enclosure would require bounds on the height entries, a verified independent set and control of its index. Height algorithms \cite{comp,silverman90}, verification of positive definiteness \cite{rump} and the saturation problem \cite{siksek,saturation} address different steps of that calculation.

\subsection{The exact arithmetic in the decision procedure}
The original Lean source generates literals for the supplied place, arrow and path data. In the additional module \texttt{Combined.lean} the endpoint comparison represents each rational by a pair of natural numbers. For $P=p_n/p_d$ and analogous pairs for $c,o,t,\rho$, the decision checks positive denominators and the identities
\[
 p_n c_d o_d=p_d c_n o_n,\qquad
 p_n t_n^2\rho_n=4 p_d t_d^2\rho_d.
\]
The second equality uses the target four on the selected paths. In particular, a successful decision cannot show that the same target holds on every ordered path. A zero denominator and a changed numerator exercise different branches of the check.

The module \texttt{Implications.lean} uses signed exponents. Given $s=c'+o'$ and $c'+o'+2t'+r'=2$, it proves $s+2t'+r'=2$ and the equivalence between $s=2$ and $2t'+r'=0$. Here the primes on symbols denote base-two exponents. Negative exponents occur even on the first class, so natural-number subtraction would produce an incorrect statement. The finite arithmetic uses Lean's core definitions \cite{krLean4,krValidate}. It does not require the mathematical library \cite{krMathlib} for heights, duality or local integrals. Rechecking exported proof terms with another checker \cite{krReplay,krL4L} would address a different issue from correspondence between the mathematical statement and the data.

\section{Can the comparisons determine all four exponents?}\label{iii:design}

An error in one factor can be easy to detect while two simultaneous errors cancel. To test whether such a cancellation could persist on the entire sample, consider a family of monomials in the four positive ratios. Put $c=C_F/C_E$, $o=\Omega_F/\Omega_E$, $t=T_E/T_F$, $\rho=R_F/R_E$ and
\[
 x(E,F)=(\log_2 c,\log_2 o,\log_2 t,\log_2\rho),\qquad
 B_w(E,F)=c^{w_1}o^{w_2}t^{w_3}\rho^{w_4}.
\]
In particular the third coordinate uses the torsion order at the source over that at the target. The fourth uses the regulator in the opposite direction. We allow any real vector $w$. The displayed logarithms of the inputs are computed exactly by extracting exponents from rational powers of two. There is no numerical logarithm in the rank calculation.

First fix the multiplicative constant at one and require a value of four on every marked path. If $X$ is the matrix of the 144 row vectors $x(E,F)$ and $\mathbf 1$ denotes a column of ones of the appropriate length, the problem is
\begin{equation}\label{iii:fit}
 Xw=2\mathbf 1.
\end{equation}
The arithmetic argument of Theorem~\ref{iii:main} gives a solution $w_*=(1,1,2,1)^{\mathsf T}$. The question here is whether some other choice would be indistinguishable on these comparisons. In particular, agreement after two factors are changed together on a few rows would be weak evidence for such an alternative.

\subsection{A certificate with four paths}

\begin{proposition}\label{iii:unique}
The fixed-scale equation \eqref{iii:fit} has the unique real solution $w_*$. The integer span of the observed rows is exactly
\[
 \mathcal L=\{(a,b,d,e)\in\Z^4:a+b\equiv0\pmod2,\quad e\equiv0\pmod2\}.
\]
Both statements remain valid on removal of any one of the 42 whole classes.
\end{proposition}
\begin{proof}
Table~\ref{iii:bases} exhibits two selections of four paths. The first four rows form a lower triangular matrix of determinant $4$. The first equation gives $2w_1=2$, the second gives $w_1+w_2=2$, the third gives $w_1-w_2+w_3=2$ and the last gives $2w_4=2$. Solving in this order yields the claimed vector. The second matrix has determinant $-4$. Since the two selections use disjoint sets of classes, deleting one class always leaves one selection intact.

For every observed row the last coordinate is even by $R_F/R_E=4^\ell/I^2$ on a path of length $\ell$ with composite free index $I$. The equation $a+b+2d+e=2$ now implies that $a+b$ is even. Thus the integral span lies in $\mathcal L$. The two parity conditions are independent, giving $[\Z^4:\mathcal L]=4$. Either displayed matrix generates a sublattice of index four in $\Z^4$, so its row span over $\Z$ already equals $\mathcal L$.
\end{proof}

\begin{table}[htbp]
\centering
\caption{Two disjoint sets of classes determining the four exponents. Each line refers to the unique path from the first label to the second, which can contain intermediate vertices.}
\label{iii:bases}
\begin{tabular}{cllrrrr}
\toprule
Set&Root&Peer&$\log_2 c$&$\log_2 o$&$\log_2 t$&$\log_2 \rho$\\
\midrule
A&\texttt{194040co6}&\texttt{194040co5}&2&0&0&0\\
A&\texttt{312018bm4}&\texttt{312018bm3}&1&1&0&0\\
A&\texttt{226005g3}&\texttt{226005g6}&1&$-1$&1&0\\
A&\texttt{341202w5}&\texttt{341202w6}&0&0&0&2\\
\midrule
B&\texttt{194766c4}&\texttt{194766c3}&2&0&0&0\\
B&\texttt{373230s4}&\texttt{373230s1}&1&1&0&0\\
B&\texttt{495482q4}&\texttt{495482q1}&2&2&$-1$&0\\
B&\texttt{499290e4}&\texttt{499290e1}&$-1$&1&0&2\\
\bottomrule
\end{tabular}
\end{table}

The lattice calculation gives a restriction on tests using modular arithmetic. Every nonsingular matrix formed by four observed rows has determinant divisible by four. A search for a determinant of absolute value one could never succeed. Over a field of odd characteristic the displayed determinants are units. Modulo two the two parity conditions restrict the row space to dimension at most two, and the first matrix attains that bound. A calculation using only parities would lose two independent directions even though the original exponent problem has full rank over $\Q$.

\subsection{What changes when an overall multiplier is free?}

Suppose the rule is allowed an unknown constant $2^\beta$, so its value on a path is $2^\beta B_w(E,F)$. The marked comparisons give the augmented matrix $[X\ \mathbf 1]$. Its rank is four because $Xw_*=2\mathbf 1$. In fact the entire solution family is
\begin{equation}\label{iii:affine}
 w=\lambda w_*,\qquad \beta=2(1-\lambda),\qquad \lambda\in\R .
\end{equation}
Indeed $Xw=(2-\beta)\mathbf 1$ and the injectivity of $X$ fixes $w$ for each value of $\beta$. The constant rule returning four on every input occurs at $\lambda=0$. Even perfect agreement on all 144 marked paths permits this uninformative rule if the scale is unconstrained.

There are two ways to fix the scale within the original setting. Section~\ref{iii:window} supplies a third using a disjoint family. One is structural. A positive multiplicative comparison with value one on the empty path must have $2^\beta=1$, since each of the four ratios on the empty path is one. The other uses the peer controls. For two peers $A,B$ with root $E$, the vector for $A\to B$ is $x(E,B)-x(E,A)$. Write $Y$ for the matrix of these differences with one orientation per unordered pair. All 213 rows annihilate $w_*$. Three of them are
\[
\begin{array}{ll|rrrr}
 A&B&\log_2 c&\log_2 o&\log_2 t&\log_2\rho\\ \hline
 \texttt{245310bs2}&\texttt{245310bs4}&1&-1&0&0\\
 \texttt{194040co3}&\texttt{194040co4}&2&0&-1&0\\
 \texttt{256410m1}&\texttt{256410m2}&0&0&-1&2
\end{array}
\]
These rows are independent, so $\rkIII Y=3$. The pure monomials equal to one on all peer comparisons are precisely the powers $B_{w_*}^\lambda$. Nine rows of $Y$ are zero and impose no restriction on the pure exponents. They are especially simple checks of an added constant.

If the same scaled rule must return four on the marked paths and one on the peer comparisons, \eqref{iii:affine} implies $Yw=0$. The peer equations $Yw+\beta\mathbf 1=0$ then force $\beta=0$ and $\lambda=1$. Even one peer equation suffices once the marked equations have been imposed. The joint augmented matrix therefore has rank five. Its new information concerns the intercept. All peer vectors are already differences of marked rows, so they cannot provide independent evidence about the underlying curves.

\subsection{Removing whole classes}

Elimination over $\Q$ on the directed columns of \texttt{comparisons.csv} gives 32 distinct vectors among the 144 rows. Repetition adds no rank. A more informative check removes every row of one root and all peer pairs derived from that root. For all 42 deletions the ranks of $X$, $Y$, $[X\ \mathbf 1]$ and the joint augmented matrix remain $4,3,4,5$, respectively.

Restricting $X$ to each class separately gives ranks one, two, three and four on $3,5,28,6$ classes, respectively. The six classes with rank four have roots
\[
\begin{gathered}
 \texttt{226005g3},\quad\texttt{245310bs8},\quad\texttt{341202w5},\\
 \texttt{373230s4},\quad\texttt{394485g8},\quad\texttt{395850e6}.
\end{gathered}
\]
Within any one of these classes, fixing a row and taking its differences from the others leaves a space of dimension three. Indeed, adjoining the fixed row recovers a space of dimension four, and all differences are orthogonal to $w_*$. Thus deleting any five whole classes still leaves at least one class certifying all four rational ranks. This last deduction concerns ranks alone. The stronger integral span assertion above uses the two explicit determinant witnesses.

The uniqueness conclusion is conditional on the four specified inputs, a monomial dependence and a target value. It identifies the exponents distinguishable by this selected comparison design. It cannot derive the choice of inputs from arbitrary functions of the curves. In particular the archived regulator ratios already use height functoriality, the targets are selected, and the peer responses come from cancellation. Exact recovery of the exponents is an internal consistency test and gives no proof of an absolute leading-term formula.

\subsection{A formal test with an unknown multiplier}
The signs of the last two coordinates can be tested without taking any logarithms in Lean. Restrict first to rational exponents and a rational logarithm of the multiplier. Choose a common positive denominator $h$ and set
\[
 (a,b,t,r,k)=h(w_1,w_2,w_3,w_4,\beta).
\]
For the first four-row witness and the peer comparison with vector $(1,-1,0,0)$ the five equations are
\[
\begin{aligned}
 2a+k &=2h,& a+b+k &=2h,\\
 a-b+t+k &=2h,& 2r+k &=2h,\\
 a-b+k&=0.
\end{aligned}
\]
The last equation is homogeneous in the five unknowns. Subtracting the first two equations gives $a=b$ and the last then gives $k=0$. Thus $a=b=r=h$ and $t=2h$. For the second witness the third and fourth left sides become $2a+2b-t+k$ and $-a+b+2r+k$, respectively, and the same conclusions follow. The peer equation is used here to test the intercept. Its class need not be disjoint from the four witness classes.

The local Lean 4.20.0 module \texttt{Design.lean} proved these integer implications as \texttt{fixedA} and \texttt{fixedB}. Both use propositional extensionality, classical choice and quotient soundness. The integer equations actually imply the conclusion for every integer $h$, although interpretation as a common denominator requires $h>0$. The argument over $\R$ above uses the determinant directly. It does not follow from a claim that every real vector can be scaled to an integer vector.

As a negative control we changed the conclusion of the first implication to $t=h$. The proof failed. There is a concrete counterexample at $h=1$ with $(a,b,t,r,k)=(1,1,2,1,0)$. The original theorem checks the arithmetic of the displayed equations, and the separate rational calculation checks that the path labels supply those equations. Neither check in isolation rules out a coherent change in the underlying source convention.

\section{Reproducing the original comparisons}\label{iii:rep}
\subsection{What was repeated}
Starting from the private RC4 distribution we checked the 33 entries of its file manifest. The companion R01 distribution has 79 entries. Their respective 186 model records agree. They also share the same local-descent routine. We count the local tests once. The original public texts \cite{origIII,origIV} document the initial results. In the expanded study we follow the separation between a theorem statement and its implementation in Paper I \cite{seriesI,newI}, and the separation between point data, numerical evidence and index corrections in Paper II \cite{seriesII,newII}.

The first local run rebuilt the graph, the quartic images, the minimal example, the endpoint comparisons and the source literals. A second run in a private GitHub Codespace included PARI/GP 2.17.2 \cite{mePARI}. The native code tested all 186 conductors, torsion orders, dimensions of rational two-torsion, prime-labelled local factors, rank bounds and the pairing statistic. The replay accepted every row. Using the same input points in two environments checks reproducibility of the computation. It does not redevelop the rank algorithm or obtain new input points.

The local environment used Python 3.12.16 and the remote environment used Python 3.10.12, both with python-flint 0.9.0. The latter version differs from 0.8.0 recorded for the companion archive. We compared three output files byte for byte by SHA-256. The period table and the altered-path table are the two relevant here. The remaining table tests changes of coordinates in the companion calculation. Matching a digest of a numerical file establishes equality of its representation across runs. It does not adjudicate the input theorem.

For the R05 reconstruction the two original research archives were verified again. Their SHA-256 digests, with the first line for RC4 and the second for R01, are
\begin{center}\footnotesize\ttfamily
6527585e5e8b83f833697f19b87fca37d0a4b8bff5b29fd201f2e1d14abde97f\\
49e5f356e95261c28db5116de6527be09448e25bec4da741e2bc79ec0388772b
\end{center}
We reran the portable path and place checks, both real-period formulas, the printed-decimal tests and the construction of the appendix. For R07 we separately reran the original RC4 suite with PARI/GP 2.19.1 and Lean 4.20.0. The 186 models, 1,902 local records and fifteen original formal checks passed. The separate endpoint and design modules below are reported from the earlier review.

\subsection{The negative controls}
Lean 4.20.0 rebuilt the original module and reported no axiom dependencies for its fifteen designated declarations. The programmed change $c_2(\texttt{485826t4})=3\mapsto4$ failed the original checker. In the new endpoint module a change from $1{,}024$ to $1{,}023$ in the first path product failed, as did setting the product denominator to zero. Substituting $2048/2$ for $1024/1$ succeeded. This last result tests insensitivity to the choice of representation. The two new list theorems report no axiom dependencies. The separate signed-exponent implication reports standard Lean dependencies on propositional extensionality, classical choice and quotient soundness. Those statements concern different declarations and should be reported separately.

A mutation of a label in a comment was accepted. This is an informative control on the scope of the proof. When the input contains a list of natural numbers, the type checker sees the structure of the list but has no access to a label written outside the structure. The corresponding comparison must be performed before the literals are generated. This distinction between a formal statement and its intended meaning is fundamental to proof-carrying calculations \cite{krPCC,krLean15,krCC}. It also explains why a second program built from the same parser can miss the same error \cite{knight,barr}.

A simple test design separates four questions. First, are all pairs of labels drawn from the same set of model records? Second, do the arrows of the path join those endpoints in the specified order? Third, does every local term refer to the correct oriented arrow? Fourth, is the resulting rational identity valid? One can permute all arrows of a product without changing the last answer. The second question then fails, even if a list of products is checked exactly. This is a useful case for generated property tests \cite{quick} because reversal, concatenation and insertion of a dual edge produce known transformations of a path without a new height calculation.

\subsection{Reproduction with a different arithmetic system}
For a sharper independence test a reviewer could start from the two integral models of an edge and supply the map without consulting the arrow table. In a system such as SageMath or Magma \cite{sage,magma} the first useful output would be the rational kernel and differential multiplier with a choice of minimal equation. A different model can have different coordinates even though it determines the same isogeny. The minimal-model comparison should therefore precede the comparison of covering equations. Only after those maps agree would one compare the local representatives, the subgroup generated by rational points and the global Selmer image. This would be an additional experiment.

The benefit of a second arithmetic system would depend on the diversity of the underlying algorithms. Two interfaces can call the same rank routine. Conversely, two checks in one environment can test different facts, such as evaluating a real integral and enumerating a real cokernel. The relevant distinction is which mathematical inputs are shared. On a disagreement the smallest useful record is the oriented edge, the place, the squareclass representative and the two local verdicts. A final quotient rarely identifies the place responsible for a discrepancy.

\section{Rank-two pairs of conductor at most 250 billion}\label{iii:window}
\subsection{A comparison outside the original selection}
The marked paths in the first sample were chosen after a numerical screen for a quotient near four. Suppose that we start instead with two rational points, impose congruences that make a descent conclusive and only then compute the quotient. This procedure gives a different answer. It also gives a family in which a reader can check each rank using just the prime factors, two points and a square modulo one prime.

We use the ceiling $X=250\,000\,000\,000$ from Paper II \cite{newII}. There it filters a list of 23,705 models with ordered tuples of three to six independent points. The largest recorded conductor in that list is $33\,265\,115\,083$. None of those tuples can certify a model of rank exactly two. The present extension uses new equations. We distinguish the following selections.
\begin{center}
\begin{tabular}{@{}lrrr@{}}
\toprule
Selection & Classes & Models & Largest $N$\\\midrule
RC4, marked roots and peers & 42 & 186 & $499\,290$\\
First semistable family & 426 & 852 & $249\,518\,588\,077$\\
Complementary family & 787 & 1,574 & $249\,982\,522\,571$\\
\midrule
Combined & 1,255 & 2,612 & $249\,982\,522\,571$\\
\bottomrule
\end{tabular}
\end{center}
The 42 historical classes have 40 distinct conductors. Each semistable family has distinct conductors within the search. The first uses four prime factors and the second three, with all conductors above the historical cutoff. There are therefore 1,253 distinct conductors. Each constructed pair marks one edge of a class. We do not claim that its two models exhaust the class or that the selections estimate frequencies.

\subsection{A finite construction with two marked points}
Choose distinct odd primes $u,v,w$ with $u<v$. Choose positive integers $j<k$ and require
\begin{equation}\label{iii:seed250}
 w=1+\frac{(k-j)(k+j+1)}{v-u},\qquad b=uvw,\qquad
 A=(2k+1)^2-4(u+vw).
\end{equation}
Then $A=(2j+1)^2-4(v+uw)$ and $A\equiv1\pmod4$. Put $a=(A-1)/4$ and $\delta=A^2-64b$. Impose three more conditions.
\begin{enumerate}
\item $A<0$.
\item $\delta$ is a positive prime and $\gcd(b,\delta)=1$.
\item Some $q\mid b$ is prime with $q\equiv3\pmod4$ and $A$ is a nonzero square modulo $q$.
\end{enumerate}
For the finite search we use $u<v<100$, $1\le j<k<300$ and $500\,000\le b\delta\le250\,000\,000\,000$. We require integrality before testing $w$ for primality. If several primes qualify as $q$ we retain the smallest. In the files, the field \texttt{D} denotes $\delta$, distinct from the arithmetic invariant $D(E)$ of \eqref{iii:relative}.

\begin{theorem}[A semistable comparison]\label{iii:windowthm}
Under the conditions above, even without the search limits on $u,v,j,k$ and $b\delta$, let
\begin{align}
 E &: y^2+xy=x^3+a x^2+b x, \nonumber\\
 F &: y^2+xy=x^3+a x^2-4b x-Ab. \label{iii:ef250}
\end{align}
The curves have conductor $b\delta$, rational torsion of order two and Mordell--Weil rank exactly two over $\Q$. For the quotient $\phi:E\to F$ by $(0,0)$ and its dual $\psi$,
\[
 \#\selIII^\phi(E)=V_\phi=2,\qquad
 \#\selIII^\psi(F)=V_\psi=8.
\]
The induced map on free groups is an isomorphism multiplying the height pairing by two. In particular,
\[
 P_\phi=\tfrac14,\qquad \Omega_F/\Omega_E=1,\qquad
 R_F/R_E=4,\qquad \mathcal B(E,F)=1 .
\]
\end{theorem}

\begin{proof}
\textit{Models and reduction.}
Set $X=4x$ on $E$ and $Z=4x+A$ on $F$. With the respective ordinates $Y=8y+4x$ and $W=8y+4x$ the equations become
\[
 Y^2=X(X^2+AX+16b),\qquad
 W^2=Z\big((Z-A)^2-64b\big).
\]
The standard degree-two map is $Z=X+A+16b/X$, $W=Y(1-16b/X^2)$. Substitution and extension over the origin and infinity give the claimed quotient. Its pullback carries $dZ/W$ to $dX/Y$, the differentials $dx/(2y+x)$ in the original integral coordinates. In those coordinates the isogeny sends a point off its kernel to
\begin{equation}\label{iii:phi250}
 (x,y)\longmapsto (x+b/x,\ y-b(y+x)/x^2).
\end{equation}

The integral models have invariants
\[
 \begin{array}{c|cc}
 &\Delta&c_4\\ \hline
 E& b^2\delta&A^2-48b\\
 F& b\delta^2&A^2+192b.
 \end{array}
\]
The discriminants are odd. At any prime dividing $b$, both $c_4$ values reduce to $A^2\ne0$. At $\delta$ they reduce to $16b$ and $256b$, respectively. Thus these are minimal models with multiplicative reduction at all four bad primes. Each bad prime contributes exponent one to the conductor \cite{seCrem,silverman,dd}. At $u,v,w$ the types are $\mathrm I_2$ on $E$ and $\mathrm I_1$ on $F$. At $\delta$ they are reversed. The component orders for these types are two and one even in the nonsplit case. Hence $C_E=8$ and $C_F=2$.

\textit{Descent into $E$.}
The squareclass description of the incoming isogeny uses $X$ on $E$ and $Z$ on $F$. The rational points
\[
 (0,0),\quad (u,ku),\quad (v,jv)
\]
on $E$ give the classes $b,u,v$. The last two points follow from \eqref{iii:seed250}. The class at the kernel is $16b$ modulo squares. These three classes generate the eight positive divisors of $b$ modulo squares, since $w$ occurs only in the first generator.

For the reverse inclusion, the usual support bound permits only signs and primes dividing $16b$. The real roots of the first cubic are $0$ and $(-A\pm\sqrt\delta)/2$, both of the latter positive. Thus every real Kummer value is positive. Suppose that $X\ne0$ has odd valuation $m$ at two. For $m<0$ or $m>4$ a unique term dominates in $X^3+AX^2+16bX$ and its valuation is odd. For $m=1$ or $3$ use
\[
 (Y/X)^2=X+A+16b/X.
\]
The two terms flanking $A$ have valuations $1$ and $3$ in some order. The right side is a unit congruent to three modulo four. This is impossible. The kernel and infinity have even valuations in their Kummer classes too. Thus there are exactly eight classes in the incoming Selmer group and each is represented globally.

\textit{Descent into $F$.}
The constant coefficient of the quadratic factor is $\delta$. The support bound leaves $1,-1,\delta,-\delta$. At $q$, the class of $\delta$ is trivial because $\delta\equiv A^2\pmod q$ and $q$ is odd. Both negative candidates are nonsquares there. Every nonzero local abscissa $Z$ of negative valuation gives a squareclass equal to one, since the quadratic factor divided by $Z^2$ is a unit congruent to one. At positive valuation the factor is congruent to $\delta$ and again a square. For a unit $Z$ in a nonsquare class, $Z$ cannot equal the square $A$ modulo $q$. The quadratic factor then reduces to $(Z-A)^2\ne0$ and is a square in $\Q_q$. The equation would force $Z$ to be a square. The remaining classes $1,\delta$ are supplied by infinity and the rational kernel. This proves the two equalities between rational and Selmer orders with the directions in Theorem~\ref{iii:windowthm}.

\textit{Rank, torsion and the marks.}
Lemma~\ref{iii:mw} gives $2^{r+2}=2\cdot8$, so $r=2$. Each curve has a unique nonzero rational point of order two since the other quadratic roots require $\sqrt{\delta}$ or $\sqrt b$. Neither point is divisible by two in its rational group, because its incoming Kummer class is nontrivial and doubling factors through the incoming map. Good reduction at two gives an injection on odd torsion. The reductions have even order by the integral equation at $x=0$ on $E$ and isogeny over the good residue field. More explicitly, $E(\mathbb F_2)$ has one point at $x=0$, either zero or two at $x=1$, and infinity. The order on each side is therefore two or four. This rules out odd torsion. Thus $T_E=T_F=2$. The free indices in \eqref{iii:ij} are $1$ and $4$ in the forward and dual directions. The regulator assertion now follows from the height identity in Section~\ref{iii:points}. The rational points used for the descent need not generate the full lattice at odd primes.

\textit{Real periods and the quotient.}
Both curves have two real components. The point $(0,0)$ on $E$ belongs to the component away from infinity, because $X=0$ is the smallest root. The isogeny maps the identity component onto the identity component and the kernel meets both components. Hence the image on real points has index two, matching the real kernel order. The differential multiplier is one. The two total real periods are therefore equal. The raw ratio is $2/8$, also equal to $C_F/C_E$. The correction multiplies it by four.
\end{proof}

The equalities of the rational and Selmer orders also kill the two isogeny kernels on the respective Tate--Shafarevich groups by the Kummer sequences. For instance an element killed by two on $E$ maps into the kernel of $\psi$ and then lies in the kernel of $\phi$. Both kernels vanish. The same reasoning on $F$ gives trivial two-primary subgroups on both sides. This argument leaves odd-primary groups and the common analytic order undetermined.

\subsection{The largest conductor in the search}
For $u=61$, $v=67$, $k=8$ and $j=3$, the quotient $(k-j)(k+j+1)/(v-u)$ equals ten. Thus $w=11$ and
\[
 b=44\,957,\qquad A=-2\,903,\qquad \delta=5\,550\,161,\qquad q=11.
\]
Here $A\equiv1\pmod{11}$. The two integral equations specialize to
\begin{align*}
 E &: y^2+xy=x^3-726x^2+44\,957x,\\
 F &: y^2+xy=x^3-726x^2-179\,828x+130\,510\,171.
\end{align*}
The points $(61,488)$ and $(67,201)$ map to $(798,-6145)$ and $(738,-2483)$ by \eqref{iii:phi250}. The three primes of $b$ each contribute a component ratio $1/2$ and $\delta$ contributes two. The product is $1/4$. Reversing the arrow changes the raw ratio to four and the regulator ratio to $1/4$, with equal corrected values in both directions. A rule that interpreted a raw four as evidence for a corrected four would fail on this reverse arrow.

\begin{figure}[htbp]
\centering
\includegraphics[width=.985\linewidth]{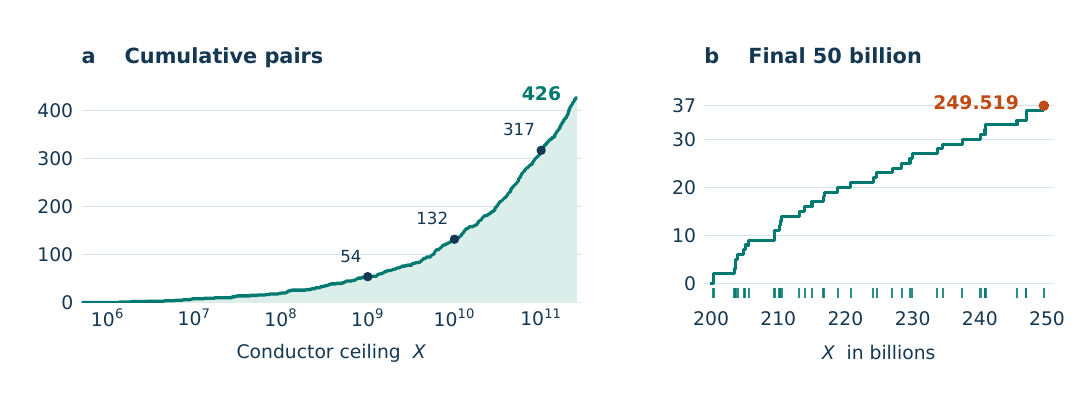}
\caption{The 426 pairs of the first construction ordered by conductor. Panel a counts these pairs up to $X$ on a logarithmic horizontal axis. Panel b starts the count again at 200 billion. The ticks below the axis mark 37 conductors, with the maximum rounded to three decimal places in billions.}\label{iii:windowplot}
\end{figure}

The product $44\,957\cdot5\,550\,161=249\,518\,588\,077$ falls $481\,411\,923$ below the ceiling. Figure~\ref{iii:windowplot} records the actual locations of the large conductors. No example was imposed at the endpoint.

\subsection{What the additional comparisons identify}
The 426 forward comparisons of the first construction all have the same vector $z=(-2,0,0,2)$ in the coordinates of Section~\ref{iii:design}. They give one constraint on the correction exponents when the scale is fixed. The 426 repetitions add no further linear directions. In fact $z$ is the last row minus the first row of witness A in Table~\ref{iii:bases}. This observation explains how an external example can still resolve a question about scale.

\begin{corollary}\label{iii:crossfamily}
The four equations in witness A, together with \emph{any one} of these 426 forward comparisons, uniquely determine all four exponents and the multiplicative constant. The absolute determinant of this augmented five-row matrix is four.
\end{corollary}
\begin{proof}
The original four equations allow $w=\lambda w_*$ and $\beta=2(1-\lambda)$ in \eqref{iii:affine}. The new equation is $z\cdot w+\beta=0$. Since $z\cdot w_*=0$, first $\beta=0$ and then $\lambda=1$. Subtract the fourth augmented row from the fifth and add the first. This changes the last row to $(0,0,0,0,1)$, leaving the determinant of witness A.
\end{proof}

This comparison uses disjoint conductors and separate input equations. Its target value follows from the descent and the regulator index. It tests the identification argument under that arithmetic specification. It gives no statistical evidence that the four exponents are uniquely determined among unrestricted functions of the four ratios.

\subsection{First-family replay and cumulative counts}
The search examines all $\binom{24}{2}\binom{299}{2}$ choices of the two primes $u<v$ and the two indices $j<k$ before filtering. It retained 426 tuples with 426 different conductors, ranging from $1\,359\,501$ to $249\,518\,588\,077$. The table includes the second family of Section~\ref{iii:complement}. Counts at successive cutoffs are cumulative.
\begin{center}
\begin{tabular}{@{}lrrrrrrrr@{}}
\toprule
$X$ & $10^6$ & $10^7$ & $10^8$ & $10^9$ & $10^{10}$ & $10^{11}$ & $2\cdot10^{11}$ & $2.5\cdot10^{11}$\\
\midrule
First & 0 & 8 & 20 & 54 & 132 & 317 & 389 & 426\\
Second & 1 & 8 & 32 & 82 & 213 & 545 & 718 & 787\\
All classes & 43 & 58 & 94 & 178 & 387 & 904 & 1,149 & 1,255\\
\bottomrule
\end{tabular}
\end{center}

The supplement records the exact equations and point images, the prime witnessing the obstruction, its square root of $A$, the rational quotient orders and the index calculation. Trial division proves the required primalities. The generator and a second enumeration use opposite point identities to obtain $A$. The second enumeration searches for square roots directly, while the first uses Euler's criterion. Both produced the same ordered CSV with SHA-256
\begin{center}\footnotesize\ttfamily
7287e52eb06a5c9321512d043bc59064796665b5c9f39c75e31b05f125deedfa
\end{center}

PARI/GP 2.19.1 returned $[2,2]$ for each of the 852 rank intervals with the two displayed types of input points. It checked all 1,704 point memberships, 3,408 prime-specific reduction records, conductors, discriminants and torsion orders. A private GitHub Codespace with Python 3.10.12 and PARI/GP 2.13.3 reproduced the enumeration, discriminants, conductors, torsion orders, Tamagawa products and point memberships. Its GP lacked \texttt{ellrank}. The rank intervals come from the local run. Both calculations use the same mathematical construction. The two programs visit 12,296,076 parameter choices in different orders.

A separate check uses the ordered roots of the completed cubics in the original $x$ coordinates. On $E$ these are $(-A+\sqrt{\delta})/8$, $(-A-\sqrt{\delta})/8$, $0$. On $F$ they are $-A/4$, $2\sqrt b$, $-2\sqrt b$. If $s,t$ are the square roots of the two gaps below the largest root of $F$, then
\[
 ((s+t)/2)^2=(-A+\sqrt{\delta})/8,\qquad
 st=\sqrt{\delta}/4 .
\]
Thus one AGM step recovers the gap inputs for $E$ in reverse order. This is another exact proof of the period equality. In python-flint 0.9.0, 384-bit AGM evaluation and 224-bit direct quadrature after independent cubic root isolation gave a common intersection of all four enclosures for every pair. The quadrature intervals retained 111 to 116 relative bits. The four-way intersection tests the implementations and their factors of two.

The local Lean 4.20.0 module \texttt{Window.lean} checks the row count, endpoints, strict increase of $N$ and the row conditions encoded in \texttt{Row.check}. These include the factorization identities, range, two point identities and a nonzero modular square witness. Five declarations reported no axiom dependencies. Changing $k$ in the first row broke the arithmetic test. Duplicating a row broke strict increase. Primality is checked separately. The rank proof, local reduction argument and global duality remain mathematical arguments outside these Lean statements.

\clearpage
\subsection{A complementary family with a change of real components}\label{iii:complement}
In the first construction the finite component ratio is $1/4$ and the period ratio is one. We now realize the same raw product by splitting it evenly between the two factors. Changing the sign of the linear coefficient in the source equation is essential. We use $b>0$ throughout this subsection and write the coefficient as $-b$. The positive prime $\delta$ below is an auxiliary factor of the conductor. The discriminant of the target curve is negative.

Choose odd primes $u<v$ and integers $1\leq j<k$ with
\begin{equation}\label{iii:compindices}
 (k-j)(k+j-1)=2(v-u).
\end{equation}
Set
\begin{equation}\label{iii:compdef}
 \begin{aligned}
 b&=uv,\qquad a=k(k-1)+u-v=j(j-1)+v-u,\\
 A&=4a+1=2\big(k(k-1)+j(j-1)\big)+1,\qquad
 \delta=A^2+64b .
 \end{aligned}
\end{equation}
In particular $A>0$. Assume that $\delta$ is prime. Then $\delta> b$ ensures coprimality. Consider
\begin{align}
 E' &: y^2+xy=x^3+a x^2-bx,\nonumber\\
 F' &: y^2+xy=x^3+a x^2+4bx+Ab.\label{iii:compmodels}
\end{align}

\begin{theorem}[Complementary semistable pairs]\label{iii:thmcomp}
The two curves in \eqref{iii:compmodels} have conductor $b\delta$, rank two over $\Q$ and rational torsion of order two. Let $\phi'$ be the quotient by $T=(0,0)$ on $E'$ and $\psi'$ its dual. Then
\[
 \#\selIII^{\phi'}(E')=V_{\phi'}=2,\qquad
 \#\selIII^{\psi'}(F')=V_{\psi'}=8 .
\]
The real locus of $E'$ has two components and that of $F'$ has one. For the indicated orientation,
\begin{equation}\label{iii:compratios}
 \frac{C_{F'}}{C_{E'}}=\frac12,\quad
 \frac{\Omega_{F'}}{\Omega_{E'}}=\frac12,\quad
 \frac{T_{E'}}{T_{F'}}=1,\quad
 \frac{R_{F'}}{R_{E'}}=4,\quad
 \mathcal B(E',F')=1.
\end{equation}
The two-primary Tate--Shafarevich groups vanish on both sides.
\end{theorem}

\begin{proof}
\textit{The map and the points.}
Use $X=4x$ on $E'$, $Z=4x+A$ on $F'$ and the respective ordinates $Y=8y+4x$ and $W=8y+4x$. The completed models are
\[
 Y^2=X(X^2+AX-16b),\qquad W^2=Z\big((Z-A)^2+64b\big).
\]
The degree-two map has $Z=X+A-16b/X$, $W=Y(1+16b/X^2)$. Substitution gives the target equation and $\phi'^*(dZ/W)=dX/Y$. The map extends at its two poles to the quotient with kernel $\{O,T\}$. The rational points and their images in the original integral coordinates are
\begin{align*}
 P_1&=(-u,ku),& Q_1&=(v-u,ku+(k-1)v),\\
 P_2&=(-v,jv),& Q_2&=(u-v,jv+(j-1)u).
\end{align*}
Indeed substitution of $P_1$ gives $k(k-1)=a-u+v$ after division by $u^2$. The second point gives $j(j-1)=a-v+u$. Conversely these two equations force \eqref{iii:compindices}. For $x\ne0$ the map takes $(x,y)$ to $(x-b/x,y+b(y+x)/x^2)$, giving the two image formulas.

\textit{Reduction.}
From the integral models one obtains
\[
\begin{array}{c|rr|ccc|c}
 &\Delta&c_4&u&v&\delta&C\\ \hline
 E'& b^2\delta&A^2+48b&\mathrm I_2&\mathrm I_2&\mathrm I_1&4\\
 F'&-b\delta^2&A^2-192b&\mathrm I_1&\mathrm I_1&\mathrm I_2&2.
\end{array}
\]
Both discriminants are odd. At $u$ and $v$, the two $c_4$ values reduce to $A^2$, a unit by coprimality. At $\delta$ the corresponding residues are $-16b$ and $-256b$, again units. The table follows by minimality and multiplicative reduction as in Theorem~\ref{iii:windowthm}. Each bad prime contributes conductor exponent one.

\textit{The incoming classes on $E'$.}
The usual support condition for descent into $E'$ leaves the squareclasses generated by $-1,2,u,v$. A class with odd $2$-adic valuation cannot occur. To see this, take an abscissa $X\ne0$ with $m=v_2(X)$ odd. If $m<0$, the cubic term is uniquely of least valuation, namely $3m$. If $m>4$, the term $-16bX$ is uniquely of least valuation $m+4$. Both are odd. At $m=1,3$ we have
\[
 (Y/X)^2=X+A-16b/X\equiv3\pmod4 .
\]
Indeed the terms beside $A$ have valuations one and three in some order. The class at $T$ is $-16b$ modulo squares. Thus the only remaining possibilities are the eight signed divisors of $b$.

All eight occur over $\Q$. The three rational points $T,P_1,P_2$ yield $-b,-u,-v$. Their product has squareclass $-1$. Multiplication by this class produces $u$ and $v$ separately. The three generators $-1,u,v$ are independent by the real sign and the two prime valuations. Hence the rational image and the Selmer group for $\psi'$ both have order eight.

\textit{The incoming classes on $F'$.}
Here the coefficient controlling the support is $\delta$. For any real solution off the kernel, $Z$ is positive since $(Z-A)^2+64b>0$. This single real condition excludes the negative candidates. The classes $1$ and $\delta$ are represented by infinity and the kernel. This proves the order two assertion for $\phi'$ without any additional quadratic character tests.

\textit{Rank and torsion.}
The product of the two rational orders is $16=2^{r+2}$, giving $r=2$ by Lemma~\ref{iii:mw}. On $E'$ the remaining quadratic factor has discriminant $\delta$, a nonsquare, and on $F'$ it has no real roots. Each curve therefore has just one rational point of order two. Neither can be doubled from a rational point, because its incoming squareclass is nontrivial and multiplication by two factors through the incoming map. At the good prime two, the source reduction has one point with $x=0$, zero or two with $x=1$, and infinity. Isogeny gives the same order on the target. Injectivity of reduction on odd torsion finishes the claim. The forward and dual free indices are consequently one and four. This gives the regulator ratio via Section~\ref{iii:points}.

\textit{Real measure and the corrected ratio.}
The source cubic has one negative and one positive root in addition to zero. The target cubic has the single real root $Z=0$ in the $Z$ coordinate. The differential is nonzero, so the image of the real map is an open subgroup of the connected target and is therefore the whole target. Its kernel has two real points. With multiplier one on minimal differentials, the full source integral counts the target twice. Hence $\Omega_{F'}/\Omega_{E'}=1/2$. Combining this with the component product gives $P_{\phi'}=1/4$, in agreement with the two Selmer orders. The regulator factor gives \eqref{iii:compratios}. Finally the rational images exhaust both isogeny Selmer groups. The two isogeny kernels on the Tate--Shafarevich groups vanish, so their compositions have trivial kernel. These compositions are multiplication by two. This proves the last assertion.
\end{proof}

\paragraph{Why the sign matters.}
Keeping the positive linear coefficient $b$ of \eqref{iii:ef250} and imposing $A^2-64b<0$ instead gives a connected source and two target components. The image is then the target identity component. At differential multiplier one, the image index and real kernel order both equal two, so the period ratio would be one. Counting components alone misses the contribution of the kernel.

\paragraph{A small example.}
Take $(u,v,j,k)=(7,19,3,6)$. Then $a=18$, $b=133$, $A=73$, $\delta=13\,841$ and $N=1\,840\,853$. The points $(-7,42)$ and $(-19,57)$ map to $(12,137)$ and $(-12,71)$. Both images have positive $Z$.
\begin{figure}[htbp]
\centering
\includegraphics[width=.98\linewidth]{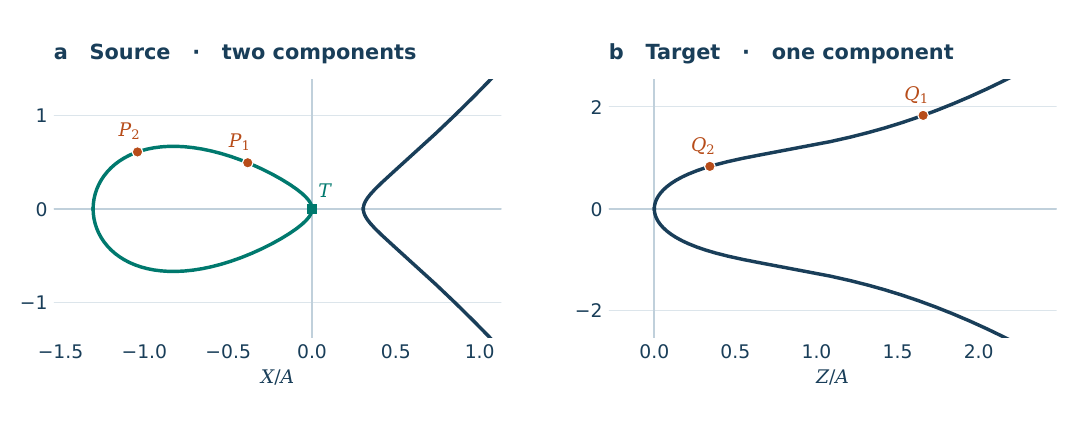}
\caption{The completed real cubics at $N=1\,840\,853$. The vertical coordinates are $Y/A^{3/2}$ and $W/A^{3/2}$. The points on the bounded source component map to the single target component. The two images have opposite signs of $x$ in the original coordinates. The unbounded branches meet at infinity on the projective curve. The factor of two in the period follows from the degree of the real map and its differential.}\label{iii:components}
\end{figure}

\subsection{The search boundary and two optional filters}\label{iii:searchcomp}
For this construction the conductor cap alone bounds the primes. From $N=b(A^2+64b)\le 250\,000\,000\,000$ we obtain $b<62\,500$, hence $u<250$. If $v\ge5000$, then $b\ge15\,000$ and $A\ge4(v-u)+1>19\,000$, which already gives $N>250\,000\,000\,000$. This justifies $v<5000$ for the entire specified search.

For each prime pair, write $d=k-j$, $h=k+j-1$. These are positive factors of $2(v-u)$ with $d<h$ and opposite parities. Conversely
\[
 j=(h-d+1)/2,\qquad k=j+d
\]
recovers a unique admissible pair of indices from each such factorization. A second program starts with $j,k$ and uses $v-u=(k-j)(k+j-1)/2$. It stops increasing $u$ once the conductor exceeds the cap. For the outer loop one may stop as soon as
\[
 15\big((2k(k-1)+1)^2+64\cdot15\big)>250\,000\,000\,000,
\]
since $b\ge15$ and $A\ge2k(k-1)+1$. These are independent ways to enumerate the same finite set of parameters.

In the window $500\,000\le N\le250\,000\,000\,000$, both enumerations give exactly 787 tuples with 787 distinct conductors. This count exhausts the construction in \eqref{iii:compindices}--\eqref{iii:compmodels} under the stated prime conditions and positive indices. It says nothing about completeness among all elliptic curves of rank two. The largest observed $v$ is 1,487. The least conductor is $586\,859$ at $(u,v,j,k)=(7,13,1,4)$. The largest is
\[
 \begin{aligned}
 (u,v,j,k)&=(31,757,6,39),& (a,A,b)&=(756,3025,23\,467),\\
 \delta&=10\,652\,513,& N&=249\,982\,522\,571 .
 \end{aligned}
\]
The gap to the ceiling is $17\,477\,429$. The ordered files from both programs have the same SHA-256 digest
\begin{center}\footnotesize\ttfamily
ba18e1e8fdb3a1c349a4bb7ed64a62a85c798d73897f4d62094c96979927a72f
\end{center}

An initial search proposed two restrictions. Write $Q$ for the existence of $q\in\{u,v\}$ with $q\equiv3\pmod4$ and $(A/q)=1$, where parentheses denote the Legendre symbol. Write $\chi=(A/\delta)$. Theorem~\ref{iii:thmcomp} needs neither $Q$ nor $\chi=-1$. The counts quantify the effect.
\begin{center}
\begin{tabular}{@{}lrrr@{}}
\toprule
&$\chi=-1$&$\chi=1$&Total\\\midrule
$Q$ holds & 173 & 166 & 339\\
$Q$ fails & 167 & 281 & 448\\\midrule
Total & 340 & 447 & 787\\
\bottomrule
\end{tabular}
\end{center}
Requiring both predicates omits 614 valid pairs. Limiting that restricted output to the first 50 sorted rows would lower the largest displayed conductor to $14\,431\,733\,339$. The table retains the first twenty from the restricted selection to make that run reproducible. All 787 rows are available in the accompanying file \texttt{comp/pairs.csv}.

\begin{table}[htbp]\centering\small
\caption{First twenty complementary pairs by conductor satisfying both optional filters. In every row $C_{F'}/C_{E'}=\Omega_{F'}/\Omega_{E'}=1/2$ and $R_{F'}/R_{E'}=4$.}\label{iii:filtered}
\begin{tabular}{@{}rrcrrrr@{}}
\toprule
$u$ & $v$ & $(j,k)$ & $a$ & $b$ & $\delta$ & $N$ \\
\midrule
7 & 19 & $(3,6)$ & $18$ & $133$ & $13\,841$ & $1\,840\,853$ \\
3 & 11 & $(8,9)$ & $64$ & $33$ & $68\,161$ & $2\,249\,313$ \\
11 & 23 & $(3,6)$ & $18$ & $253$ & $21\,521$ & $5\,444\,813$ \\
7 & 43 & $(1,9)$ & $36$ & $301$ & $40\,289$ & $12\,126\,989$ \\
13 & 31 & $(3,7)$ & $24$ & $403$ & $35\,201$ & $14\,186\,003$ \\
5 & 83 & $(1,13)$ & $78$ & $415$ & $124\,529$ & $51\,679\,535$ \\
23 & 59 & $(1,9)$ & $36$ & $1\,357$ & $107\,873$ & $146\,383\,661$ \\
23 & 47 & $(7,10)$ & $66$ & $1\,081$ & $139\,409$ & $150\,701\,129$ \\
29 & 47 & $(5,8)$ & $38$ & $1\,363$ & $110\,641$ & $150\,803\,683$ \\
7 & 67 & $(10,15)$ & $150$ & $469$ & $391\,217$ & $183\,480\,773$ \\
7 & 127 & $(1,16)$ & $120$ & $889$ & $288\,257$ & $256\,260\,473$ \\
43 & 61 & $(5,8)$ & $38$ & $2\,623$ & $191\,281$ & $501\,730\,063$ \\
5 & 167 & $(8,20)$ & $218$ & $835$ & $815\,569$ & $681\,000\,115$ \\
17 & 59 & $(13,16)$ & $198$ & $1\,003$ & $693\,041$ & $695\,120\,123$ \\
7 & 163 & $(6,19)$ & $186$ & $1\,141$ & $628\,049$ & $716\,603\,909$ \\
23 & 83 & $(10,15)$ & $150$ & $1\,909$ & $483\,377$ & $922\,766\,693$ \\
31 & 103 & $(4,13)$ & $84$ & $3\,193$ & $317\,921$ & $1\,015\,121\,753$ \\
47 & 83 & $(1,9)$ & $36$ & $3\,901$ & $270\,689$ & $1\,055\,957\,789$ \\
37 & 79 & $(9,13)$ & $114$ & $2\,923$ & $395\,921$ & $1\,157\,277\,083$ \\
37 & 103 & $(1,12)$ & $66$ & $3\,811$ & $314\,129$ & $1\,197\,145\,619$ \\
\bottomrule
\end{tabular}
\end{table}

\subsection{Which weights do the two families determine?}\label{iii:twoDirections}
The vectors from the two semistable constructions, with the conventions of Section~\ref{iii:design}, are
\[
 z=(-2,0,0,2),\qquad z'=(-1,-1,0,2).
\]
The first two columns give a minor of determinant two. The scalar product is six. Thus these two directions are linearly independent and oblique. The change $z'-z=(1,-1,0,0)$ transfers one power of two between the finite and real factors without changing their product.

\begin{corollary}[The remaining degrees of freedom]\label{iii:directions}
At fixed unit scale the monomial $B_w$ gives one throughout both constructed families exactly when
\[
 w=(s,s,t,s),\qquad s,t\in\R .
\]
With a free multiplier $2^\beta$ the complete solution is
\[
 w=(s,s,t,r),\qquad \beta=2(s-r),\qquad s,t,r\in\R .
\]
\end{corollary}
\begin{proof}
The two equations are $-2w_1+2w_4+\beta=0$ and $-w_1-w_2+2w_4+\beta=0$. Their difference forces $w_1=w_2$. Substitution fixes the intercept, and setting it equal to zero gives $w_4=w_1$. The third coordinate never occurs. Substitution also proves both converses.
\end{proof}

In particular the two families force the period and component weights to agree. They give no absolute numerical value for their common weight unless a normalization is added. With $w_4=1$ at unit scale we obtain $w_1=w_2=1$, and $w_3$ remains arbitrary. Both $(1,1,2,1)$ and $(2,2,0,2)$ give one on all 1,213 semistable pairs. The original marked data still supply the information about torsion and scale used in Corollary~\ref{iii:crossfamily}.

\subsection{Cross-checks of rank, saturation and periods}\label{iii:checkfamilies}
\paragraph{Rank and local reduction.}
PARI/GP 2.19.1 gave $[2,2]$ for the rank bounds of all 1,574 complementary models with the specified point pairs. The run checked 3,148 points and 4,722 local triples $(p,f_p,c_p)$, in addition to discriminants, conductors, torsion orders and Tamagawa products. In the vector $[N,v,c,F,L]$ of \texttt{ellglobalred} the product is the third entry \cite{mePARI}. Thus the indices are \texttt{G[3]} in GP and \texttt{G[2]} in the zero-based Python interface. At $N=1\,840\,853$ the source gives four in the latter position. The next entry is a factorization matrix. The corrected \texttt{cypari2} run passed on both sides of every pair. It shares the underlying PARI library with the GP run. A private GitHub Codespace reproduced all 787 rows byte for byte. Its PARI/GP 2.13.3 checked the two marked points, conductor, discriminant, torsion order and Tamagawa product on all 1,574 models. This replay omitted rank.

\paragraph{Descent from coefficients.}
The SageMath routine \texttt{two\_descent\_by\_two\_isogeny} with \texttt{proof=True} takes only the curve coefficients for this check \cite{sage,sgDescent}. We used the modular SageMath implementation distributed by passageMath 10.8.17. The two pairs of output counts give the globally soluble covers found and the everywhere locally soluble covers for the two directions. On each source the tuple was $(8,8,2,2)$ and on each target $(2,2,8,8)$. Both lower and upper products equal 16, giving rank two. This uses a quartic algorithm distinct from \texttt{ellrank}. A rational point search helper is shared with PARI.

\begin{center}\small
\begin{tabular}{@{}lrrrr@{}}
\toprule
Family & Pairs & Models & Rank $[2,2]$ & Saturation index one\\\midrule
Theorem~\ref{iii:windowthm} & 426 & 852 & 852 & 852\\
Theorem~\ref{iii:thmcomp} & 787 & 1,574 & 1,574 & 1,574\\\midrule
Total & 1,213 & 2,426 & 2,426 & 2,426\\
\bottomrule
\end{tabular}
\end{center}

\paragraph{The marked subgroups.}
We submitted the two points on each side to the Sage interface to Cremona's eclib \cite{sgEclib}. We disabled preliminary saturation and then called \texttt{saturate(max\_prime=-1, min\_prime=2)}. This asks eclib to determine its own upper bound and handle all required primes. A prime already excluded by the bound need not be enumerated. All 2,426 calls reported success, an index gain of one and an empty unresolved list. Subject to this computation and its index bounds, the two marks on every model span the full free group. No such conclusion is needed to deduce either regulator ratio. As controls we replaced the first mark by its $m$-fold multiple on both sides at $N=1\,359\,501$, with $m=1,2,3,5,7$. All ten trials recovered the specified index. This separates a successful test for a saturated subgroup from a procedure that simply returns one.

The 20 largest conductors in the first construction start at $216\,711\,469\,447$. The first 50 end at $754\,140\,215$. Both subsets are included in the full comparison. For the second construction the numerical marked Gram determinants computed by eclib and by \texttt{ellheightmatrix} differed by less than $1.93\cdot10^{-16}$ in relative value. This last diagnostic uses binary64 output from eclib. The index checks have a separate basis.

\paragraph{The archimedean factor.}
Put $r=(-A+\sqrt\delta)/8$ and $s=(-A-\sqrt\delta)/8$. The completed source has roots $s,0,r$ in its original $x$ coordinate. The target has one real root $x_0=-A/4$ and two other roots $\pm2i\sqrt b$. Their distance from $x_0$ is $L=\sqrt\delta/4$. Since $r-s=L$ and $(L+x_0)/2=r$, the full period formulas \cite{agm} give
\[
 \Omega_{E'}=\frac{2\pi}{\operatorname{AGM}(\sqrt r,\sqrt{r-s})},
 \qquad
 \Omega_{F'}=\frac{\pi}{\operatorname{AGM}(\sqrt L,\sqrt{(L+x_0)/2})}.
\]
This recovers the ratio $1/2$ exactly. A calculation with python-flint 0.9.0 used the explicit roots for 384-bit AGM evaluation and separately isolated the cubic roots for 224-bit quadrature. For every pair the four interval estimates for $\Omega_{E'}$ and $2\Omega_{F'}$ had a common intersection. The AGM intervals retained 370--380 relative bits and the integrals 110--116 bits. All four cross-ratios per pair enclosed $1/2$ and excluded one. The 3,148 tests reuse four period calculations per pair.

\paragraph{Scope of formal verification.}
Appendix~\ref{iii:leanappendix} lists the formal statements and axiom reports. The two complementary modules check the linear implications, counterexamples and arithmetic of the 787 rows. They leave the number-theoretic interpretation to the proofs above. The Sage, eclib, PARI and interval tests are separate from the Lean results.

\clearpage
\section{Conclusion}
The original selection gives 144 corrected quotients of four. A different selection, made by constructing points and certifying both isogeny quotients, gives 1,213 corrected quotients of one. The two constructions separate a local factor of two from a real period factor of two. This change proves equality of the two corresponding weights without recourse to the historical sample. Determining the full correction requires additional information. The original marked paths provide that information through the matrices of Section~\ref{iii:design}.

The distinguishing feature of the selected roots is visible in the corrected quotient on the tree. The raw local product can move by several powers of two along a single path. Neither a matching scalar product of local orders nor an isometry is enough to recover the full Selmer dimension. The examples show two mechanisms for this loss of information, one involving a change in a real period and one involving rational torsion. Direct interval evaluation tests the real periods. The marked characters test equality of free images, while the rational two-torsion dimensions distinguish groups of equal order. The remaining absolute odd-primary question needs information from outside the tree, and the exact second-order vanishing in the separate analytic example is still open in this study.

\section*{Declarations}
\authorinfo
\paragraph{Provenance and availability.}
This revision extends R06. The \href{https://github.com/eit-orbitos/NOVA-Q-EIT-Papers-I-XV/tree/main/Paper_III_R07}{R07 repository} provides the manuscript and its computational supplement. The supplement contains the data, certificates, seven Lean source files and executable checks. The earlier RC4 edition remains available separately \cite{origIII}.
\paragraph{Use of AI.} OpenAI ChatGPT and Codex assisted with drafting, literature searches, proof development, code, figures and numerical checks. Claude and Tasklet received methodological questions on the original study. An author-supplied Gemini review suggested the two-prime construction. We corrected the sign conventions and software indexing, removed the auxiliary character filters and derived the scale conditions. These contributions provide no human peer review.
\authorrights
\clearpage
\appendix
\section{The 144 original oriented comparisons}\label{ap:IIIpaths}
Each row gives the selected source $E$ and the endpoint $F$. Since each component is a tree, these labels specify the simple path uniquely. Let $h$ count its arrows. The next five columns are signed base-two exponents
\[
 s=\log_2P,\quad c=\log_2(C_F/C_E),\quad o=\log_2(\Omega_F/\Omega_E),
 \quad r=\log_2(R_F/R_E),\quad t=\log_2(T_E/T_F).
\]
The two checks are $s=c+o$ and $s+r+2t=2$. The last column $\delta$ gives the exponent error $s-2$ made by reporting $P$ alone. Zero is the raw agreement case. For example, the first row gives $7+3=10$ and $10-6-2=2$.
\begingroup\small\setlength{\tabcolsep}{5.2pt}\renewcommand{\arraystretch}{1.12}
\begin{longtable}{@{}llrrrrrrr@{}}
\caption{Exact path exponents and error of the raw product}\\
\toprule
$E$ & $F$ & $h$ & $s$ & $c$ & $o$ & $r$ & $t$ & $\delta$\\\midrule\endfirsthead
\multicolumn{9}{l}{\small\itshape Exact path exponents and error of the raw product (continued)}\\[3pt]\toprule
$E$ & $F$ & $h$ & $s$ & $c$ & $o$ & $r$ & $t$ & $\delta$\\\midrule\endhead
\midrule\endfoot\bottomrule\endlastfoot
\texttt{194040co6} & \texttt{194040co1} & 3 & $10$ & $7$ & $3$ & $-6$ & $-1$ & $8$\\
\texttt{194040co6} & \texttt{194040co2} & 2 & $8$ & $6$ & $2$ & $-4$ & $-1$ & $6$\\
\texttt{194040co6} & \texttt{194040co3} & 3 & $4$ & $3$ & $1$ & $-2$ & $0$ & $2$\\
\texttt{194040co6} & \texttt{194040co4} & 1 & $6$ & $5$ & $1$ & $-2$ & $-1$ & $4$\\
\texttt{194040co6} & \texttt{194040co5} & 2 & $2$ & $2$ & $0$ & $0$ & $0$ & $0$\\
\texttt{194766c4} & \texttt{194766c1} & 2 & $8$ & $6$ & $2$ & $-4$ & $-1$ & $6$\\
\texttt{194766c4} & \texttt{194766c2} & 1 & $6$ & $5$ & $1$ & $-2$ & $-1$ & $4$\\
\texttt{194766c4} & \texttt{194766c3} & 2 & $2$ & $2$ & $0$ & $0$ & $0$ & $0$\\
\texttt{226005g3} & \texttt{226005g1} & 2 & $0$ & $-2$ & $2$ & $2$ & $0$ & $-2$\\
\texttt{226005g3} & \texttt{226005g2} & 1 & $4$ & $3$ & $1$ & $0$ & $-1$ & $2$\\
\texttt{226005g3} & \texttt{226005g4} & 2 & $4$ & $4$ & $0$ & $-2$ & $0$ & $2$\\
\texttt{226005g3} & \texttt{226005g5} & 3 & $4$ & $5$ & $-1$ & $-4$ & $1$ & $2$\\
\texttt{226005g3} & \texttt{226005g6} & 3 & $0$ & $1$ & $-1$ & $0$ & $1$ & $-2$\\
\texttt{226920a6} & \texttt{226920a1} & 3 & $10$ & $7$ & $3$ & $-6$ & $-1$ & $8$\\
\texttt{226920a6} & \texttt{226920a2} & 2 & $10$ & $8$ & $2$ & $-4$ & $-2$ & $8$\\
\texttt{226920a6} & \texttt{226920a3} & 3 & $6$ & $5$ & $1$ & $-2$ & $-1$ & $4$\\
\texttt{226920a6} & \texttt{226920a4} & 1 & $6$ & $5$ & $1$ & $-2$ & $-1$ & $4$\\
\texttt{226920a6} & \texttt{226920a5} & 2 & $2$ & $2$ & $0$ & $0$ & $0$ & $0$\\
\texttt{245310bs8} & \texttt{245310bs1} & 4 & $8$ & $4$ & $4$ & $-4$ & $-1$ & $6$\\
\texttt{245310bs8} & \texttt{245310bs2} & 3 & $10$ & $7$ & $3$ & $-4$ & $-2$ & $8$\\
\texttt{245310bs8} & \texttt{245310bs3} & 4 & $6$ & $4$ & $2$ & $-2$ & $-1$ & $4$\\
\texttt{245310bs8} & \texttt{245310bs4} & 2 & $10$ & $8$ & $2$ & $-4$ & $-2$ & $8$\\
\texttt{245310bs8} & \texttt{245310bs5} & 3 & $8$ & $7$ & $1$ & $-4$ & $-1$ & $6$\\
\texttt{245310bs8} & \texttt{245310bs6} & 1 & $6$ & $5$ & $1$ & $-2$ & $-1$ & $4$\\
\texttt{245310bs8} & \texttt{245310bs7} & 2 & $2$ & $2$ & $0$ & $0$ & $0$ & $0$\\
\texttt{256410m4} & \texttt{256410m1} & 2 & $6$ & $5$ & $1$ & $-4$ & $0$ & $4$\\
\texttt{256410m4} & \texttt{256410m2} & 1 & $6$ & $5$ & $1$ & $-2$ & $-1$ & $4$\\
\texttt{256410m4} & \texttt{256410m3} & 2 & $4$ & $3$ & $1$ & $-2$ & $0$ & $2$\\
\texttt{256410q5} & \texttt{256410q1} & 3 & $6$ & $6$ & $0$ & $-4$ & $0$ & $4$\\
\texttt{256410q5} & \texttt{256410q2} & 2 & $6$ & $6$ & $0$ & $-2$ & $-1$ & $4$\\
\texttt{256410q5} & \texttt{256410q3} & 1 & $6$ & $6$ & $0$ & $-2$ & $-1$ & $4$\\
\texttt{256410q5} & \texttt{256410q4} & 3 & $2$ & $3$ & $-1$ & $0$ & $0$ & $0$\\
\texttt{256410q5} & \texttt{256410q6} & 2 & $2$ & $3$ & $-1$ & $0$ & $0$ & $0$\\
\texttt{297330bm4} & \texttt{297330bm1} & 2 & $8$ & $6$ & $2$ & $-4$ & $-1$ & $6$\\
\texttt{297330bm4} & \texttt{297330bm2} & 1 & $6$ & $5$ & $1$ & $-2$ & $-1$ & $4$\\
\texttt{297330bm4} & \texttt{297330bm3} & 2 & $4$ & $4$ & $0$ & $-2$ & $0$ & $2$\\
\texttt{305256n4} & \texttt{305256n1} & 2 & $8$ & $6$ & $2$ & $-4$ & $-1$ & $6$\\
\texttt{305256n4} & \texttt{305256n2} & 1 & $6$ & $5$ & $1$ & $-2$ & $-1$ & $4$\\
\texttt{305256n4} & \texttt{305256n3} & 2 & $2$ & $2$ & $0$ & $0$ & $0$ & $0$\\
\texttt{312018bm4} & \texttt{312018bm1} & 2 & $4$ & $3$ & $1$ & $-2$ & $0$ & $2$\\
\texttt{312018bm4} & \texttt{312018bm2} & 1 & $6$ & $5$ & $1$ & $-2$ & $-1$ & $4$\\
\texttt{312018bm4} & \texttt{312018bm3} & 2 & $2$ & $1$ & $1$ & $0$ & $0$ & $0$\\
\texttt{341202w5} & \texttt{341202w1} & 3 & $4$ & $1$ & $3$ & $0$ & $-1$ & $2$\\
\texttt{341202w5} & \texttt{341202w2} & 2 & $6$ & $4$ & $2$ & $0$ & $-2$ & $4$\\
\texttt{341202w5} & \texttt{341202w3} & 3 & $4$ & $3$ & $1$ & $0$ & $-1$ & $2$\\
\texttt{341202w5} & \texttt{341202w4} & 1 & $4$ & $3$ & $1$ & $0$ & $-1$ & $2$\\
\texttt{341202w5} & \texttt{341202w6} & 2 & $0$ & $0$ & $0$ & $2$ & $0$ & $-2$\\
\texttt{348910q4} & \texttt{348910q1} & 2 & $4$ & $2$ & $2$ & $0$ & $-1$ & $2$\\
\texttt{348910q4} & \texttt{348910q2} & 1 & $4$ & $3$ & $1$ & $0$ & $-1$ & $2$\\
\texttt{348910q4} & \texttt{348910q3} & 2 & $2$ & $2$ & $0$ & $0$ & $0$ & $0$\\
\texttt{356730cg4} & \texttt{356730cg1} & 2 & $8$ & $6$ & $2$ & $-4$ & $-1$ & $6$\\
\texttt{356730cg4} & \texttt{356730cg2} & 1 & $6$ & $5$ & $1$ & $-2$ & $-1$ & $4$\\
\texttt{356730cg4} & \texttt{356730cg3} & 2 & $2$ & $2$ & $0$ & $0$ & $0$ & $0$\\
\texttt{370230cc4} & \texttt{370230cc1} & 2 & $6$ & $4$ & $2$ & $-4$ & $0$ & $4$\\
\texttt{370230cc4} & \texttt{370230cc2} & 1 & $6$ & $5$ & $1$ & $-2$ & $-1$ & $4$\\
\texttt{370230cc4} & \texttt{370230cc3} & 2 & $2$ & $2$ & $0$ & $0$ & $0$ & $0$\\
\texttt{373230s4} & \texttt{373230s1} & 2 & $2$ & $1$ & $1$ & $0$ & $0$ & $0$\\
\texttt{373230s4} & \texttt{373230s2} & 1 & $6$ & $5$ & $1$ & $-2$ & $-1$ & $4$\\
\texttt{373230s4} & \texttt{373230s3} & 2 & $8$ & $7$ & $1$ & $-4$ & $-1$ & $6$\\
\texttt{373230s4} & \texttt{373230s5} & 3 & $10$ & $9$ & $1$ & $-6$ & $-1$ & $8$\\
\texttt{373230s4} & \texttt{373230s6} & 3 & $4$ & $4$ & $0$ & $-2$ & $0$ & $2$\\
\texttt{373230s4} & \texttt{373230s7} & 4 & $6$ & $5$ & $1$ & $-4$ & $0$ & $4$\\
\texttt{373230s4} & \texttt{373230s8} & 4 & $6$ & $6$ & $0$ & $-4$ & $0$ & $4$\\
\texttt{389130p4} & \texttt{389130p1} & 2 & $6$ & $4$ & $2$ & $-4$ & $0$ & $4$\\
\texttt{389130p4} & \texttt{389130p2} & 1 & $6$ & $5$ & $1$ & $-2$ & $-1$ & $4$\\
\texttt{389130p4} & \texttt{389130p3} & 2 & $2$ & $2$ & $0$ & $0$ & $0$ & $0$\\
\texttt{389298cf3} & \texttt{389298cf1} & 2 & $6$ & $6$ & $0$ & $-2$ & $-1$ & $4$\\
\texttt{389298cf3} & \texttt{389298cf2} & 1 & $6$ & $6$ & $0$ & $-2$ & $-1$ & $4$\\
\texttt{389298cf3} & \texttt{389298cf4} & 2 & $2$ & $3$ & $-1$ & $0$ & $0$ & $0$\\
\texttt{392190k2} & \texttt{392190k1} & 1 & $4$ & $3$ & $1$ & $-2$ & $0$ & $2$\\
\texttt{392190n2} & \texttt{392190n1} & 1 & $4$ & $3$ & $1$ & $-2$ & $0$ & $2$\\
\texttt{394485g8} & \texttt{394485g1} & 4 & $4$ & $0$ & $4$ & $-2$ & $0$ & $2$\\
\texttt{394485g8} & \texttt{394485g2} & 3 & $6$ & $3$ & $3$ & $-2$ & $-1$ & $4$\\
\texttt{394485g8} & \texttt{394485g3} & 4 & $2$ & $0$ & $2$ & $0$ & $0$ & $0$\\
\texttt{394485g8} & \texttt{394485g4} & 2 & $6$ & $4$ & $2$ & $-2$ & $-1$ & $4$\\
\texttt{394485g8} & \texttt{394485g5} & 3 & $4$ & $3$ & $1$ & $-2$ & $0$ & $2$\\
\texttt{394485g8} & \texttt{394485g6} & 1 & $6$ & $5$ & $1$ & $-2$ & $-1$ & $4$\\
\texttt{394485g8} & \texttt{394485g7} & 2 & $2$ & $2$ & $0$ & $0$ & $0$ & $0$\\
\texttt{395850e6} & \texttt{395850e1} & 3 & $4$ & $1$ & $3$ & $-2$ & $0$ & $2$\\
\texttt{395850e6} & \texttt{395850e2} & 2 & $6$ & $4$ & $2$ & $-2$ & $-1$ & $4$\\
\texttt{395850e6} & \texttt{395850e3} & 3 & $2$ & $1$ & $1$ & $0$ & $0$ & $0$\\
\texttt{395850e6} & \texttt{395850e4} & 1 & $6$ & $5$ & $1$ & $-2$ & $-1$ & $4$\\
\texttt{395850e6} & \texttt{395850e5} & 2 & $2$ & $2$ & $0$ & $0$ & $0$ & $0$\\
\texttt{401709b4} & \texttt{401709b1} & 2 & $6$ & $4$ & $2$ & $-2$ & $-1$ & $4$\\
\texttt{401709b4} & \texttt{401709b2} & 1 & $6$ & $5$ & $1$ & $-2$ & $-1$ & $4$\\
\texttt{401709b4} & \texttt{401709b3} & 2 & $4$ & $4$ & $0$ & $-2$ & $0$ & $2$\\
\texttt{413490da4} & \texttt{413490da1} & 2 & $8$ & $6$ & $2$ & $-4$ & $-1$ & $6$\\
\texttt{413490da4} & \texttt{413490da2} & 1 & $6$ & $5$ & $1$ & $-2$ & $-1$ & $4$\\
\texttt{413490da4} & \texttt{413490da3} & 2 & $2$ & $2$ & $0$ & $0$ & $0$ & $0$\\
\texttt{427025b4} & \texttt{427025b1} & 2 & $4$ & $2$ & $2$ & $0$ & $-1$ & $2$\\
\texttt{427025b4} & \texttt{427025b2} & 1 & $4$ & $3$ & $1$ & $0$ & $-1$ & $2$\\
\texttt{427025b4} & \texttt{427025b3} & 2 & $2$ & $2$ & $0$ & $0$ & $0$ & $0$\\
\texttt{428298m2} & \texttt{428298m1} & 1 & $4$ & $3$ & $1$ & $-2$ & $0$ & $2$\\
\texttt{433590v4} & \texttt{433590v1} & 2 & $8$ & $6$ & $2$ & $-4$ & $-1$ & $6$\\
\texttt{433590v4} & \texttt{433590v2} & 1 & $6$ & $5$ & $1$ & $-2$ & $-1$ & $4$\\
\texttt{433590v4} & \texttt{433590v3} & 2 & $4$ & $4$ & $0$ & $-2$ & $0$ & $2$\\
\texttt{439110q4} & \texttt{439110q1} & 2 & $2$ & $1$ & $1$ & $0$ & $0$ & $0$\\
\texttt{439110q4} & \texttt{439110q2} & 1 & $6$ & $5$ & $1$ & $-2$ & $-1$ & $4$\\
\texttt{439110q4} & \texttt{439110q3} & 2 & $4$ & $3$ & $1$ & $-2$ & $0$ & $2$\\
\texttt{442680ba3} & \texttt{442680ba1} & 2 & $8$ & $6$ & $2$ & $-4$ & $-1$ & $6$\\
\texttt{442680ba3} & \texttt{442680ba2} & 1 & $6$ & $5$ & $1$ & $-2$ & $-1$ & $4$\\
\texttt{442680ba3} & \texttt{442680ba4} & 2 & $2$ & $2$ & $0$ & $0$ & $0$ & $0$\\
\texttt{448800bh4} & \texttt{448800bh1} & 1 & $6$ & $5$ & $1$ & $-2$ & $-1$ & $4$\\
\texttt{448800bh4} & \texttt{448800bh2} & 2 & $6$ & $5$ & $1$ & $-4$ & $0$ & $4$\\
\texttt{448800bh4} & \texttt{448800bh3} & 2 & $2$ & $2$ & $0$ & $0$ & $0$ & $0$\\
\texttt{451248f4} & \texttt{451248f1} & 2 & $4$ & $3$ & $1$ & $-2$ & $0$ & $2$\\
\texttt{451248f4} & \texttt{451248f2} & 1 & $6$ & $5$ & $1$ & $-2$ & $-1$ & $4$\\
\texttt{451248f4} & \texttt{451248f3} & 2 & $6$ & $5$ & $1$ & $-2$ & $-1$ & $4$\\
\texttt{453390bu4} & \texttt{453390bu1} & 2 & $4$ & $3$ & $1$ & $-2$ & $0$ & $2$\\
\texttt{453390bu4} & \texttt{453390bu2} & 1 & $6$ & $5$ & $1$ & $-2$ & $-1$ & $4$\\
\texttt{453390bu4} & \texttt{453390bu3} & 2 & $4$ & $3$ & $1$ & $-2$ & $0$ & $2$\\
\texttt{457470j4} & \texttt{457470j1} & 2 & $4$ & $3$ & $1$ & $-2$ & $0$ & $2$\\
\texttt{457470j4} & \texttt{457470j2} & 1 & $6$ & $5$ & $1$ & $-2$ & $-1$ & $4$\\
\texttt{457470j4} & \texttt{457470j3} & 2 & $4$ & $3$ & $1$ & $-2$ & $0$ & $2$\\
\texttt{463080b4} & \texttt{463080b1} & 2 & $8$ & $6$ & $2$ & $-4$ & $-1$ & $6$\\
\texttt{463080b4} & \texttt{463080b2} & 1 & $6$ & $5$ & $1$ & $-2$ & $-1$ & $4$\\
\texttt{463080b4} & \texttt{463080b3} & 2 & $2$ & $2$ & $0$ & $0$ & $0$ & $0$\\
\texttt{465120g4} & \texttt{465120g1} & 1 & $6$ & $5$ & $1$ & $-2$ & $-1$ & $4$\\
\texttt{465120g4} & \texttt{465120g2} & 2 & $6$ & $5$ & $1$ & $-4$ & $0$ & $4$\\
\texttt{465120g4} & \texttt{465120g3} & 2 & $4$ & $4$ & $0$ & $-2$ & $0$ & $2$\\
\texttt{472290a4} & \texttt{472290a1} & 2 & $4$ & $2$ & $2$ & $-2$ & $0$ & $2$\\
\texttt{472290a4} & \texttt{472290a2} & 1 & $6$ & $5$ & $1$ & $-2$ & $-1$ & $4$\\
\texttt{472290a4} & \texttt{472290a3} & 2 & $2$ & $2$ & $0$ & $0$ & $0$ & $0$\\
\texttt{485112h4} & \texttt{485112h1} & 2 & $8$ & $6$ & $2$ & $-4$ & $-1$ & $6$\\
\texttt{485112h4} & \texttt{485112h2} & 1 & $6$ & $5$ & $1$ & $-2$ & $-1$ & $4$\\
\texttt{485112h4} & \texttt{485112h3} & 2 & $4$ & $4$ & $0$ & $-2$ & $0$ & $2$\\
\texttt{485826t4} & \texttt{485826t1} & 2 & $2$ & $0$ & $2$ & $0$ & $0$ & $0$\\
\texttt{485826t4} & \texttt{485826t2} & 1 & $4$ & $3$ & $1$ & $0$ & $-1$ & $2$\\
\texttt{485826t4} & \texttt{485826t3} & 2 & $2$ & $2$ & $0$ & $0$ & $0$ & $0$\\
\texttt{488070bp4} & \texttt{488070bp1} & 2 & $2$ & $1$ & $1$ & $0$ & $0$ & $0$\\
\texttt{488070bp4} & \texttt{488070bp2} & 1 & $6$ & $5$ & $1$ & $-2$ & $-1$ & $4$\\
\texttt{488070bp4} & \texttt{488070bp3} & 2 & $6$ & $5$ & $1$ & $-4$ & $0$ & $4$\\
\texttt{491970bp4} & \texttt{491970bp1} & 2 & $6$ & $5$ & $1$ & $-4$ & $0$ & $4$\\
\texttt{491970bp4} & \texttt{491970bp2} & 1 & $6$ & $5$ & $1$ & $-2$ & $-1$ & $4$\\
\texttt{491970bp4} & \texttt{491970bp3} & 2 & $4$ & $3$ & $1$ & $-2$ & $0$ & $2$\\
\texttt{494760co4} & \texttt{494760co1} & 2 & $6$ & $4$ & $2$ & $-2$ & $-1$ & $4$\\
\texttt{494760co4} & \texttt{494760co2} & 1 & $6$ & $5$ & $1$ & $-2$ & $-1$ & $4$\\
\texttt{494760co4} & \texttt{494760co3} & 2 & $2$ & $2$ & $0$ & $0$ & $0$ & $0$\\
\texttt{495482q4} & \texttt{495482q1} & 2 & $4$ & $2$ & $2$ & $0$ & $-1$ & $2$\\
\texttt{495482q4} & \texttt{495482q2} & 1 & $4$ & $3$ & $1$ & $0$ & $-1$ & $2$\\
\texttt{495482q4} & \texttt{495482q3} & 2 & $0$ & $0$ & $0$ & $2$ & $0$ & $-2$\\
\texttt{499290e4} & \texttt{499290e1} & 2 & $0$ & $-1$ & $1$ & $2$ & $0$ & $-2$\\
\texttt{499290e4} & \texttt{499290e2} & 1 & $4$ & $3$ & $1$ & $0$ & $-1$ & $2$\\
\texttt{499290e4} & \texttt{499290e3} & 2 & $0$ & $-1$ & $1$ & $2$ & $0$ & $-2$\\
\end{longtable}\endgroup
\section{Real periods and local data by model}\label{ap:IIIperiods}
Here $k$ counts real components. The column $\Omega$ gives the midpoint of the full real period, shortened for print. The column $b$ reports the relative accuracy in bits of the direct quadrature enclosure before printing. The AGM calculation used higher working precision. Each pair of intervals overlapped. The final columns list the torsion order, Tamagawa product, dimension of rational two-torsion and the resulting dimension of the full two-Selmer group. The latter uses rank two and the stated descent result. The decimal midpoints are for identification and are not the bounds used to test containment.
\begingroup\small\setlength{\tabcolsep}{5.2pt}\renewcommand{\arraystretch}{1.12}
\begin{longtable}{@{}lrrrrrrr@{}}
\caption{Period checks and finite invariants for the 186 original models}\\
\toprule
Model & $k$ & $\Omega$ & $b$ & $T$ & $C$ & $d_2$ & $\dim S_2$\\\midrule\endfirsthead
\multicolumn{8}{l}{\small\itshape Period checks and finite invariants for the 186 original models (continued)}\\[3pt]\toprule
Model & $k$ & $\Omega$ & $b$ & $T$ & $C$ & $d_2$ & $\dim S_2$\\\midrule\endhead
\midrule\endfoot\bottomrule\endlastfoot
\texttt{194040co1} & 2 & 0.26131080080 & 114 & 4 & 512 & 1 & 3\\
\texttt{194040co2} & 2 & 0.13065540040 & 115 & 4 & 256 & 2 & 4\\
\texttt{194040co3} & 1 & 0.06532770020 & 116 & 2 & 32 & 1 & 3\\
\texttt{194040co4} & 2 & 0.06532770020 & 115 & 4 & 128 & 2 & 4\\
\texttt{194040co5} & 1 & 0.03266385010 & 115 & 2 & 16 & 1 & 3\\
\texttt{194040co6} & 2 & 0.03266385010 & 115 & 2 & 4 & 1 & 5\\
\texttt{194766c1} & 2 & 0.50300705662 & 115 & 4 & 128 & 1 & 3\\
\texttt{194766c2} & 2 & 0.25150352831 & 115 & 4 & 64 & 2 & 4\\
\texttt{194766c3} & 1 & 0.12575176415 & 115 & 2 & 8 & 1 & 3\\
\texttt{194766c4} & 2 & 0.12575176415 & 115 & 2 & 2 & 1 & 5\\
\texttt{226005g1} & 2 & 1.07914115892 & 115 & 4 & 2 & 1 & 3\\
\texttt{226005g2} & 2 & 0.53957057946 & 116 & 8 & 64 & 2 & 4\\
\texttt{226005g3} & 1 & 0.26978528973 & 114 & 4 & 8 & 1 & 5\\
\texttt{226005g4} & 2 & 0.26978528973 & 115 & 4 & 128 & 2 & 4\\
\texttt{226005g5} & 1 & 0.13489264487 & 114 & 2 & 256 & 1 & 3\\
\texttt{226005g6} & 2 & 0.13489264487 & 115 & 2 & 16 & 1 & 3\\
\texttt{226920a1} & 2 & 0.41203983702 & 115 & 4 & 256 & 1 & 3\\
\texttt{226920a2} & 2 & 0.20601991851 & 115 & 8 & 512 & 2 & 4\\
\texttt{226920a3} & 1 & 0.10300995926 & 115 & 4 & 64 & 1 & 3\\
\texttt{226920a4} & 2 & 0.10300995926 & 115 & 4 & 64 & 2 & 4\\
\texttt{226920a5} & 1 & 0.05150497963 & 115 & 2 & 8 & 1 & 3\\
\texttt{226920a6} & 2 & 0.05150497963 & 115 & 2 & 2 & 1 & 5\\
\texttt{245310bs1} & 2 & 0.35500890538 & 115 & 4 & 128 & 1 & 3\\
\texttt{245310bs2} & 2 & 0.17750445269 & 115 & 8 & 1024 & 2 & 4\\
\texttt{245310bs3} & 1 & 0.08875222635 & 114 & 4 & 128 & 1 & 3\\
\texttt{245310bs4} & 2 & 0.08875222635 & 115 & 8 & 2048 & 2 & 4\\
\texttt{245310bs5} & 1 & 0.04437611317 & 115 & 4 & 1024 & 1 & 3\\
\texttt{245310bs6} & 2 & 0.04437611317 & 115 & 4 & 256 & 2 & 4\\
\texttt{245310bs7} & 1 & 0.02218805659 & 115 & 2 & 32 & 1 & 3\\
\texttt{245310bs8} & 2 & 0.02218805659 & 115 & 2 & 8 & 1 & 5\\
\texttt{256410m1} & 1 & 0.22303071030 & 115 & 2 & 128 & 1 & 3\\
\texttt{256410m2} & 2 & 0.22303071030 & 115 & 4 & 128 & 2 & 4\\
\texttt{256410m3} & 2 & 0.22303071030 & 114 & 2 & 32 & 1 & 3\\
\texttt{256410m4} & 2 & 0.11151535515 & 115 & 2 & 4 & 1 & 5\\
\texttt{256410q1} & 1 & 0.25365662350 & 113 & 2 & 256 & 1 & 3\\
\texttt{256410q2} & 2 & 0.25365662350 & 116 & 4 & 256 & 2 & 4\\
\texttt{256410q3} & 2 & 0.25365662350 & 116 & 4 & 256 & 2 & 4\\
\texttt{256410q4} & 2 & 0.12682831175 & 115 & 2 & 32 & 1 & 3\\
\texttt{256410q5} & 2 & 0.25365662350 & 115 & 2 & 4 & 1 & 5\\
\texttt{256410q6} & 1 & 0.12682831175 & 113 & 2 & 32 & 1 & 3\\
\texttt{297330bm1} & 2 & 0.31223105556 & 115 & 4 & 1536 & 1 & 3\\
\texttt{297330bm2} & 2 & 0.15611552778 & 115 & 4 & 768 & 2 & 4\\
\texttt{297330bm3} & 1 & 0.07805776389 & 115 & 2 & 384 & 1 & 3\\
\texttt{297330bm4} & 2 & 0.07805776389 & 115 & 2 & 24 & 1 & 5\\
\texttt{305256n1} & 2 & 0.53461826177 & 115 & 4 & 64 & 1 & 3\\
\texttt{305256n2} & 2 & 0.26730913089 & 115 & 4 & 32 & 2 & 4\\
\texttt{305256n3} & 1 & 0.13365456544 & 115 & 2 & 4 & 1 & 3\\
\texttt{305256n4} & 2 & 0.13365456544 & 115 & 2 & 1 & 1 & 5\\
\texttt{312018bm1} & 2 & 0.20240763436 & 115 & 2 & 16 & 1 & 3\\
\texttt{312018bm2} & 2 & 0.20240763436 & 115 & 4 & 64 & 2 & 4\\
\texttt{312018bm3} & 2 & 0.20240763436 & 115 & 2 & 4 & 1 & 3\\
\texttt{312018bm4} & 1 & 0.10120381718 & 114 & 2 & 2 & 1 & 5\\
\texttt{341202w1} & 2 & 0.75530260143 & 113 & 4 & 64 & 1 & 3\\
\texttt{341202w2} & 2 & 0.37765130072 & 116 & 8 & 512 & 2 & 4\\
\texttt{341202w3} & 1 & 0.18882565036 & 115 & 4 & 256 & 1 & 3\\
\texttt{341202w4} & 2 & 0.18882565036 & 115 & 4 & 256 & 2 & 4\\
\texttt{341202w5} & 1 & 0.09441282518 & 116 & 2 & 32 & 1 & 5\\
\texttt{341202w6} & 2 & 0.09441282518 & 115 & 2 & 32 & 1 & 3\\
\texttt{348910q1} & 2 & 0.41242475697 & 116 & 4 & 288 & 1 & 3\\
\texttt{348910q2} & 2 & 0.20621237848 & 115 & 4 & 576 & 2 & 4\\
\texttt{348910q3} & 1 & 0.10310618924 & 115 & 2 & 288 & 1 & 3\\
\texttt{348910q4} & 2 & 0.10310618924 & 115 & 2 & 72 & 1 & 5\\
\texttt{356730cg1} & 2 & 0.78726331105 & 114 & 4 & 256 & 1 & 3\\
\texttt{356730cg2} & 2 & 0.39363165552 & 115 & 4 & 128 & 2 & 4\\
\texttt{356730cg3} & 1 & 0.19681582776 & 115 & 2 & 16 & 1 & 3\\
\texttt{356730cg4} & 2 & 0.19681582776 & 115 & 2 & 4 & 1 & 5\\
\texttt{370230cc1} & 2 & 0.74424945901 & 115 & 2 & 96 & 1 & 3\\
\texttt{370230cc2} & 2 & 0.37212472951 & 115 & 4 & 192 & 2 & 4\\
\texttt{370230cc3} & 1 & 0.18606236475 & 115 & 2 & 24 & 1 & 3\\
\texttt{370230cc4} & 2 & 0.18606236475 & 115 & 2 & 6 & 1 & 5\\
\texttt{373230s1} & 1 & 0.05038392313 & 115 & 2 & 8 & 1 & 3\\
\texttt{373230s2} & 2 & 0.05038392313 & 115 & 4 & 128 & 2 & 4\\
\texttt{373230s3} & 2 & 0.05038392313 & 115 & 4 & 512 & 2 & 4\\
\texttt{373230s4} & 2 & 0.02519196156 & 115 & 2 & 4 & 1 & 5\\
\texttt{373230s5} & 2 & 0.05038392313 & 115 & 4 & 2048 & 2 & 4\\
\texttt{373230s6} & 1 & 0.02519196156 & 115 & 2 & 64 & 1 & 3\\
\texttt{373230s7} & 2 & 0.05038392313 & 116 & 2 & 128 & 1 & 3\\
\texttt{373230s8} & 1 & 0.02519196156 & 114 & 2 & 256 & 1 & 3\\
\texttt{389130p1} & 2 & 0.55240637178 & 115 & 2 & 192 & 1 & 3\\
\texttt{389130p2} & 2 & 0.27620318589 & 115 & 4 & 384 & 2 & 4\\
\texttt{389130p3} & 1 & 0.13810159294 & 115 & 2 & 48 & 1 & 3\\
\texttt{389130p4} & 2 & 0.13810159294 & 115 & 2 & 12 & 1 & 5\\
\texttt{389298cf1} & 1 & 0.63909372134 & 113 & 4 & 192 & 1 & 3\\
\texttt{389298cf2} & 2 & 0.63909372134 & 112 & 4 & 192 & 2 & 4\\
\texttt{389298cf3} & 2 & 0.63909372134 & 115 & 2 & 3 & 1 & 5\\
\texttt{389298cf4} & 2 & 0.31954686067 & 116 & 2 & 24 & 1 & 3\\
\texttt{392190k1} & 2 & 0.25967913204 & 114 & 2 & 288 & 1 & 3\\
\texttt{392190k2} & 2 & 0.12983956602 & 113 & 2 & 36 & 1 & 5\\
\texttt{392190n1} & 2 & 1.11099325025 & 115 & 2 & 32 & 1 & 3\\
\texttt{392190n2} & 2 & 0.55549662512 & 115 & 2 & 4 & 1 & 5\\
\texttt{394485g1} & 2 & 0.14427546650 & 116 & 2 & 8 & 1 & 3\\
\texttt{394485g2} & 2 & 0.07213773325 & 115 & 4 & 64 & 2 & 4\\
\texttt{394485g3} & 1 & 0.03606886663 & 114 & 2 & 8 & 1 & 3\\
\texttt{394485g4} & 2 & 0.03606886663 & 115 & 4 & 128 & 2 & 4\\
\texttt{394485g5} & 1 & 0.01803443331 & 115 & 2 & 64 & 1 & 3\\
\texttt{394485g6} & 2 & 0.01803443331 & 115 & 4 & 256 & 2 & 4\\
\texttt{394485g7} & 1 & 0.00901721666 & 115 & 2 & 32 & 1 & 3\\
\texttt{394485g8} & 2 & 0.00901721666 & 115 & 2 & 8 & 1 & 5\\
\texttt{395850e1} & 2 & 0.81922301896 & 114 & 2 & 16 & 1 & 3\\
\texttt{395850e2} & 2 & 0.40961150948 & 113 & 4 & 128 & 2 & 4\\
\texttt{395850e3} & 1 & 0.20480575474 & 115 & 2 & 16 & 1 & 3\\
\texttt{395850e4} & 2 & 0.20480575474 & 115 & 4 & 256 & 2 & 4\\
\texttt{395850e5} & 1 & 0.10240287737 & 115 & 2 & 32 & 1 & 3\\
\texttt{395850e6} & 2 & 0.10240287737 & 115 & 2 & 8 & 1 & 5\\
\texttt{401709b1} & 2 & 0.03866225570 & 115 & 4 & 64 & 1 & 3\\
\texttt{401709b2} & 2 & 0.01933112785 & 115 & 4 & 128 & 2 & 4\\
\texttt{401709b3} & 1 & 0.00966556393 & 115 & 2 & 64 & 1 & 3\\
\texttt{401709b4} & 2 & 0.00966556393 & 115 & 2 & 4 & 1 & 5\\
\texttt{413490da1} & 2 & 0.56996582202 & 115 & 4 & 384 & 1 & 3\\
\texttt{413490da2} & 2 & 0.28498291101 & 115 & 4 & 192 & 2 & 4\\
\texttt{413490da3} & 1 & 0.14249145550 & 115 & 2 & 24 & 1 & 3\\
\texttt{413490da4} & 2 & 0.14249145550 & 115 & 2 & 6 & 1 & 5\\
\texttt{427025b1} & 2 & 0.49114593322 & 113 & 4 & 16 & 1 & 3\\
\texttt{427025b2} & 2 & 0.24557296661 & 114 & 4 & 32 & 2 & 4\\
\texttt{427025b3} & 1 & 0.12278648330 & 115 & 2 & 16 & 1 & 3\\
\texttt{427025b4} & 2 & 0.12278648330 & 115 & 2 & 4 & 1 & 5\\
\texttt{428298m1} & 2 & 0.07579566086 & 115 & 2 & 64 & 1 & 3\\
\texttt{428298m2} & 2 & 0.03789783043 & 115 & 2 & 8 & 1 & 5\\
\texttt{433590v1} & 2 & 0.18416095083 & 115 & 4 & 384 & 1 & 3\\
\texttt{433590v2} & 2 & 0.09208047541 & 115 & 4 & 192 & 2 & 4\\
\texttt{433590v3} & 1 & 0.04604023771 & 115 & 2 & 96 & 1 & 3\\
\texttt{433590v4} & 2 & 0.04604023771 & 115 & 2 & 6 & 1 & 5\\
\texttt{439110q1} & 1 & 0.61679108559 & 116 & 2 & 8 & 1 & 3\\
\texttt{439110q2} & 2 & 0.61679108559 & 115 & 4 & 128 & 2 & 4\\
\texttt{439110q3} & 2 & 0.61679108559 & 116 & 2 & 32 & 1 & 3\\
\texttt{439110q4} & 2 & 0.30839554280 & 115 & 2 & 4 & 1 & 5\\
\texttt{442680ba1} & 2 & 0.55762470307 & 116 & 4 & 128 & 1 & 3\\
\texttt{442680ba2} & 2 & 0.27881235154 & 115 & 4 & 64 & 2 & 4\\
\texttt{442680ba3} & 1 & 0.13940617577 & 116 & 2 & 2 & 1 & 5\\
\texttt{442680ba4} & 2 & 0.13940617577 & 115 & 2 & 8 & 1 & 3\\
\texttt{448800bh1} & 2 & 0.48550153176 & 115 & 4 & 64 & 2 & 4\\
\texttt{448800bh2} & 2 & 0.48550153176 & 114 & 2 & 64 & 1 & 3\\
\texttt{448800bh3} & 1 & 0.24275076588 & 115 & 2 & 8 & 1 & 3\\
\texttt{448800bh4} & 2 & 0.24275076588 & 115 & 2 & 2 & 1 & 5\\
\texttt{451248f1} & 1 & 0.17141982376 & 115 & 2 & 16 & 1 & 3\\
\texttt{451248f2} & 2 & 0.17141982376 & 115 & 4 & 64 & 2 & 4\\
\texttt{451248f3} & 2 & 0.17141982376 & 115 & 4 & 64 & 1 & 3\\
\texttt{451248f4} & 2 & 0.08570991188 & 115 & 2 & 2 & 1 & 5\\
\texttt{453390bu1} & 1 & 0.42009178294 & 115 & 2 & 64 & 1 & 3\\
\texttt{453390bu2} & 2 & 0.42009178294 & 115 & 4 & 256 & 2 & 4\\
\texttt{453390bu3} & 2 & 0.42009178294 & 114 & 2 & 64 & 1 & 3\\
\texttt{453390bu4} & 2 & 0.21004589147 & 115 & 2 & 8 & 1 & 5\\
\texttt{457470j1} & 1 & 0.36124816461 & 115 & 2 & 32 & 1 & 3\\
\texttt{457470j2} & 2 & 0.36124816461 & 115 & 4 & 128 & 2 & 4\\
\texttt{457470j3} & 2 & 0.36124816461 & 115 & 2 & 32 & 1 & 3\\
\texttt{457470j4} & 2 & 0.18062408231 & 115 & 2 & 4 & 1 & 5\\
\texttt{463080b1} & 2 & 0.48172129281 & 115 & 4 & 64 & 1 & 3\\
\texttt{463080b2} & 2 & 0.24086064641 & 115 & 4 & 32 & 2 & 4\\
\texttt{463080b3} & 1 & 0.12043032320 & 115 & 2 & 4 & 1 & 3\\
\texttt{463080b4} & 2 & 0.12043032320 & 115 & 2 & 1 & 1 & 5\\
\texttt{465120g1} & 2 & 0.27781631702 & 115 & 4 & 64 & 2 & 4\\
\texttt{465120g2} & 2 & 0.27781631702 & 115 & 2 & 64 & 1 & 3\\
\texttt{465120g3} & 1 & 0.13890815851 & 115 & 2 & 32 & 1 & 3\\
\texttt{465120g4} & 2 & 0.13890815851 & 115 & 2 & 2 & 1 & 5\\
\texttt{472290a1} & 2 & 0.91480259013 & 113 & 2 & 16 & 1 & 3\\
\texttt{472290a2} & 2 & 0.45740129506 & 115 & 4 & 128 & 2 & 4\\
\texttt{472290a3} & 1 & 0.22870064753 & 115 & 2 & 16 & 1 & 3\\
\texttt{472290a4} & 2 & 0.22870064753 & 115 & 2 & 4 & 1 & 5\\
\texttt{485112h1} & 2 & 0.47615609253 & 115 & 4 & 64 & 1 & 3\\
\texttt{485112h2} & 2 & 0.23807804627 & 115 & 4 & 32 & 2 & 4\\
\texttt{485112h3} & 1 & 0.11903902313 & 115 & 2 & 16 & 1 & 3\\
\texttt{485112h4} & 2 & 0.11903902313 & 115 & 2 & 1 & 1 & 5\\
\texttt{485826t1} & 2 & 1.48451174892 & 115 & 2 & 12 & 1 & 3\\
\texttt{485826t2} & 2 & 0.74225587446 & 114 & 4 & 96 & 2 & 4\\
\texttt{485826t3} & 1 & 0.37112793723 & 113 & 2 & 48 & 1 & 3\\
\texttt{485826t4} & 2 & 0.37112793723 & 115 & 2 & 12 & 1 & 5\\
\texttt{488070bp1} & 2 & 0.10419270932 & 115 & 2 & 8 & 1 & 3\\
\texttt{488070bp2} & 2 & 0.10419270932 & 115 & 4 & 128 & 2 & 4\\
\texttt{488070bp3} & 2 & 0.10419270932 & 115 & 2 & 128 & 1 & 3\\
\texttt{488070bp4} & 1 & 0.05209635466 & 115 & 2 & 4 & 1 & 5\\
\texttt{491970bp1} & 1 & 0.02941431902 & 115 & 2 & 256 & 1 & 3\\
\texttt{491970bp2} & 2 & 0.02941431902 & 115 & 4 & 256 & 2 & 4\\
\texttt{491970bp3} & 2 & 0.02941431902 & 115 & 2 & 64 & 1 & 3\\
\texttt{491970bp4} & 2 & 0.01470715951 & 115 & 2 & 8 & 1 & 5\\
\texttt{494760co1} & 2 & 0.52909226131 & 115 & 4 & 192 & 1 & 3\\
\texttt{494760co2} & 2 & 0.26454613065 & 115 & 4 & 384 & 2 & 4\\
\texttt{494760co3} & 1 & 0.13227306533 & 116 & 2 & 48 & 1 & 3\\
\texttt{494760co4} & 2 & 0.13227306533 & 115 & 2 & 12 & 1 & 5\\
\texttt{495482q1} & 2 & 0.80761575094 & 116 & 4 & 64 & 1 & 3\\
\texttt{495482q2} & 2 & 0.40380787547 & 115 & 4 & 128 & 2 & 4\\
\texttt{495482q3} & 1 & 0.20190393773 & 115 & 2 & 16 & 1 & 3\\
\texttt{495482q4} & 2 & 0.20190393773 & 115 & 2 & 16 & 1 & 5\\
\texttt{499290e1} & 1 & 0.92617430659 & 114 & 2 & 4 & 1 & 3\\
\texttt{499290e2} & 2 & 0.92617430659 & 114 & 4 & 64 & 2 & 4\\
\texttt{499290e3} & 2 & 0.92617430659 & 115 & 2 & 4 & 1 & 3\\
\texttt{499290e4} & 2 & 0.46308715330 & 115 & 2 & 8 & 1 & 5\\
\end{longtable}\endgroup

\clearpage
\section{Formal Lean 4 declarations}\label{iii:leanappendix}
\subsection{Scope and axiom reports}

The source files in the supplement specify the exact data supplied to Lean 4.20.0. Here we print the theorem statements, selected definitions and proof bodies. The long lists of curve data stay in the machine-readable files. In particular, a proof by \texttt{rfl} for a list depends on that particular list and its defining predicate.

The table groups the output of \texttt{\#print axioms} by source file. The first numeric column counts declarations for which Lean reports no axioms. The second counts declarations with exactly the dependencies \texttt{propext}, \texttt{Classical.choice} and \texttt{Quot.sound}. The counts cover only the designated reports.
\begin{center}\small
\begin{tabular}{@{}llrr@{}}
\toprule
Source & Origin & None & Three \\
\midrule
\texttt{Rows.lean} & RC4 & 15 & 0 \\
\texttt{Window.lean} & R06 & 5 & 0 \\
\texttt{Combined.lean} & R07 reconstruction & 2 & 0 \\
\texttt{Implications.lean} & R07 reconstruction & 0 & 1 \\
\texttt{Design.lean} & R07 reconstruction & 0 & 2 \\
\texttt{Complementary.lean} & R07 & 2 & 5 \\
\texttt{Second.lean} & R07 & 5 & 0 \\
\bottomrule
\end{tabular}
\end{center}
The three reconstructions implement the specifications printed in R06. Their source hashes identify these new implementations only. The reports in the first two rows belong to the corresponding earlier modules. The five other rows come from the R07 replay. For example, Lean reports
\begingroup\footnotesize
\begin{verbatim}
'Direction.scalarProduct' does not depend on any axioms
'Direction.fixedScale' depends on axioms: [propext, Classical.choice, Quot.sound]
\end{verbatim}
\endgroup

\paragraph{RC4 arithmetic.} The first three identities in \texttt{MarkedSelmer} are conditional. Their premises incorporate mathematical inputs as equalities of natural numbers.
\begingroup\footnotesize
\begin{verbatim}
theorem combine {u h ce cf a b v w x y : Nat}
    (cassels : a * (ce*h) = b * (cf*u))
    (kummer : a = v*x) (dual : b = w*y) :
    x * (v * (ce*h)) = y * (w * (cf*u)) := by
  rw [kummer,dual,Nat.mul_comm v x,Nat.mul_comm w y,
      regroup x v,regroup y w] at cassels
  exact cassels

theorem equal_products {u h c a b : Nat} (pos : 0 < c)
    (cassels : a * (c*h) = b * (c*u)) : a*h = b*u := by
  rw [Nat.mul_comm c h,Nat.mul_comm c u,← regroup,← regroup] at cassels
  exact Nat.eq_of_mul_eq_mul_right pos cassels
\end{verbatim}
\endgroup

\clearpage
\subsection{The original marked comparisons}

The archimedean cancellation requires a relation between the supplied kernel and index. The order dichotomy takes the predicate $Z$ of vanishing as an input. The proof by cases uses no analytic approximation.
\begingroup\footnotesize
\begin{verbatim}
theorem reduce_infinity {u h ce cf a b k : Nat}
    (infty : k*h = 2)
    (raw : a * (ce*2) = b * (cf*u*k)) :
    a * (ce*h) = b * (cf*u) := by
  apply Nat.eq_of_mul_eq_mul_right (show 0 < 2 by decide)
  calc
    a * (ce*h) * 2 = a * (ce*2) * h := by rw [←regroup, ←regroup a ce 2, exchange (a*ce)]
    _ = b * (cf*u*k) * h := by rw [raw]
    _ = b * (cf*u) * (k*h) := by rw [←regroup b (cf*u) k, regroup (b*(cf*u))]
    _ = b * (cf*u) * 2 := by rw [infty]

/-- Z j means vanishing of the jth coefficient of the completed Taylor
    series. The order is characterized by nonvanishing and minimality. -/
theorem rank_dichotomy (Z : Nat → Prop) (r : Nat)
    (atOrder : ¬ Z r) (earlier : ∀ j, j < r → Z j)
    (z0 : Z 0) (z1 : Z 1) (z3 : Z 3) (n4 : ¬ Z 4) :
    (r = 2 ∨ r = 4) ∧ (r = 4 ↔ Z 2) := by
  match r with
  | 0 => exact False.elim (atOrder z0)
  | 1 => exact False.elim (atOrder z1)
  | 2 =>
    exact ⟨Or.inl rfl, fun h => False.elim ((show (2 : Nat) ≠ 4 by decide) h),
         fun hz => False.elim (atOrder hz)⟩
  | 3 => exact False.elim (atOrder z3)
  | 4 => exact ⟨Or.inr rfl, fun _ => earlier 2 (by decide), fun _ => rfl⟩
  | k+5 =>
    exact False.elim (n4 (earlier 4 (Nat.le_add_left 5 k)))
\end{verbatim}
\endgroup

The place, arrow and path predicates use distinct lists. In particular \texttt{Path.check} tests connectivity by labels as well as the products. The following declarations report the finite checks in the original module.
\begingroup\footnotesize
\begin{verbatim}
theorem place_count : (places.map (fun z => z.dims.length)).sum = 1902 := by rfl
theorem place_checks : places.all Places.test = true := by rfl
theorem arrow_count : arrows.length = 288 := by rfl
theorem path_count : paths.length = 144 := by rfl
theorem edge_checks : arrows.all Arrow.check = true := by rfl
theorem path_checks : paths.all Path.check = true := by rfl
theorem all_cassels : Checked arrows := by
  repeat' first | exact True.intro | apply And.intro rfl

theorem cassels_in_table {a : Arrow} (h : a ∈ arrows) : a.cassels :=
  member_cassels all_cassels h
\end{verbatim}
\endgroup

The next page gives the remaining three designated RC4 declarations. Their inequalities concern the ordered marks included in the data. The universal statement refuted by one explicit pair would purport to determine a difference in full Selmer dimensions from a difference in marks alone.
\clearpage
\subsection{Counterexamples and endpoint arithmetic}
\begingroup\footnotesize
\begin{verbatim}
theorem marked_tie : c485826t4.c = 12 ∧ c485826t1.c = 12 ∧
    c485826t4.t = 2 ∧ c485826t1.t = 2 ∧
    c485826t4.full = 5 ∧ c485826t1.full = 3 ∧
    c485826t4.marks ≠ c485826t1.marks := by decide

theorem control_pair : c499290e1.c = 4 ∧ c499290e3.c = 4 ∧
    c499290e1.t = 2 ∧ c499290e3.t = 2 ∧
    c499290e1.full = 3 ∧ c499290e3.full = 3 ∧
    c499290e1.marks ≠ c499290e3.marks ∧
    a499290e2_499290e1.i = 1 ∧ a499290e2_499290e3.i = 1 := by decide

theorem local_difference_insufficient :
    ¬ (∀ e f : Curve, e.c = f.c → e.t = f.t →
      e.marks ≠ f.marks → e.full ≠ f.full) := by
  intro hyp
  exact hyp c499290e1 c499290e3 rfl rfl (by decide) rfl
\end{verbatim}
\endgroup

\paragraph{Reconstructed endpoint test.} In \texttt{Combined.lean} the five fields represent $P,c,o,t,\rho$. The positivity test on a product of natural numbers requires every denominator to be positive. The row count and acceptance proofs use the 144 rows emitted from the RC4 file \texttt{comparisons.csv}.
\begingroup\footnotesize
\begin{verbatim}
structure Row where
  p : Nat × Nat
  c : Nat × Nat
  o : Nat × Nat
  t : Nat × Nat
  r : Nat × Nat

def valid (x : Row) : Bool :=
  let (pn,pd) := x.p
  let (cn,cd) := x.c
  let (onum,od) := x.o
  let (tn,td) := x.t
  let (rn,rd) := x.r
  decide (0 < pd*cd*od*td*rd) &&
  pn*cd*od == pd*cn*onum &&
  pn*tn^2*rn == 4*pd*td^2*rd

theorem rowCount : rows.length = 144 := by rfl
theorem arithmetic : rows.all valid = true := by rfl
\end{verbatim}
\endgroup

Replacing the first product $1024/1$ by $1023/1$ or $1024/0$ broke the arithmetic proof. Replacing it by $2048/2$ passed. Editing a path label in a source comment passed too. The replay separately checks the input digest and exact regeneration of the accepted source. These two safeguards address cases that evaluation of the arithmetic expressions alone cannot detect.
\clearpage
\subsection{Signed exponents and the two design witnesses}

The signed calculation avoids truncated subtraction. In \texttt{Implications.lean}, $s$ is the exponent of the raw product. The variables $c,o,t,r$ here denote signed exponents of ratios. This statement is conditional on a corrected quotient of four.
\begingroup\footnotesize
\begin{verbatim}
theorem correction (s c o t r : Int)
    (h1 : s = c+o) (h2 : c+o+2*t+r = 2) :
    s+2*t+r = 2 ∧ (s = 2 ↔ 2*t+r = 0) := by omega
\end{verbatim}
\endgroup

For the two witnesses in \texttt{Design.lean}, the unknowns $a,b,t,r$ are the four fitted weights after multiplication by a common denominator $h$. The scaled intercept is $k$. Both systems include a fifth equation from a comparison of two peers.
\begingroup\footnotesize
\begin{verbatim}
theorem fixedA (a b t r k h : Int)
    (h1 : 2*a+k = 2*h) (h2 : a+b+k = 2*h)
    (h3 : a-b+t+k = 2*h) (h4 : 2*r+k = 2*h)
    (h5 : a-b+k = 0) :
    a = h ∧ b = h ∧ t = 2*h ∧ r = h ∧ k = 0 := by omega

theorem fixedB (a b t r k h : Int)
    (h1 : 2*a+k = 2*h) (h2 : a+b+k = 2*h)
    (h3 : 2*a+2*b-t+k = 2*h) (h4 : -a+b+2*r+k = 2*h)
    (h5 : a-b+k = 0) :
    a = h ∧ b = h ∧ t = 2*h ∧ r = h ∧ k = 0 := by omega
\end{verbatim}
\endgroup

Each \texttt{omega} invocation proves an integer implication. Clearing a positive common denominator also gives the rational interpretation. The real statement in Section~\ref{iii:design} follows from the displayed matrices there. The change $t=2h$ to $t=h$ failed in \texttt{fixedA}.

\paragraph{The first conductor search.}
In \texttt{Window.lean}, \texttt{a} stores $-A$. Here are the five statements in namespace \texttt{PaperIII}. The index $425$ is zero-based. The modular root is a witness for the residue equality in the predicate. Its interpretation uses the external primality checks.
\begingroup\footnotesize
\begin{verbatim}
theorem count : rows.length = 426 := by rfl
theorem smallest : (rows[0]?).map Row.n = some 1359501 := by rfl
theorem largest : (rows[425]?).map Row.n = some 249518588077 := by rfl
theorem ordered : increasing 0 rows = true := by rfl
theorem arithmetic : rows.all Row.check = true := by rfl
\end{verbatim}
\endgroup

Strict ordering proves distinctness of the recorded integers. Identifying those integers with the conductors uses the separate reduction argument. The arithmetic predicate encodes the parameter bounds, sign, factorizations, point identities and square witness. The original generator and the module are included for replay.
\clearpage
\subsection{Two directions and the effect of scale}

The following are the complete declarations and proof bodies from \texttt{Complementary.lean} in namespace \texttt{Direction}. Here $a,b,r$ stand for the scaled weights $w_1,w_2,w_4$. The intercept is $k$. For independence the first two coordinates of $u z+v z'$ already suffice.
\begingroup\footnotesize
\begin{verbatim}
theorem independent (u v : Int) (h1 : -2*u-v = 0) (h2 : -v = 0) :
    u = 0 ∧ v = 0 := by omega

theorem scalarProduct :
    (-2 : Int)*(-1) + 0*(-1) + 0*0 + 2*2 = 6 := by rfl

theorem fixedScale (a b r : Int)
    (h1 : -2*a + 2*r = 0) (h2 : -a-b + 2*r = 0) :
    a = b ∧ b = r := by omega

theorem freeScale (a b r k : Int)
    (h1 : -2*a + 2*r + k = 0) (h2 : -a-b + 2*r + k = 0) :
    a = b ∧ k = 2*(a-r) := by omega

/- Every integer choice of a (= b), r and the omitted torsion
   exponent t is realized when the intercept can vary. -/
theorem allFree (a r t : Int) :
    -2*a + 0*t + 2*r + 2*(a-r) = 0 ∧
    -a-a + 0*t + 2*r + 2*(a-r) = 0 := by omega

theorem allFixed (a t : Int) :
    -2*a + 0*t + 2*a = 0 ∧ -a-a + 0*t + 2*a = 0 := by omega

theorem freeExample :
    -2*(1 : Int) + 2*2 - 2 = 0 ∧ -1-1 + 2*2 - 2 = (0 : Int) ∧
    (1 : Int) ≠ 2 := by decide
\end{verbatim}
\endgroup

The two directions are independent and have scalar product six. With fixed scale there is a common weight for the three visible terms, and the torsion weight is unrestricted. For example, both $(1,1,2,1)$ and $(2,2,0,2)$ give zero against both directions. An unrestricted intercept also allows $(a,b,r,k)=(1,1,2,-2)$. The constant $-2$ in the example is the signed exponent of a multiplier.

Lean reports no axioms for \texttt{scalarProduct} and \texttt{freeExample}. The five other results in this module have the three dependencies in the table. The replay rejects three alterations claiming, respectively, orthogonality, a forced unit weight at fixed scale and equality of the regulator and period weights with a free intercept.
\clearpage
\subsection{The complementary conductor search}

The \texttt{Second.lean} file uses natural numbers. In a row the field \texttt{a} stores the positive $A$, and \texttt{d} stores $A^2+64b$. The point test substitutes $x=-h$, $y=mh$ and clears a denominator of four. The two subtractions by one operate on positive even integers, since the predicate also requires $k>j>0$.
\begingroup\footnotesize
\begin{verbatim}
structure Row where
  n : Nat
  a : Nat
  b : Nat
  d : Nat
  u : Nat
  v : Nat
  k : Nat
  j : Nat

/- Fields a and d store A and D.  For x=-h, y=m*h, the following
   identity clears the denominator 4 in the coefficient (A-1)/4. -/
def point (a b h m : Nat) : Bool :=
  4*(m*h)^2 + 4*h^3 + h^2 == a*h^2 + 4*b*h + 4*m*h^2

def valid (r : Row) : Bool :=
  decide (500000 ≤ r.n) && decide (r.n ≤ 250000000000) &&
  decide (0 < r.a) && r.a % 4 == 1 &&
  decide (2 < r.u) && decide (r.u < r.v) && decide (r.v < 5000) &&
  decide (0 < r.j) && decide (r.j < r.k) &&
  r.n == r.b*r.d && r.b == r.u*r.v && r.b % 2 == 1 &&
  r.d == r.a^2 + 64*r.b && r.d % r.u != 0 && r.d % r.v != 0 &&
  r.a + 4*r.v == (2*r.k-1)^2 + 4*r.u &&
  r.a + 4*r.u == (2*r.j-1)^2 + 4*r.v &&
  point r.a r.b r.u r.k && point r.a r.b r.v r.j

def increasing (previous : Nat) : List Row → Bool
  | [] => true
  | r :: rs => decide (previous < r.n) && increasing r.n rs

theorem count : rows.length = 787 := by rfl
theorem smallest : (rows[0]?).map Row.n = some 586859 := by rfl
theorem largest : (rows[786]?).map Row.n = some 249982522571 := by rfl
theorem ordered : increasing 0 rows = true := by rfl
theorem arithmetic : rows.all valid = true := by rfl
\end{verbatim}
\endgroup

The generator preserves the order of the supplied rows and reads the first eight fields. Neither of the additional diagnostic columns enters the predicates. Changing $k$ from four to five in the first row failed at \texttt{Second.arithmetic}. The five declarations have no axiom dependencies.

The checker tests exactly the listed rows. The parameter search, primality, local solubility conditions, interpretation of the Kummer images and rank conclusions require their own evidence. The supplementary \texttt{formal/check.py} script verifies both regenerated modules, the 17 new declaration reports and the nine control runs.

\clearpage
\phantomsection\end{document}